\documentclass[11pt]{article}
\usepackage[margin=1in]{geometry}
\usepackage{amsmath,amssymb,amsthm,mathrsfs}
\usepackage{dsfont}
\usepackage{lmodern}
\usepackage[T1]{fontenc}
\usepackage{booktabs}
\usepackage{array}
\usepackage{xcolor}
\usepackage{enumitem}
\usepackage{float}
\usepackage{rotating}
\usepackage[labelsep=period]{caption}
\usepackage{tikz}
\usetikzlibrary{arrows.meta,positioning}
\usepackage[colorlinks=true,linkcolor=blue!50!black,citecolor=blue!50!black,urlcolor=blue!50!black]{hyperref}
\hypersetup{pdftitle={Multiple Dedekind-Rademacher sums and Dedekind cotangent sums as the two cusps of one law for Kronecker's theta function},pdfauthor={Brad Isaacson}}

\numberwithin{equation}{section}
\newtheorem{theorem}{Theorem}[section]
\newtheorem{proposition}[theorem]{Proposition}
\newtheorem{lemma}[theorem]{Lemma}
\newtheorem{corollary}[theorem]{Corollary}
\newtheorem{mainthm}{Theorem}

\newtheorem{maincor}{Corollary}

\newtheorem{mainprop}{Proposition}

\theoremstyle{definition}

\theoremstyle{remark}
\newtheorem{remark}[theorem]{Remark}

\newcommand{\cB}{\mathcal{B}}
\newcommand{\Bt}{\widetilde{\mathcal{B}}}
\newcommand{\Bb}{\overline{\mathcal{B}}}
\newcommand{\Btc}{\widetilde{B}}
\newcommand{\Bbc}{\overline{B}}
\newcommand{\bB}{\mathscr{B}}
\newcommand{\Z}{\mathbb{Z}}
\newcommand{\R}{\mathbb{R}}
\newcommand{\C}{\mathbb{C}}
\newcommand{\N}{\mathbb{N}}
\newcommand{\Q}{\mathbb{Q}}
\newcommand{\Hb}{\mathbb{H}}
\newcommand{\D}{\mathfrak{D}}
\newcommand{\cE}{\mathcal{E}}
\newcommand{\cG}{\mathcal{G}}
\newcommand{\one}{\mathds{1}}
\newcommand{\e}{\mathrm{e}}
\newcommand{\fl}[1]{\lfloor #1\rfloor}
\newcommand{\br}{\mathbf{r}}
\newcommand{\ve}{\varepsilon}
\newcommand{\ka}{\kappa}
\newcommand{\cont}{\mathrm{cont}}
\DeclareMathOperator{\Res}{Res}

\begin{document}

\begin{center}
{\Large\bfseries Multiple Dedekind-Rademacher sums and\\[3pt] Dedekind cotangent
sums as the two cusps\\[3pt] of one law for Kronecker's theta function}

\bigskip
{\large Brad Isaacson}

\medskip
{\small Mathematics Department, New York City College of Technology\\
300 Jay St., Brooklyn, NY 11201, USA\\
\texttt{bisaacson@citytech.cuny.edu}}
\end{center}

\bigskip
\begin{abstract}
\noindent Generalizations of Dedekind sums come in two families, sums of products of Bernoulli functions and sums of products of cotangents. We show that the two
families come from the two cusps of one $(n+1)$-term reciprocity law for
Kronecker's theta function, with Dirichlet characters throughout. At the cusp $i\infty$, the law becomes a reciprocity law for
multiple Dedekind-Rademacher sums, which for two factors contains the laws of
Dedekind, Apostol, and Hall, Wilson and Zagier, together with their analogs with Dirichlet characters and for the Hardy-Berndt sums. At
the cusp $0$, it becomes a reciprocity law for Dedekind cotangent sums, which
contains those of Zagier, Dieter and Beck.
At every other cusp, only laws of these two kinds occur.
As a corollary, for primes $p\equiv3\pmod 4$ with $p>3$, we obtain reciprocity laws for twisted sums of
products of three sawtooth functions and of three cotangents in which the class number $h(-p)$ appears.
\end{abstract}



\section{Introduction}\label{sec:intro}

\subsection{Dedekind sums and their two faces}
For real $x$, let $((x))=x-\fl{x}-\frac12$ if $x\notin\Z$ and $((x))=0$ if
$x\in\Z$, where $\fl{x}$ is the greatest integer $\le x$. The Dedekind sum
\[
s(h,k)=\sum_{\mu \bmod
k}\Bigl(\Bigl(\frac{\mu}{k}\Bigr)\Bigr)\Bigl(\Bigl(\frac{h\mu}{k}\Bigr)\Bigr)\qquad(h\in\Z,\ k\in\N=\{1,2,\dots\})
\]
arose in the transformation formula of $\log\eta(\tau)$ under the modular group,
where $\eta$ is Dedekind's eta function, and Dedekind deduced from that formula
his famous reciprocity law
\begin{equation}\label{eq:dedrec}
12hk\bigl(s(h,k)+s(k,h)\bigr)=h^2-3hk+k^2+1\qquad(h,k\in\N,\ \gcd(h,k)=1)
\end{equation}
(see \cite[(19)]{De92} and \cite[Chapter 3]{Ap90}). Since then, Dedekind sums with reciprocity laws of
the same shape have been attached to many families of modular forms. Apostol's
generalized Dedekind sums come from Lambert series \cite{Ap50}, Berndt's
character analogs from Eisenstein series with characters
\cite{Be73,Be75a,Be75b,Be77}, the Hardy-Berndt sums from theta functions
\cite{Be78}, and Sczech's Dedekind sums for imaginary quadratic fields from
Eisenstein-Kronecker series \cite{Sc84}, which led to the Eisenstein cocycle
\cite{Sc93,GS03} and to the elliptic Sczech cocycle of Bergeron, Charollois and Garc\'ia \cite[Th\'eor\`eme 2.10]{BCG23}. More recently, Stucker, Vennos and Young attached Dedekind
sums to newform Eisenstein series \cite{SVY20}. These sums were studied further
in \cite{NRY21,LVY23,CY26}, and Tranbarger constructed analogs of every weight
\cite{Tr26}.

The Dedekind sum has two faces. It is a sum of products of sawtooth functions,
and by finite Fourier analysis, it is also a sum of products of cotangents
\cite{RG72},
\[
s(h,k)=\frac{1}{4k}\sum_{\mu=1}^{k-1}\cot\frac{\pi\mu}{k}\,\cot\frac{\pi
h\mu}{k}\qquad(\gcd(h,k)=1).
\]
Its generalizations form two families accordingly. In the first family, the
factors are sawtooth functions or periodic Bernoulli functions of higher
degree, with shifts. It contains the sums of Rademacher \cite{Ra64}, Carlitz
\cite{Ca53} and Hall-Wilson-Zagier \cite{HWZ95}, and the Bernoulli-Dedekind
sums of Beck and Chavez \cite{BC11}, which multiply $n\ge2$ Bernoulli functions and include the others as special cases.
Following \cite{BR10,BR11}, we call such sums multiple Dedekind-Rademacher sums.
In the second family, the factors are cotangents or their derivatives. It
contains Zagier's higher-dimensional Dedekind sums \cite{Za73}, Dieter's
cotangent sums \cite{Di84} and Beck's Dedekind cotangent sums \cite{Bc03}, which include the others as special cases.
Beck and Chavez introduced their sums as the sawtooth counterpart of Beck's cotangent sums. For two factors, the two families meet, but not
for $n\ge3$ factors. Finite Fourier analysis turns a sum over a cyclic group of
products of sawtooth functions into a sum of products of cotangents over the
annihilator of that group, which for $n\ge3$ is a hyperplane and not a line
(compare \cite[Example 3.6]{GS03}). For $n\ge3$, then, Fourier analysis does not
turn one family into the other. Conversely, sums of periodic Bernoulli functions over such a hyperplane, like the multiple sums of Carlitz \cite{Ca54} and Kozuka \cite{Ko07}, become single sums over the line, as in Table~\ref{tab:cot}, and belong to the cotangent family. The purpose of this paper is to show that their reciprocity laws, with Dirichlet characters on every
factor and on the summation variable, are the two cusps of one law for
Kronecker's theta function. Tables~\ref{tab:data} and~\ref{tab:cot} list forty reciprocity laws from the literature, each obtained from our results, with the parameters that give it.

\subsection{One law, two families}\label{sec:onelaw}
The law is an $(n+1)$-term identity for Kronecker's theta function
\begin{equation}\label{eq:Ftau}
F_\tau(z,u)=\frac{\theta'(0)\,\theta(z+u)}{\theta(z)\,\theta(u)},\qquad
\theta(z)=\sum_{\nu\in\Z}(-1)^\nu
q^{(\nu+1/2)^2/2}\,\e\bigl((\nu+\tfrac12)z\bigr),\quad q=\e(\tau).
\end{equation}
Here $\e(x)=e^{2\pi ix}$ and $\tau$ lies in the upper half-plane $\Hb$. Let
$A_0,\dots,A_n\in\N$, and let $p,u\in\C^{n+1}$ satisfy $u_i\notin\Z+\Z\tau/A_i$
for all $i$, $\sum_iA_iu_i\in\Z$, and
$p_j-p_i\notin\Z+\Z\tau/\operatorname{lcm}(A_i,A_j)$ for all $i\ne j$. The
\emph{elliptic law}, contained in Bayad's law \cite[Theorem 4.1]{Bay19}, is the
identity
\begin{equation}\label{eq:ellaw}
\sum_{j=0}^{n}\sum_{f \bmod A_j}\e(-fu_j)\prod_{i\ne
j}F_{\tau/A_i}\Bigl(p_j-p_i+\frac{f\tau}{A_j},u_i\Bigr)=0.
\end{equation}
The factors live on the $n+1$ isogenous curves $\C/(\Z+\Z\tau/A_i)$, at points
that are torsion points when the shifts $p_i$ are, and the identity treats the
$n+1$ columns $(A_i,p_i,u_i)$ symmetrically. For $n=2$, $\sum_iA_iu_i=0$ and $p_j-p_i\notin\Z+\R\tau$ for $i\ne j$, the elliptic law is the case $a'=b'=c'=1$ of the law of Machide \cite[Theorem 5]{Ma06}. The elliptic law is the residue theorem for the
function $\prod_iF_{\tau/A_i}(Z-p_i,u_i)$, which is elliptic for $\Z+\Z\tau$
because $\sum_iA_iu_i\in\Z$ (Proposition~\ref{prop:residue}). Its proof is
therefore short. Without the condition on $p$, \eqref{eq:ellaw} still holds once the terms with a factor at a pole are left out and one local term is added at each point where poles meet (Proposition~\ref{prop:residue}). We are interested in what it gives at the cusps. The first family
appears at the cusp $i\infty$ and the second at the cusp $0$. To
see why, consider for $u\in\C\setminus\Z$ and $X\in\R$ the function
\begin{equation}\label{eq:Pu}
P_u(X)=\frac{\e(u\{X\})}{\e(u)-1},\qquad\text{where }\{X\}=X-\fl{X}.
\end{equation}
As a function of $X$, this is the periodic extension of an exponential function
on $[0,1)$. Its Laurent expansion at $u=0$,
\[
P_u(X)=\sum_{N\ge0}B_N(\{X\})\,\frac{(2\pi iu)^{N-1}}{N!}\qquad(0<|u|<1),
\]
is the generating function of the Bernoulli functions $B_N(\{X\})$, among them
$B_1(\{X\})=\{X\}-\frac12$, which equals the sawtooth function
$((X))$ for $X\notin\Z$. By an expansion of Kronecker (see \cite{We76} and \cite[\S3, Theorem (vii)]{Za91}), the sum of $P_u$ over the orbit $u+\Z\tau$ is $F_\tau$ up to an elementary
factor. For $0<X<1$ and $u\notin\Z+\Z\tau$,
\begin{equation}\label{eq:mechanism}
\sum_{\nu\in\Z}P_{u+\nu\tau}(X)=\frac{\e(uX)}{2\pi i}\,F_\tau(X\tau,u).
\end{equation}
At the cusp $i\infty$, every term with $\nu\ne0$ tends to $0$, and the orbit sum
reduces to the single function $P_u$, the generating function of the Bernoulli
functions. At the cusp $0$, we let $\tau=i\epsilon$ with $\epsilon\to0^+$. Then
$\tau$ times the orbit sum is a Riemann sum for an integral over the line
$u+i\R$, and for $0<s<1$ and $0<X<1$, we find
\[
\lim_{\epsilon\to0^+}i\epsilon\sum_{\nu\in\Z}P_{s+i\nu\epsilon}(X)=i\int_{-\infty}^{\infty}P_{s+it}(X)\,dt=\frac{1}{1-\e(-X)}=\frac12-\frac
i2\cot\pi X
\]
(Lemmas~\ref{lem:integral} and \ref{lem:riemann}). Thus at the cusp $0$, the
theta function becomes the cotangent. Accordingly, the elliptic law
\eqref{eq:ellaw}, and with characters the twisted elliptic law of
Proposition~\ref{prop:tel}, degenerates at the cusp $i\infty$ to a reciprocity law for multiple Dedekind-Rademacher sums
(Theorem~\ref{thmB}), and at the cusp $0$ to a reciprocity law for Dedekind
cotangent sums (Theorem~\ref{thmC}). The two cusps are exchanged by
$\tau\mapsto-1/\tau$. By the transformation law of Kronecker's theta function,
for $0<X<1$,
\[
\tau\sum_{\nu\in\Z}P_{u+\nu\tau}(X)=\frac{1}{2\pi i}\,F_{-1/\tau}\Bigl(X,\frac
u\tau\Bigr),
\]
so that the points $X\tau$ of one curve become the real points $X$ of the other,
at which Kronecker's function tends to the cotangent
(Remark~\ref{rem:transformation}). Up to a phase, the limit at the cusp $0$ is the limit at the cusp $i\infty$ with the roles of argument and parameter exchanged. For $0<s<1$, the limit $1/(1-\e(-X))$ found above equals $\e(sX)P_X(-s)$. Our main result (Theorem~\ref{thmA}) is that,
with Dirichlet characters, the sawtooth law and the cotangent law are the two
cusps of one law, the twisted elliptic law. At every other cusp, the factors of the twisted elliptic law tend to functions of these two kinds, functions \eqref{eq:Pu} with other parameters and cotangents, and the law tends to a linear combination of laws of these two kinds, for other moduli. No other kind of law occurs (Theorem~\ref{thmA}(iii)).

The proofs go in the opposite direction and rest on an elementary
identity. For indeterminates $E_1,\dots,E_n$,
\begin{equation}\label{eq:master}
\prod_{i=1}^{n}\frac{1}{E_i-1}=\frac{1}{E_1\cdots
E_n-1}\sum_{k=1}^{n}\;\prod_{i<k}\frac{1}{E_i-1}\;\prod_{i>k}\frac{E_i}{E_i-1},
\end{equation}
which is the telescoping identity $\sum_{k=1}^{n}(E_k-1)\prod_{i>k}E_i=E_1\cdots
E_n-1$ divided by $(E_1\cdots E_n-1)\prod_i(E_i-1)$. With $E_i=\e(u_i)$, and
keeping track of fractional parts, \eqref{eq:master} becomes the product
formula of Theorem~\ref{thm:gf}, an $(n+1)$-term identity for products of
functions of the form \eqref{eq:Pu}. Averaging it over finite groups gives the generating-function law
(Theorem~\ref{thm:R}), a reciprocity law
for finite sums of such products. We also write it as a
law with complex parameters $u_i$, the periodized law of
Proposition~\ref{prop:periodized}. Its Laurent coefficients give
the sawtooth law (Theorem~\ref{thmB}), its sums over orbits of the parameters $u_i$ give
the twisted elliptic law (Proposition~\ref{prop:tel}), and its integrals over the lines $u_i+i\R$ give
the cotangent law (Theorem~\ref{thmC}).

\subsection{Multiple Dedekind-Rademacher sums}\label{sec:datum}
Throughout, $\e(x)=e^{2\pi ix}$, $\Hb$ is the upper half-plane, $\{x\}=x-\fl{x}$, binomial coefficients $\binom nk$ vanish unless $0\le k\le n$, and for a statement $P$, we put $[P]=1$ if $P$ is true and $[P]=0$ otherwise.
Dirichlet characters need not be primitive. A character modulo $m$ is extended
to $\Z$ by $0$ on integers not prime to $m$, and $\one$ denotes the trivial
character modulo $1$. The sums of the first family are built from
Apostol-Bernoulli functions. For $\lambda\in\C^\times$, the Apostol-Bernoulli
polynomials $\cB_{N,\lambda}(x)$ are defined by $te^{xt}/(\lambda
e^t-1)=\sum_{N\ge0}\cB_{N,\lambda}(x)t^N/N!$, and the Apostol-Bernoulli
functions of \cite{Lu09,RJ} are
\begin{equation}\label{eq:ABfun}
\Bt_{N,\lambda}(x)=\lambda^{-\fl{x}}\cB_{N,\lambda}(\{x\}),\qquad
\Bb_{N,\lambda}(x)=\Bt_{N,\lambda}(x)+[N=1]\,[x\in\Z]\,\frac{\lambda^{-x}}{2}\qquad(x\in\R).
\end{equation}
For $\lambda=1$, they are the Bernoulli functions $\Btc_N=\Bt_{N,1}$ and
$\Bbc_N=\Bb_{N,1}$, and $\Bbc_1(x)=((x))$. In general, they are periodic only up
to a factor, $\bB_{N,\lambda}(x+1)=\lambda^{-1}\bB_{N,\lambda}(x)$ for $\bB=\Bt$
and $\bB=\Bb$. We twist them by a Dirichlet character $\psi$ modulo $m$, putting
\begin{equation}\label{eq:twistdef}
\bB_{N,\lambda,\psi}(x)=m^{N-1}\sum_{j \bmod
m}\psi(j)\,\lambda^{j}\,\bB_{N,\lambda^{m}}\Bigl(\frac{j+x}{m}\Bigr)\qquad(\bB=\Bt\text{
or }\Bb,\ x\in\R).
\end{equation}
For $\lambda=1$, these are the generalized Bernoulli functions $\Btc_{N,\psi}$
and $\Bbc_{N,\psi}$ of \cite{IJNT}, and for $m=1$, they are the functions
\eqref{eq:ABfun}.

Let $n\ge1$. An \emph{$n$-datum} is an array
\begin{equation}\label{eq:datum}
\D=\left(\begin{array}{ccc|c}a_1&\cdots&a_n&c\\ x_1&\cdots&x_n&z\\ \psi_1&\cdots&\psi_n&\chi\\ \alpha_1&\cdots&\alpha_n&\gamma\end{array}\right)
\end{equation}
of multipliers $a_i\in\Z$ and $c\in\N$, shifts $x_i,z\in\R$, Dirichlet
characters $\psi_i$ modulo $m_i$ and $\chi$ modulo $m_0$, and Apostol parameters
$\alpha_i,\gamma\in\C^\times$, subject to the condition
\begin{equation}\label{eq:Cn}
\alpha_1^{A_1}\cdots\alpha_n^{A_n}=\gamma^{C},\qquad\text{where
}A_i=a_im_i\text{ and }C=cm_0.
\end{equation}
Its first $n$ columns describe $n$ factors, and its last column describes a
summation. For $\br=(r_1,\dots,r_n)\in\Z_{\ge0}^n$, the multiple
Dedekind-Rademacher sum of $\D$ of order $\br$ is
\begin{equation}\label{eq:Phidef}
\Phi_{\br}(\D)=\sum_{h \bmod
C}\chi(h)\,\gamma^{h}\prod_{i=1}^{n}\bB_{r_i,\alpha_i,\psi_i}\bigl(X_i(h)\bigr),\qquad
X_i(h)=\frac{A_i(h+z)}{C}+x_i,
\end{equation}
and condition \eqref{eq:Cn} is what makes the summand periodic in $h$ modulo
$C$, so that the sum is well defined. For example, the Dedekind sum $s(b,c)$ is $\Phi_{1,1}(\D)$ with $\bB=\Bb$
for the datum $\D$ with columns $(1,0,\one,1)$, $(b,0,\one,1)$ and
$(c,0,\one,1)$. For $n=2$, $\Phi_{r,s}(\D)$ is the three-character sum of
\cite{IJNT} when $\alpha_1=\alpha_2=\gamma=1$, and the unified
Dedekind-Rademacher sum of \cite{RJ} when all characters are trivial.

The reciprocity laws relate a datum to its rotations. If $a_k\in\N$, the
\emph{$k$-th rotation} of $\D$ is the $n$-datum
\begin{equation}\label{eq:rot}
\D_k=\left(\begin{array}{cccccc
c|c}-a_1&\cdots&-a_{k-1}&a_{k+1}&\cdots&a_n&c&a_k\\ x_1&\cdots&x_{k-1}&-x_{k+1}&\cdots&-x_n&z&x_k\\ \psi_1&\cdots&\psi_{k-1}&\psi_{k+1}&\cdots&\psi_n&\chi&\psi_k\\ \alpha_1&\cdots&\alpha_{k-1}&\alpha_{k+1}^{-1}&\cdots&\alpha_n^{-1}&\gamma&\alpha_k\end{array}\right).
\end{equation}
In $\D_k$, the $k$-th column of $\D$ has become the summation column and the
summation column of $\D$ has become a factor column, while the other columns
have changed only by signs and inverses. The rotation $\D_k$ again satisfies
\eqref{eq:Cn}. Its sums run over $f$ modulo $A_k$, and the arguments of their
factors are $x_i-A_i\theta_f$ for $i<k$, $A_i\theta_f-x_i$ for $i>k$, and
$z+C\theta_f$ for the column $(c,z,\chi,\gamma)$. Here and below, we put
\begin{equation}\label{eq:notation}
\theta_f=\frac{f+x_k}{A_k},\qquad\ve_k=(-1)^{n-k}\prod_{i>k}\psi_i(-1),\qquad G(\chi,\gamma)=\sum_{j=0}^{m-1}\chi(j)\gamma^j,
\end{equation}
where the index $k$ is clear from the context, $\chi$ is a character modulo $m$ and $\gamma\in\C^\times$, and
$G(\chi,\gamma)$ is a Gauss sum when $\gamma$ is an $m$-th root of unity. When $a_1,\dots,a_n\ne0$, we call the
shifts of $\D$ \emph{generic} if
\[
\frac{x_i}{A_i}-\frac{x_k}{A_k}\notin\frac{1}{A_i}\Z+\frac{1}{A_k}\Z\quad(i\ne
k)\qquad\text{and}\qquad
\frac{x_i}{A_i}+\frac{z}{C}\notin\frac{1}{A_i}\Z+\frac{1}{C}\Z\quad(1\le i\le
n).
\]
The first condition says that $x_i-A_i(f+x_k)/A_k\notin\Z$ for all $f\in\Z$, and the
second that $X_i(h)\notin\Z$ for all $h\in\Z$, or equivalently
$z+C(f+x_i)/A_i\notin\Z$ for all $f\in\Z$. So the shifts are generic exactly when no
argument of a factor in Proposition~\ref{prop:tel} and Theorem~\ref{thmC} below is an integer. Otherwise we call them \emph{non-generic}. Zero shifts, $x_1=\dots=x_n=z=0$, are always non-generic. The twisted elliptic law (Proposition~\ref{prop:tel}) and Theorems~\ref{thmA}, \ref{thmB} and~\ref{thmC} below hold at all shifts, generic and non-generic.

\subsection{Main results}\label{sec:results}
We first write the elliptic law
\eqref{eq:ellaw} with orbit sums and add Dirichlet characters. This gives the twisted elliptic law (Proposition~\ref{prop:tel}), and Theorem~\ref{thmA} describes it at its cusps. For a character $\psi$ modulo $m$,
$u\in\C$ with $\e(mu)\ne1$, $X\in\R$ and $\tau\in\Hb$, we put
\begin{equation}\label{eq:PE}
P_{u,\psi}(X)=\e(uX)\,\Bt_{1,\e(u),\psi}(X)=\sum_{j \bmod
m}\psi(j)\,P_{mu}\Bigl(\frac{j+X}{m}\Bigr),\quad
\cE^{\tau}_{u,\psi}(X)=\sum_{\nu\in\Z}P_{u+\nu\tau,\psi}(X),
\end{equation}
so that $P_{u,\one}=P_u$, $\cE^{\tau}_{u,\psi}$ is the orbit sum of $P_{u,\psi}$, and we write $\cE^\tau_u=\cE^\tau_{u,\one}$ (for the second expression of $P_{u,\psi}$, see Lemma~\ref{lem:Pfun}). The series converges absolutely if $mu\notin\Z+m\tau\Z$
and $(j+X)/m\notin\Z$ whenever $\psi(j)\ne0$ (Lemma~\ref{lem:kronecker}). If
$A=am$ with $a\in\N$, then by \eqref{eq:mechanism}, the function
$\cE^{\tau/A}_{u,\psi}(X)$ is a linear combination of values of Kronecker's
theta function of the elliptic curve $\C/(\Z+\Z\tau/a)$ at the points
$\{\frac{j+X}{m}\}\frac{\tau}{a}$, which are torsion points when $X$ is
rational. As a function of $X$, it is the restriction of a meromorphic function on $\C$, given by \eqref{eq:Emero}, which we also denote by $\cE^{\tau/A}_{u,\psi}$.

\begin{mainprop}[twisted elliptic law]\label{prop:tel}
\emergencystretch=1.5em
Let $\D$ be an $n$-datum as in \eqref{eq:datum} and \eqref{eq:Cn} with $a_1,\dots,a_n\in\N$, let $\tau\in\Hb$ and $u_1,\dots,u_n\in\C$, and put $\sigma=C^{-1}\sum_iA_iu_i$. Suppose that $m_iu_i\notin\Z+\Z\tau/a_i$ for all $i$ and that $m_0\sigma\notin\Z+\Z\tau/c$. Let $X_i(h)$, $\theta_f$ and $\ve_k$ be as in \eqref{eq:Phidef} and \eqref{eq:notation}, and $\cE$ as in \eqref{eq:PE}. If the shifts are generic \textup{(}Section~\ref{sec:datum}\textup{)}, then
\begin{multline}\label{eq:Achar}
\sum_{h \bmod C}\chi(h)\prod_{i=1}^{n}\cE^{\tau/A_i}_{u_i,\psi_i}\bigl(X_i(h)\bigr)
=\sum_{k=1}^{n}\ve_k\sum_{f \bmod
A_k}\psi_k(f)\prod_{i<k}\cE^{\tau/A_i}_{u_i,\psi_i}(x_i-A_i\theta_f)\\
\times\prod_{i>k}\cE^{\tau/A_i}_{-u_i,\psi_i}(A_i\theta_f-x_i)\;\cE^{\tau/C}_{\sigma,\chi}(z+C\theta_f).
\end{multline}
For arbitrary shifts, \eqref{eq:Achar} holds when the terms with a factor at a pole are left out on both sides and $-2\pi i\tau\sum_{w_0}\Res_{w=w_0}\Lambda^\tau_\D(w)$, the sum of the local terms, is added to the right side. Here
\[
\Lambda^\tau_\D(w)=\prod_{i=1}^n\cE^{\tau/A_i}_{u_i,\psi_i}(x_i-A_iw)\,\cE^{\tau/C}_{\sigma,\chi}(z+Cw),
\]
a factor $\cE^{\tau/A}_{u,\psi}(X)$, whose character $\psi$ is $\psi_i$ or $\chi$, is at a pole when $X\in\Z$ and $\psi(-X)\ne0$, and $w_0$ runs over the points of $[0,1)$ at which at least two factors of $\Lambda^\tau_\D$ have a pole.
\end{mainprop}

For trivial characters, \eqref{eq:Achar} is, up to a nonzero factor, \eqref{eq:ellaw} with $A_0=C$, $p_0=z\tau/C$,
$u_0=-\sigma$ and $p_i=-x_i\tau/A_i$ for~$i\ge1$. With characters, it is a linear combination of cases with trivial characters (Lemma~\ref{lem:twistcusps}). The $k$-th term on the
right of \eqref{eq:Achar} is the sum of the same kind as the left side for the
rotation $\D_k$. The Apostol parameters of $\D$ play no role. Their place is
taken by the numbers $u_i$, each of which combines an Apostol parameter with a
generating variable (Lemma~\ref{lem:Pfun}). When $\gcd(A_1,\dots,A_n,C)=1$, all Apostol parameters satisfying \eqref{eq:Cn} arise in this way, and when it is larger, the rest arise from the version of \eqref{eq:Achar} with an additive character (Theorem~\ref{thm:A} and Corollary~\ref{cor:cusp-infty}).

To state the law at the other cusps, let $\gamma=\bigl(\begin{smallmatrix}a_\gamma&b_\gamma\\ c_\gamma&d_\gamma\end{smallmatrix}\bigr)\in\mathrm{SL}_2(\Z)$. As $\mathrm{Im}\,\tau\to\infty$, the point $\gamma\tau$ tends to the cusp $a_\gamma/c_\gamma$, which is $i\infty$ when $c_\gamma=0$. For $a\in\N$, put $\delta=\gcd(a_\gamma,a)$ and $a'=a_\gamma/\delta$, and let $N$ be an integer with $Nc_\gamma a/\delta\equiv-1\pmod{a'}$, which for $a'=0$ means $N=-c_\gamma$. For $v\in\C$ with $\delta v\notin\Z$ and $Y\in\R\setminus\Z$, put
\begin{equation}\label{eq:Qtriv}
Q^{\gamma,a}_{v}(Y)=\begin{cases}\delta\,P_{\delta v}(a'Y)&\text{if }a'Y\notin\Z,\\[4pt]
\dfrac{\delta}{2i}\bigl(\cot\pi NY+\cot\pi\delta v\bigr)&\text{if }a'Y\in\Z,\end{cases}
\end{equation}
with $P$ as in \eqref{eq:Pu}. The second case does not depend on the choice of $N$. For a character $\psi$ modulo $m$, $A=am$, $u\in\C$ with $Au\notin\Z$, and $X\in\R$ with $(j+X)/m\notin\Z$ whenever $\psi(j)\ne0$, put
\begin{equation}\label{eq:Qpsi}
Q^{\gamma,A}_{u,\psi}(X)=\sum_{\substack{j \bmod m\\ \psi(j)\ne0}}\psi(j)\,Q^{\gamma,a}_{mu}\Bigl(\frac{j+X}{m}\Bigr).
\end{equation}
For $\gamma=1$, this is $P_{u,\psi}(X)$, by \eqref{eq:PE}.

\begin{mainthm}[the cusps of the twisted elliptic law]\label{thmA}
\emergencystretch=1.5em
Let $\D$ be as in Proposition~\ref{prop:tel}, let $\tau\in\Hb$, and let $u_1,\dots,u_n\in\C$ with $m_iu_i\notin\Z$ for all $i$ and $m_0\sigma\notin\Z$, where $\sigma=C^{-1}\sum_iA_iu_i$. At non-generic shifts, \eqref{eq:Achar} and its limits are taken with their local terms, as in Proposition~\ref{prop:tel} and Theorem~\ref{thmC}, and the statements about factors are for the factors that are not at a pole.
\begin{enumerate}[label=\textup{(\roman*)},leftmargin=*,itemsep=1pt]
\item At the cusp $i\infty$ \textup{(}$\mathrm{Im}\,\tau\to\infty$\textup{)}, every factor $\cE^{\tau/A}_{u,\psi}(X)$ of \eqref{eq:Achar} tends to $P_{u,\psi}(X)$, and the
identity \eqref{eq:Achar} tends to the generating-function law \textup{(\mbox{Theorem}~\ref{thm:R})} in the variables $u_i$, whose Laurent coefficients are the sawtooth law \textup{(\mbox{Theorem}~\ref{thmB} below)}.
\item At the cusp $0$ \textup{(}$\tau\to0$ along the imaginary axis\textup{)} and for real $u_i$, $\tau\,\cE^{\tau/A}_{u,\psi}(X)$ tends to $A\,L_\psi(X;u)$ for every factor, with $L_\psi$ as in \eqref{eq:Lpsi} below, and the
identity \eqref{eq:Achar} multiplied by $\tau^n$ tends to $A_1\cdots A_n$ times
the cotangent law with $s_i=u_i$ \textup{(Theorem~\ref{thmC} below)}, term by term and local term by local term.
\item At the cusp $a_\gamma/c_\gamma$, for every $\gamma\in\mathrm{SL}_2(\Z)$, and when none of the numbers $A_1u_1,\dots,A_nu_n$ and $\sum_iA_iu_i$ is an integer, every factor $\cE^{\tau/A}_{u,\psi}(X)$ of \eqref{eq:Achar} satisfies
\[
(c_\gamma\tau+d_\gamma)^{-1}\,\cE^{\gamma\tau/A}_{u/(c_\gamma\tau+d_\gamma),\psi}(X)\to Q^{\gamma,A}_{u,\psi}(X)\qquad(\mathrm{Im}\,\tau\to\infty),
\]
with $Q$ as in \eqref{eq:Qpsi}. Hence the identity \eqref{eq:Achar}, taken at $\gamma\tau$ with $u_i/(c_\gamma\tau+d_\gamma)$ in place of $u_i$ and divided by $(c_\gamma\tau+d_\gamma)^n$, tends, term by term, to the identity \eqref{eq:cusplaw}, which is \eqref{eq:Achar} with every factor $\cE^{\tau/A}_{u,\psi}$ replaced by $Q^{\gamma,A}_{u,\psi}$. At non-generic shifts, the local terms of \eqref{eq:Achar}, divided by \mbox{$(c_\gamma\tau+d_\gamma)^n$}, converge as well. Their limits, which are sums of residues of products of cotangents, are the local terms of \eqref{eq:cusplaw} \textup{(}Section~\ref{sec:proofAiii}\textup{)}. For trivial characters, the identity \eqref{eq:cusplaw} is a linear combination of cotangent laws, with moduli among the numbers $\gcd(a_\gamma,A_i)$ and $\gcd(a_\gamma,C)$, and of one generating-function law, for the moduli $A_i/\gcd(a_\gamma,A_i)$ and $C/\gcd(a_\gamma,C)$, by \eqref{eq:split}. With characters, it is a linear combination of such identities. So only laws of these two kinds occur.
\end{enumerate}
\end{mainthm}

Parts (i) and (ii) are proved in Corollaries~\ref{cor:cusp-infty} and \ref{cor:cusp0}, and part (iii) in Section~\ref{sec:proofAiii}. At every cusp, the factors of the law degenerate in only two ways. For a factor with trivial character and modulus $A$, put $a'=a_\gamma/\gcd(a_\gamma,A)$. By \eqref{eq:Qtriv}, the factor tends to a multiple of a value of the generating function $P$ of \eqref{eq:Pu} when $a'X\notin\Z$, and of a cotangent with a constant twist when $a'X\in\Z$. A factor with a character tends to a linear combination of such values. At the cusp $i\infty$, where $a'=\pm1$, only the first case occurs, and for $\gamma=1$, the limit in part (iii) is the one in part~(i). At the cusp $0$, where $a'=0$, only the second case occurs.

\enlargethispage{\baselineskip}
In the limit identity~\eqref{eq:cusplaw}, the generating-function law is a case of Theorem~\ref{thm:R}, and the cotangent laws are cases of the cotangent law with twists \eqref{eq:twistcot}, which follows from Theorem~\ref{thmC} (Remark~\ref{rem:BS}). Each horizontal line on which the product of theta functions in Proposition~\ref{prop:cusps} has poles gives one cotangent law, which is the identity $1=1$ unless at least two factors have poles there. At the cusp $i\infty$ and at generic shifts, every cotangent law is $1=1$, so only the generating-function law remains. At the cusp $0$, the generating-function law is $0=0$, so only a cotangent law remains. It differs from that of part~(ii), because part~(iii) divides the parameters $u_i$ by $c_\gamma\tau+d_\gamma$ and part (ii) keeps them fixed (Remark~\ref{rem:dictionary}). With nontrivial characters, the limit identity can be $0=0$, leaving no law (end of Section~\ref{sec:proofAiii}).

At the cusp $i\infty$, we obtain the following $(n+1)$-term law for the sums $\Phi_{\br}(\D)$. We write $\binom{N}{e_1,\dots,e_t}=N!/(e_1!\cdots e_t!)$.

\begin{mainthm}[sawtooth law]\label{thmB}
Let $\D$ be an $n$-datum as in \eqref{eq:datum} and \eqref{eq:Cn} with $a_1,\dots,a_n\in\N$, form all sums $\Phi$ of \eqref{eq:Phidef} with $\bB=\Bt$, and define the continuous average of\/ $\Phi_{\br}(\D)$ by
\[
\Phi^{\cont}_{\br}(\D)=[\gamma^{m_0}=1]\;c\,G(\chi,\gamma)\int_0^1\prod_{i=1}^{n}\Bt_{r_i,\alpha_i,\psi_i}(A_iy+x_i)\,dy,
\]
with $G$ as in \eqref{eq:notation} and $\Bt_{r,\alpha,\psi}$ as in \eqref{eq:twistdef}. Then for every $\br\in\Z_{\ge0}^n$, with $|\br|=r_1+\dots+r_n$,
\begin{align*}
\binom{|\br|}{r_1,\dots,r_n}\prod_{i=1}^{n}A_i^{1-r_i}&\bigl(\Phi_{\br}(\D)-\Phi^{\cont}_{\br}(\D)\bigr)\\
=\sum_{\substack{k=1\\ r_k\ge1}}^{n}\;\sum_{\substack{0\le j_i\le r_i\\ i\ne
k}}&\binom{|\br|}{(j_i)_{i\ne k},\,N_k}\binom{N_k-1}{r_k-1,\,(r_i-j_i)_{i\ne
k}}\,C^{1-N_k}\prod_{i\ne k}A_i^{1-j_i}\displaybreak[3]\\
&\times\prod_{i>k}(-1)^{j_i}\psi_i(-1)\;\Phi_{(j_i)_{i\ne k},N_k}(\D_k),
\end{align*}
where $N_k=r_k+\sum_{i\ne k}(r_i-j_i)$ and the indices $(j_i)_{i\ne k},N_k$ are
attached to the columns of the rotation\/~$\D_k$ in the order of \eqref{eq:rot}.
\end{mainthm}

Theorem~\ref{thmB} holds without coprimality or genericity assumptions. Both sides involve sums of total order $|\br|$, those of $\D$ on the left and those of its rotations on the right. The boundary terms $\Phi^{\cont}_{\br}(\D)$ vanish unless $\gamma^{m_0}=1$ and $G(\chi,\gamma)\ne0$, and they are the continuous averages of the sums themselves (Remark~\ref{rem:average}). Theorem~\ref{thm:R}, the generating-function form of Theorem~\ref{thmB}, contains the reciprocity theorem of Beck and Chavez \cite[Theorem 2]{BC11} (Remark~\ref{rem:BC}).

For $n=2$, we go beyond Theorem~\ref{thmB} by evaluating the boundary terms as finite sums and by extending the law to the functions $\Bb$ used in Dedekind's sum $s(h,k)$ and many others in Table~\ref{tab:data}. We write a $2$-datum as the array with the columns $(a,x,\psi,\alpha)$, $(b,y,\delta,\beta)$ and $(c,z,\chi,\gamma)$, where $\psi,\delta,\chi$ are Dirichlet characters modulo $m_\psi,m_\delta,m_\chi$, and we put $A=am_\psi$, $B=bm_\delta$ and $C=cm_\chi$. By \eqref{eq:Phidef}, its sums are
\begin{equation}\label{eq:Phitwo}
\Phi_{r,s}\left(\begin{array}{cc|c}a&b&c\\ x&y&z\\ \psi&\delta&\chi\\ \alpha&\beta&\gamma\end{array}\right)=\sum_{h \bmod C}\chi(h)\,\gamma^{h}\,\bB_{r,\alpha,\psi}\Bigl(A\frac{h+z}{C}+x\Bigr)\bB_{s,\beta,\delta}\Bigl(B\frac{h+z}{C}+y\Bigr).
\end{equation}
We prove the following two-factor law in Section~\ref{sec:two}.

\begin{maincor}[two-factor law]\label{thm:U}
Let $r,s\ge0$, $a,b,c\in\N$, $x,y,z\in\R$, let $\psi,\delta,\chi$ be Dirichlet characters modulo $m_\psi,m_\delta,m_\chi$, put $A=am_\psi$, $B=bm_\delta$ and $C=cm_\chi$, and let $\alpha,\beta,\gamma\in\C^\times$ satisfy $\alpha^{A}\beta^{B}=\gamma^{C}$. Let
$H$ be the set of residues $h$ modulo $C$ for which $u_h=A(h+z)/C+x$ and
$v_h=B(h+z)/C+y$ are both integers. For $\bB=\Bt$ and for $\bB=\Bb$, with $\Phi$ as in \eqref{eq:Phitwo}, $\bB_{N,\alpha,\psi}$ as in \eqref{eq:twistdef} and $G$ as in \eqref{eq:notation},
\begin{align*}
&\binom{r+s}{s}A^{1-r}B^{1-s}\,\Phi_{r,s}\left(\begin{array}{cc|c}a&b&c\\ x&y&z\\ \psi&\delta&\chi\\ \alpha&\beta&\gamma\end{array}\right)\\
&\qquad=\sum_{j=0}^{r}\binom{r+s}{j}\binom{r+s-1-j}{s-1}A^{1-j}C^{1-r-s+j}\,\Phi_{j,r+s-j}\left(\begin{array}{cc|c}-a&c&b\\ x&z&y\\ \psi&\chi&\delta\\ \alpha&\gamma&\beta\end{array}\right)\\
&\qquad+\delta(-1)\sum_{j=0}^{s}\binom{r+s}{j}\binom{r+s-1-j}{r-1}(-1)^{j}B^{1-j}C^{1-r-s+j}\,\Phi_{j,r+s-j}\left(\begin{array}{cc|c}b&c&a\\ -y&z&x\\ \delta&\chi&\psi\\ \beta^{-1}&\gamma&\alpha\end{array}\right)\\
&\qquad+[r,s\ge1]\,[\gamma^{m_\chi}=1]\,(-1)^{s-1}cA^{1-r-s}\,G(\chi,\gamma)\sum_{g
\bmod B}\delta(g)\,\beta^{g}\,\bB_{r+s,\alpha,\psi}\Bigl(x-\frac{A(g+y)}{B}\Bigr)\\
&\qquad+[r=s=0]\,[\alpha^{m_\psi}=\beta^{m_\delta}=\gamma^{m_\chi}=1]\;abc\,G(\psi,\alpha)\,G(\delta,\beta)\,G(\chi,\gamma)\\
&\qquad-[\bB=\Bb]\,[r=s=1]\,\frac{\psi(-1)\delta(-1)}{2}\sum_{h\in
H}\chi(h)\,\gamma^{h}\,\psi(u_h)\,\delta(v_h)\,\alpha^{-u_h}\beta^{-v_h}.
\end{align*}
All $\Phi$ are formed with the same $\bB$, and all summands are periodic in their summation variables. Here binomial coefficients $\binom nk$ vanish unless $0\le k\le n$.
\end{maincor}

Corollary~\ref{thm:U} holds for all $a,b,c\in\N$, all real shifts, all Dirichlet characters, primitive or not, and all Apostol parameters $\alpha,\beta,\gamma\in\C^\times$, subject only to condition \eqref{eq:Cn}. It reduces term by term to the author's laws \cite[Theorem 1]{IJNT}, when all Apostol parameters equal $1$, and \cite[Theorem 1]{RJ}, when all characters are trivial (Corollary~\ref{cor:special}). Table~\ref{tab:data} lists the two-factor laws that it contains, from Dedekind's law to the laws of Hall-Wilson-Zagier, of the sums with characters and of the Hardy-Berndt sums, each with the datum that gives it. The originals mostly assume coprime moduli or primitive characters, which Corollary~\ref{thm:U} does not need, and their parity conditions on the moduli, such as $a+b+c$ even for Can's Hardy-Berndt sum $S_{p,q}$, are cases of \eqref{eq:Cn}. For the newform Dedekind sums of Stucker, Vennos and Young \cite{SVY20} and of Tranbarger \cite{Tr26}, Corollary~\ref{thm:U} gives laws that exchange two moduli, as Dedekind's law does. Applied twice, it gives the Fricke reciprocity law \cite[Theorem 1.3]{SVY20} and its analog in every weight, from which Tranbarger's Fricke reciprocity formula \cite[Theorem 1.19]{Tr26} follows (Remark~\ref{rem:newform}).

\begin{sidewaystable}[p]
\caption{Two-factor sums and their reciprocity laws as cases of Corollary~\ref{thm:U}. Here $\Phi_{r,s}(a,b,c\mid x,y,z\mid\psi,\delta,\chi)$ is the two-factor sum \eqref{eq:Phidef} with these rows of data and with the Apostol parameters $(\alpha,\beta,\gamma)$, which are $1$ unless they are given, and $\D=(a,b,c\mid x,y,z\mid\psi,\delta,\chi)$ is the datum with these rows. A row of zero shifts and a row of trivial characters are omitted. The row of Beck and Chavez has $n$ factors and is a case of Theorem~\ref{thm:R}.}\label{tab:data}
\centering\fontsize{8}{9.5}\selectfont\setlength{\tabcolsep}{4pt}\renewcommand{\arraystretch}{1.25}
\begin{tabular}{@{}>{\raggedright\arraybackslash}p{3.7cm}>{\raggedright\arraybackslash}p{5.0cm}>{\raggedright\arraybackslash}p{0.8cm}>{\raggedright\arraybackslash}p{2.9cm}>{\raggedright\arraybackslash}p{4.2cm}>{\raggedright\arraybackslash}p{4.3cm}@{}}
\toprule
Sum & In our notation & $\bB$ & Original law & Case of Corollary~\ref{thm:U} & Hypotheses of the original\\
\midrule
\multicolumn{6}{@{}l}{\emph{Sums without characters}}\\
Dedekind \cite{De92}, $s(h,k)$ & $\Phi_{1,1}(h,1,k)$ & $\Bb$ & \eqref{eq:dedrec} & $\D=(h,k,1)$, $(r,s)=(1,1)$ & $\gcd(h,k)=1$\\
Rademacher \cite{Ra64}, $s(h,k;x,y)$ & $\Phi_{1,1}(h,1,k\mid x,0,y)$ & $\Bb$ & \cite[Theorem 2]{Ra64} & $\D=(h,k,1\mid x,-y,0)$, $(r,s)=(1,1)$ & $\gcd(h,k)=1$\\
Apostol \cite{Ap50}, $s_n(h,k)$, in the form of Carlitz \cite{Ca64} & $\Phi_{n,1}(h,1,k)$ & $\Bt$ & \cite[Theorem 1]{Ap50} & $\D=(h,1,k)$, $(r,s)=(n,1)$ & $\gcd(h,k)=1$, $n$ odd\\
Carlitz \cite{Ca53,Ca74}, $\phi_{r,s}(h,k)$ & $\Phi_{r,s}(h,1,k)$ & $\Bt$ & \cite[Theorem 1]{Ca53} & $\D=(h,k,1)$ & $\gcd(h,k)=1$, $r+s$ even, $r+s\ge4$\\
Carlitz \cite{Ca64}, $s_n(h,k;x,y)$ & $\Phi_{n,1}(h,1,k\mid x,0,y)$ & $\Bt$ & \cite[(1.8)]{Ca64} & $\D=(h,1,k\mid x,0,y)$, $(r,s)=(n,1)$ & $\gcd(h,k)=1$\\
Carlitz \cite{Ca78}, $\phi_{r,s}(h,k;x,y)$ & $\Phi_{r,s}(h,1,k\mid x,0,y)$ & $\Bt$ & \cite[(1.14)]{Ca78} & $\D=(h,k,1\mid x,-y,0)$ & $\gcd(h,k)=1$\\
Mikol\'as \cite{Mi57}, $\mathfrak s_{r,s}\bigl(\begin{smallmatrix}a\;\,b\\ c\end{smallmatrix}\bigr)$ & $\Phi_{r,s}(a,b,c)$ & $\Bt$ & \cite[Theorem 1]{Mi57} & $\D=(a,b,c)$ & $a,b,c$ pairwise coprime\\
Berndt \cite{Be77}, $S(a,b,c;x,y,z)$ & $\Phi_{1,1}(a,b,c\mid -x,-y,z)$ & $\Bb$ & \cite[Theorem 4.3]{Be77} & $\D=(a,b,c\mid -x,-y,z)$, $(r,s)=(1,1)$ & none\\
Hall-Wilson-Zagier \cite{HWZ95}, $S_{r,s}\bigl(\begin{smallmatrix}a&b&c\\x&y&z\end{smallmatrix}\bigr)$ & $\Phi_{r,s}(a,b,c\mid -x,-y,z)$ & $\Bb$ & \cite[Theorem]{HWZ95}, with $-1/4$ in place of $1/4$ & $\D=(a,b,c\mid -x,-y,z)$ & none ($\gcd(a,b,c)=1$ is a normalization)\\
Beck and Chavez \cite{BC11}, $n$~factors & $\Phi_{\br}(\D)$ for an $n$-datum $\D$, after the substitution of Remark~\ref{rem:BC} & $\Bb$ & \cite[Theorem 2]{BC11} & Theorem~\ref{thm:R} for $\D=(a_1,\dots,a_n,a_0\mid -x_1,\dots,-x_n,x_0)$ & pairwise coprime moduli and generic shifts\\
\bottomrule
\end{tabular}
\end{sidewaystable}

\begin{sidewaystable}[p]
\addtocounter{table}{-1}
\caption{Two-factor sums and their reciprocity laws as cases of Corollary~\ref{thm:U} (continued).}
\centering\fontsize{8}{9.5}\selectfont\setlength{\tabcolsep}{4pt}\renewcommand{\arraystretch}{1.25}
\begin{tabular}{@{}>{\raggedright\arraybackslash}p{3.7cm}>{\raggedright\arraybackslash}p{5.0cm}>{\raggedright\arraybackslash}p{0.8cm}>{\raggedright\arraybackslash}p{2.9cm}>{\raggedright\arraybackslash}p{4.2cm}>{\raggedright\arraybackslash}p{4.3cm}@{}}
\toprule
Sum & In our notation & $\bB$ & Original law & Case of Corollary~\ref{thm:U} & Hypotheses of the original\\
\midrule
\multicolumn{6}{@{}l}{\emph{Sums with Dirichlet characters}}\\
Berndt \cite{Be73}, $s(h,k;\chi)$ & $\Phi_{1,1}(h,1,k\mid\overline{\chi},\one,\chi)$ & $\Bb$ & \cite[Theorem 4]{Be73} & $\D=(h,1,k\mid\overline{\chi},\one,\chi)$, $(r,s)=(1,1)$ & as in \cite[Theorem 7]{Be73}\\
Berndt \cite{Be73}, $s(h,k;\chi;x,y)$ & $\Phi_{1,1}(h,1,k\mid x,0,y\mid\overline{\chi},\one,\chi)$ & $\Bb$ & \cite[Theorem 7]{Be73} & $\D=(h,1,k\mid x,0,y\mid\overline{\chi},\one,\chi)$, $(r,s)=(1,1)$ & $\gcd(h,k)=1$; $\chi$ primitive, with modulus dividing $h$ or $k$\\
Snyder \cite{Sn88}, $s^{\chi}_{1,m}(h,k)$ & $\Phi_{m,1}(h,f,k\mid\chi,\one,\one)$, $f$ the conductor of $\chi$ (Remark~\ref{rem:snyder}) & $\Bt$ & \cite[p.~301]{Sn88} & $\D=(h,f,k\mid\chi,\one,\one)$, $(r,s)=(m,1)$ & $\gcd(h,k)=1$, $\gcd(hk,f)=1$; $\chi$ primitive\\
Cenkci, Can and Kurt \cite{CCK07}, $s_n(h,k;\chi)$ & $\Phi_{n,1}(h,1,k\mid\,\overline\chi,\one,\chi)$ & $\Bb$ & \cite[Corollary 5.7]{CCK07} & $\D=(h,1,k\mid\overline{\chi},\one,\chi)$, $(r,s)=(n,1)$ & as in \cite[Theorem 5.4]{CCK07}, $n$ odd\\
Cenkci, Can and Kurt \cite{CCK07}, $s_n(h,k;\chi;x,y)$ & $\Phi_{n,1}(h,1,k\mid x,0,y\mid\overline\chi,\one,\chi)$ & $\Bb$ & \cite[Theorem 5.4]{CCK07} & $\D=(h,1,k\mid x,0,y\mid\overline{\chi},\one,\chi)$, $(r,s)=(n,1)$ & $\gcd(h,k)=1$; $\chi$ primitive, nonprincipal; conductor prime if it is prime to $hk$\\
Da\u{g}l\i{} and Can \cite{DC15}, $\widetilde S_p(b,c:\chi_1,\chi_2)$ & $\Phi_{p,1}(b,1,c\mid\,\overline{\chi_2},\one,\chi_1)$ & $\Bb$ & \cite[Theorem 2]{DC15} & $\D=(b,1,c\mid\overline{\chi_2},\one,\chi_1)$, $(r,s)=(p,1)$ & $\chi_1,\chi_2$ primitive, nonprincipal; $(-1)^{p+1}\chi_1\chi_2(-1)=1$; $p>1$\\
Nagasaka \cite{Na84}, $S^{(m)}_{2k,\chi}(V)$ & $N^{1-2k+m}\tau(\chi)^{-1}\,\Phi_{m,2k-m}(1,a,c\mid\one,\chi,\chi)$ for $V=\bigl(\begin{smallmatrix}a&b\\ c&d\end{smallmatrix}\bigr)$ with $c\ge1$, $N$ the conductor of $\chi$ (Remark~\ref{rem:nagasaka}) & $\Bb$ & \cite[Theorem 2]{Na84} with $U=T$ & $\D=(1,c,a\mid\one,\chi,\chi)$, $(r,s)=(m,2k-m)$, for $\chi$ nontrivial and $a,c\ge1$ & $\chi$ primitive, nontrivial or $k>1$; $V$ in the group generated by $\Gamma^0_0(N)$ and $T$, with $ac\ne0$\\
Stucker, Vennos and Young \cite{SVY20}, newform Dedekind sums & $\Phi_{1,1}(1,a,c/q_2\mid\,\one,\overline{\chi_1},\overline{\chi_2})$ & $\Bb$ & \cite[Theorem 1.3]{SVY20} & $\D=(1,a,c/q_2\mid\one,\overline{\chi_1},\overline{\chi_2})$, $(r,s)=(1,1)$, gives the exchange law; for the Fricke law, see Remark~\ref{rem:newform} & $\chi_1,\chi_2$ primitive, nonprincipal, $\chi_1\chi_2(-1)=1$, $q_1q_2\mid c$, $\gcd(a,c)=1$\\
Tranbarger \cite{Tr26}, weight $k$ & $q_1^{2-k}\,\Phi_{1,k-1}(1,a,c/q_2\mid\,\one,\overline{\chi_1},\overline{\chi_2})$ & $\Bb$ & \cite[Theorem 1.19]{Tr26} & $\D=(1,a,c/q_2\mid\one,\overline{\chi_1},\overline{\chi_2})$, $(r,s)=(1,k-1)$, gives the exchange law; for the Fricke law, see Remark~\ref{rem:newform} & $\chi_1,\chi_2$ primitive, nonprincipal, $\chi_1\chi_2(-1)=(-1)^k$, $q_1q_2\mid c$, $\gcd(a,c)=1$\\
Can \cite{Can20}, $s_{p,q}(a,b,c;\chi_1,\chi_2;x,y,z)$ & $\Phi_{p,q}(a,b,c\mid x,y,z\mid\overline{\chi_2},\one,\chi_1)$ & $\Bb$ & \cite[Theorem 2.2]{Can20}; without the coprimality, \cite[Theorem 1.2]{He26} & $\D=(a,b,c\mid x,y,z\mid\overline{\chi_2},\one,\chi_1)$ & $a,b,c$ pairwise coprime; $\chi_1,\chi_2$ primitive, nonprincipal, of the same modulus\\
He \cite{He26}, $s^{(2)}_{m,n}(a,b,c;\psi;x,y,z)$ & $\Phi_{m,n}(a,b,cq\mid x,y,z\mid\psi,\one,\one)$, $q$ the modulus of $\psi$ & $\Bb$ & \cite[Theorem 1.3]{He26} & $\D=(a,b,cq\mid x,y,z\mid\psi,\one,\one)$ & $\psi$ primitive, nonprincipal\\
He \cite{He26}, $\widehat s_{m,n}(a,b,c;\chi_1,\chi_2;x,y,z)$ & $\Phi_{m,n}(aq_1,b,cq_2\mid x,y,z\mid\chi_2,\one,\chi_1)$ & $\Bb$ & \cite[Theorem 1.4]{He26} & $\D=(aq_1,b,cq_2\mid x,y,z\mid\chi_2,\one,\chi_1)$ & $\chi_1,\chi_2$ primitive, nonprincipal, of moduli $q_1,q_2$\\
Isaacson \cite{IJNT}, three-character sum & $\Phi_{r,s}(a,b,c\mid x,y,z\mid\psi,\delta,\chi)$ & $\Bt$, $\Bb$ & \cite[Theorem 1]{IJNT} & $\D=(a,b,c\mid x,y,z\mid\psi,\delta,\chi)$ (Corollary~\ref{cor:special}) & none\\
\bottomrule
\end{tabular}
\end{sidewaystable}

\begin{sidewaystable}[p]
\addtocounter{table}{-1}
\caption{Two-factor sums and their reciprocity laws as cases of Corollary~\ref{thm:U} (continued).}
\centering\fontsize{8}{9.5}\selectfont\setlength{\tabcolsep}{4pt}\renewcommand{\arraystretch}{1.25}
\begin{tabular}{@{}>{\raggedright\arraybackslash}p{3.7cm}>{\raggedright\arraybackslash}p{5.0cm}>{\raggedright\arraybackslash}p{0.8cm}>{\raggedright\arraybackslash}p{2.9cm}>{\raggedright\arraybackslash}p{4.2cm}>{\raggedright\arraybackslash}p{4.3cm}@{}}
\toprule
Sum & In our notation & $\bB$ & Original law & Case of Corollary~\ref{thm:U} & Hypotheses of the original\\
\midrule
\multicolumn{6}{@{}l}{\emph{Sums with Apostol parameters (the parameter $-1$ gives the Euler functions)}}\\
Hardy-Berndt \cite{Ha05,Be78}, $S(h,k)$ & $1-4\,\Phi_{1,1}(h,1,k)$, $(\alpha,\beta,\gamma)=(-1,-1,-1)$ & $\Bt$ & \mbox{\cite[(viii)]{Ha05}}; \mbox{\cite[Theorem 4.2]{Be78}} & $\D=(h,k,1)$, $(r,s)=(1,1)$, $(\alpha,\beta,\gamma)=(-1,-1,-1)$ & $\gcd(h,k)=1$, $h+k$ odd\\
Hardy-Berndt \cite{Ha05,Be78}, $s_1(h,k)$ and $s_2(k,h)$ & $\tfrac12-2\,\Phi_{1,1}(h,1,k)$ with $(\alpha,\beta,\gamma)=(-1,1,1)$, and $\Phi_{1,1}(k,1,h)-\tfrac14$ with $(\alpha,\beta,\gamma)=(1,1,-1)$ & $\Bt$ & \mbox{\cite[(vii)]{Ha05}}; \mbox{\cite[Theorem 6.2]{Be78}} & $\D=(h,k,1)$, $(r,s)=(1,1)$, $(\alpha,\beta,\gamma)=(-1,1,1)$ & $\gcd(h,k)=1$, $h$ even\\
Hardy-Berndt \cite{Ha05,Be78}, $s_3(h,k)$ and $s_4(k,h)$ & $\tfrac12-2\,\Phi_{1,1}(h,1,k)$ with $(\alpha,\beta,\gamma)=(1,-1,-1)$, and $4\,\Phi_{1,1}(k,1,h)-1$ with $(\alpha,\beta,\gamma)=(-1,-1,1)$ & $\Bt$ & \mbox{\cite[(vi), (vi$'$)]{Ha05}}; \mbox{\cite[Theorem 8.2]{Be78}} & $\D=(h,k,1)$, $(r,s)=(1,1)$, $(\alpha,\beta,\gamma)=(1,-1,-1)$ & $\gcd(h,k)=1$, $k$ odd\\
Hardy-Berndt \cite{Ha05,Go81}, $s_5(h,k)$ & $\tfrac12-2\,\Phi_{1,1}(h,1,k)$, $(\alpha,\beta,\gamma)=(-1,1,-1)$ & $\Bt$ & \mbox{\cite[(ix)]{Ha05}}; \mbox{\cite[Corollary 1.3]{Go81}} & $\D=(h,k,1)$, $(r,s)=(1,1)$, $(\alpha,\beta,\gamma)=(-1,-1,1)$ & $\gcd(h,k)=1$, $h$ and $k$ odd\\
Can \cite{Can21}, $S_{p,q}(a,b,c:x,y,z)$ & $\tfrac{4}{pq}\,\Phi_{p,q}(a,b,c\mid x,y,z)$, $(\alpha,\beta,\gamma)=(-1,-1,-1)$ & $\Bt$ & \cite[Theorem 1.2]{Can21} & $\D=(a,b,c\mid x,y,z)$, $(\alpha,\beta,\gamma)=(-1,-1,-1)$ & $a,b,c$ pairwise coprime, $a+b+c$ even\\
Can \cite{Can21}, $S^{(2)}_{p,q}$ and $S^{(1)}_{p,q}$ & $\Phi_{p,q}(a,b,c\mid x,y,z)$ with $(\alpha,\beta,\gamma)=(1,1,-1)$, and $-\tfrac{2}{p}\,\Phi_{p,q}(a,b,c\mid x,y,z)$ with $(\alpha,\beta,\gamma)=(-1,1,1)$ & $\Bt$ & \cite[Theorem 3.1]{Can21} & $\D=(a,b,c\mid x,y,z)$, $(\alpha,\beta,\gamma)=(1,1,-1)$ & $c$ even\\
Can \cite{Can21}, $S^{(3,5)}_{p,q}$ and $S^{(4)}_{p,q}$ & $-\tfrac{2}{p}\,\Phi_{p,q}(a,b,c\mid x,y,z)$ with $(\alpha,\beta,\gamma)=(-1,1,-1)$, and $\tfrac{4}{pq}\,\Phi_{p,q}(a,b,c\mid x,y,z)$ with $(\alpha,\beta,\gamma)=(-1,-1,1)$ & $\Bt$ & \cite[Theorem 3.4]{Can21} & $\D=(a,b,c\mid x,y,z)$, $(\alpha,\beta,\gamma)=(-1,1,-1)$ & $a,b,c$ pairwise coprime, $a+c$ even\\
He \cite{He24}, $S^{(5)}_{m,n}\bigl(\begin{smallmatrix}a&b&c\\x&y&z\end{smallmatrix}\bigr)$ & $-\tfrac{2}{m+1}\,\Phi_{m+1,n}(a,b,c\mid -x,-y,z)$, $(\alpha,\beta,\gamma)=(-1,1,-1)$ & $\Bb$ & \cite[Theorems 1.1 and 1.3]{He24} & $\D=(a,c,b\mid -x,-z,y)$, $(\alpha,\beta,\gamma)=(-1,-1,1)$ & $a,c$ odd\\
Isaacson \cite{RJ}, unified sum & $\Phi_{r,s}(a,b,c\mid x,y,z)$ with arbitrary parameters $\alpha,\beta,\gamma\in\C^\times$ & $\Bt$, $\Bb$ & \cite[Theorem 1]{RJ} & $\D=(a,b,c\mid x,y,z)$ with arbitrary $\alpha,\beta,\gamma\in\C^\times$ (Corollary~\ref{cor:special}) & none beyond condition \eqref{eq:Cn}, which here reads $\alpha^{a}\beta^{b}=\gamma^{c}$\\
\bottomrule
\end{tabular}
\end{sidewaystable}

\clearpage

\looseness=-1 At the cusp $0$, we obtain a law for twisted cotangent functions. For
$Y\in\R\setminus\Z$ and $s\in\R\setminus\Z$, put
\begin{equation}\label{eq:kappaL}
\ka(Y)=\frac{1}{1-\e(-Y)}=\frac12-\frac i2\cot\pi Y,\qquad
L(Y;s)=\e(\fl{s}Y)\,\ka(Y),
\end{equation}
so that $L(Y;s)=\ka(Y)$ for $0<s<1$ and $L(Y;s)=-\ka(-Y)$ for $-1<s<0$. For a
character $\psi$ modulo $m$ and $ms\notin\Z$, put
\begin{equation}\label{eq:Lpsi}
L_\psi(X;s)=\frac1m\sum_{j \bmod m}\psi(j)\,L\Bigl(\frac{j+X}{m};ms\Bigr)=i\int_{-\infty}^{\infty}P_{s+it,\psi}(X)\,dt,
\end{equation}
where the second equality is Lemma~\ref{lem:integral}. The first expressions in \eqref{eq:kappaL} and \eqref{eq:Lpsi} define $\ka(Y)$, $L(Y;s)$ and $L_\psi(X;s)$ as meromorphic functions of complex $Y$ and $X$.

\begin{mainthm}[cotangent law]\label{thmC}
Let $\D$ be an $n$-datum as in \eqref{eq:datum} and \eqref{eq:Cn} with $a_1,\dots,a_n\in\N$, let $s_1,\dots,s_n\in\R$ with $m_is_i\notin\Z$, put $\sigma=C^{-1}\sum_iA_is_i$, and suppose that $m_0\sigma\notin\Z$. Let $X_i(h)$, $\theta_f$ and $\ve_k$ be as in \eqref{eq:Phidef} and \eqref{eq:notation}, and $L_\psi$ as in \eqref{eq:Lpsi}. If the shifts are generic \textup{(}Section~\ref{sec:datum}\textup{)}, then
\begin{multline*}
\sum_{h \bmod C}\chi(h)\prod_{i=1}^{n}L_{\psi_i}\bigl(X_i(h);s_i\bigr)
=\sum_{k=1}^{n}\ve_k\,\frac{C}{A_k}\sum_{f \bmod
A_k}\psi_k(f)\prod_{i<k}L_{\psi_i}(x_i-A_i\theta_f;s_i)\\
\times\prod_{i>k}L_{\psi_i}(A_i\theta_f-x_i;-s_i)\;L_\chi(z+C\theta_f;\sigma).
\end{multline*}
For arbitrary shifts $x_1,\dots,x_n,z\in\C$, the function $\Lambda_\D(w)=\prod_{i=1}^nL_{\psi_i}(x_i-A_iw;s_i)\,L_\chi(z+Cw;\sigma)$ has period $1$, and its residues at the points of the strip $0\le\mathrm{Re}\,w<1$ add up to $0$. The identity holds when the terms with a factor at a pole are left out on both sides and $-2\pi iC\sum_{w_0}\Res_{w=w_0}\Lambda_\D(w)$, the sum of the local terms, is added to the right side. Here a factor $L_\psi(X;s)$, whose character $\psi$ is $\psi_i$ or $\chi$, is at a pole when $X\in\Z$ and $\psi(-X)\ne0$, and $w_0$ runs over the points of the strip at which at least two factors of $\Lambda_\D$ have a pole.
\end{mainthm}

We write
\[
K(\D;s)=\sum_{h \bmod C}\chi(h)\prod_{i=1}^{n}L_{\psi_i}\bigl(X_i(h);s_i\bigr)
\]
for the left side of Theorem~\ref{thmC}. When $0<m_is_i<1$ for all $i$, we have
\[
L_{\psi_i}(X;s_i)=\frac1{m_i}\sum_{j \bmod m_i}\psi_i(j)\,\ka\Bigl(\frac{j+X}{m_i}\Bigr),\qquad \ka(Y)=\tfrac12\bigl(1-i\cot\pi Y\bigr),
\]
so $K(\D;s)$ is a sum of products of cotangents, twisted by the characters, with the arguments $\pi(j+X_i(h))/m_i$. By \eqref{eq:twistdef}, these are the arguments of the Bernoulli functions in $\Phi_{\br}(\D)$. For trivial characters, $K(\D;s)=\sum_{h \bmod c}\prod_{i=1}^{n}\ka\bigl(a_i(h+z)/c+x_i\bigr)$.

\looseness=-1 Theorem~\ref{thmC} has the shape of \eqref{eq:Achar}, with an extra factor
$C/A_k$ in the $k$-th term. We prove it by integrating the periodized law over
the imaginary parts of the parameters $u_i$, and the factor $C/A_k$ is the
Jacobian of the change of variables from the imaginary parts of
$u_1,\dots,u_n$ to those of $(u_i)_{i\ne k}$ and $\sigma$. We also recover it
as the cusp $0$ of \eqref{eq:Achar} (Corollary~\ref{cor:cusp0}).
With trivial characters and small positive $s_i$, Theorem~\ref{thmC} becomes a
symmetric identity for products of $\ka$ (Corollary~\ref{cor:kappa}).
Expanding $\ka=\frac12(1-i\cot\pi\,\cdot\,)$ and inverting over subsets gives
Beck's reciprocity theorem for Dedekind cotangent sums of all orders
\cite[Theorem 2]{Bc03} (Corollary~\ref{cor:beck}). At non-generic shifts, the same steps, applied to Theorem~\ref{thmC} with its local terms, give Beck's law of order $0$ at all shifts (Corollary~\ref{cor:beck}), which contains Dieter's three-term law \cite[Theorem 2.3]{Di84}. Letting the shifts tend to
$0$ for pairwise coprime $A_0,\dots,A_n\in\N$ gives Zagier's reciprocity law for
higher-dimensional Dedekind sums \cite{Za73} in the form
\begin{equation}\label{eq:zag}
\sum_{j=0}^{n}\frac{1}{A_j}\sum_{f=1}^{A_j-1}\prod_{i\ne j}\cot\Bigl(\frac{\pi
A_if}{A_j}\Bigr)=[n\text{
even}]\,(-1)^{n/2}-\pi\Res_{z=0}\prod_{j=0}^{n}\cot(\pi A_jz)
\end{equation}
(Corollary~\ref{cor:zag}). For $n=2$ and $(A_0,A_1,A_2)=(1,h,k)$, the cotangent form
of the Dedekind sum turns \eqref{eq:zag} into Dedekind's law \eqref{eq:dedrec}. The laws of Dedekind and Zagier sit at the point where all shifts vanish, which
Theorems~\ref{thmB} and~\ref{thmC} both cover because they hold at all shifts. Table~\ref{tab:cot} lists the cotangent sums from the literature and their laws, each with the result that gives it.

\begin{sidewaystable}[p]
\caption{Cotangent sums and their reciprocity laws as cases of Theorem~\ref{thmC}, also at non-generic shifts, and of Corollary~\ref{cor:Ezero}. Here $\ka(Y)=\frac12(1-i\cot\pi Y)$, so that $\cot\pi Y=i(2\ka(Y)-1)$, and $Y_j=a_j(f+z_0)/a_0-z_j$. Except in the last row, Theorem~\ref{thmC} is taken with trivial characters and with $0<s_j<1$, where it is a law for sums of products of values of $\ka$.}\label{tab:cot}
\centering\fontsize{8}{9.5}\selectfont\setlength{\tabcolsep}{4pt}\renewcommand{\arraystretch}{1.25}
\begin{tabular}{@{}>{\raggedright\arraybackslash}p{4.6cm}>{\raggedright\arraybackslash}p{6.1cm}>{\raggedright\arraybackslash}p{2.7cm}>{\raggedright\arraybackslash}p{4.3cm}>{\raggedright\arraybackslash}p{3.6cm}@{}}
\toprule
Sum & In our notation & Original law & Case of & Hypotheses of the original\\
\midrule
Zagier \cite{Za73}, $d(a_0;a_1,\dots,a_d)$ & $\displaystyle\sum_{f=1}^{a_0-1}\prod_{j=1}^{d}\bigl(2\ka(a_jf/a_0)-1\bigr)$ & \eqref{eq:zag} & Corollary~\ref{cor:Ezero} with $c=0$, or Corollary~\ref{cor:zag}, the limit of zero shifts in Corollary~\ref{cor:beck} & pairwise coprime moduli, $d$ even, zero shifts\\
\addlinespace[5pt]
Bayad \cite{Ba04b}, $d(a_l;a_0,\dots,\check{a}_l,\dots,a_n;m,\varphi)$ & $\displaystyle\frac{1}{a_l}\sum_{f=1}^{a_l-1}\prod_{j}\bigl(i(2\ka(a_jf/a_l)-1)+c\bigr)$ with $c=\cot\pi\varphi$, the product over the moduli $a_j$ with $j\ne l$ and over $m$ moduli equal to $1$ & \cite[Th\'eor\`eme 2.1]{Ba04b} & Corollary~\ref{cor:Ezero} with $c_i=\cot\pi\varphi$ for all $i$ and with $m$ moduli equal to $1$ & pairwise coprime moduli $a_j>1$; $\varphi=k/d$ with $1\le k\le d-1$ and $d\ge2$ a divisor of $a_0+\dots+a_n+m$\\
\addlinespace[5pt]
Dieter \cite{Di84}, $\mathfrak e(a,b,c\mid x,y,z)$ & $\displaystyle-\frac1c\sum_{f \bmod c}\prod_{j=1}^{2}\bigl(2\ka(Y_j)-1\bigr)$ with $Y_1=a(f+z)/c-x$ and $Y_2=b(f+z)/c-y$, where a factor with $Y_j\in\Z$ is $0$ & \cite[Theorem 2.3]{Di84} & Theorem~\ref{thmC} for $\D=(a,b,c\mid -x,-y,z)$ (Corollary~\ref{cor:beck} and \eqref{eq:dieter}) & pairwise coprime moduli; all real shifts, with correction terms\\
\addlinespace[5pt]
Beck \cite{Bc03}, $\mathfrak c\Bigl(\begin{smallmatrix}a_0\,|&a_1&\cdots&a_d\\0\;\,|&0&\cdots&0\\z_0\,|&z_1&\cdots&z_d\end{smallmatrix}\Bigr)$ & $\displaystyle\frac{i^{d}}{a_0}\sum_{f \bmod a_0}\prod_{j=1}^{d}\bigl(2\ka(Y_j)-1\bigr)$ & \cite[Theorem 2]{Bc03} at order $0$ & Theorem~\ref{thmC} for $\D=(a_1,\dots,a_d,a_0\mid -z_1,\dots,-z_d,z_0)$ (Corollaries \ref{cor:kappa} and \ref{cor:beck}) & generic shifts\\
\addlinespace[5pt]
Beck \cite{Bc03}, $\mathfrak c\Bigl(\begin{smallmatrix}a_0\,|&a_1&\cdots&a_d\\m_0|&m_1&\cdots&m_d\\z_0\,|&z_1&\cdots&z_d\end{smallmatrix}\Bigr)$ & $\displaystyle\frac{i^{d}}{a_0^{m_0+1}}\sum_{f \bmod a_0}\prod_{j=1}^{d}\pi^{-m_j}(2\ka-1)^{(m_j)}(Y_j)$, with the derivatives of $2\ka-1$ of the orders $m_j$ & \cite[Theorem 2]{Bc03} & Theorem~\ref{thmC} for $\D=(a_1,\dots,a_d,a_0\mid -z_1,\dots,-z_d,z_0)$, differentiated in the shifts (Corollary~\ref{cor:beck}) & generic shifts\\
\addlinespace[5pt]
Bayad and Simsek \cite{BS11}, $\mathfrak C_k(A,X,\varphi)$ & $\displaystyle\frac{1}{a_k}\sum_{f \bmod a_k}\prod_{j\ne k}\bigl(i(2\ka(Y_j)-1)-c_j\bigr)$ with $c_j=\cot\pi\varphi_j$ and $Y_j=a_j(f+x_k)/a_k-x_j$ & \cite[Corollary 1.3]{BS11} & Theorem~\ref{thmC} for $D=\nobreak((a_j)_{j\ne k},a_k\mid(-x_j)_{j\ne k},x_k)$, via Corollary~\ref{cor:beck} applied to every subset of the columns (Remark~\ref{rem:BS}) & shifts with $a_jx_k-a_kx_j\notin\Z$; real~$\varphi_j\notin\Z$\\
\addlinespace[5pt]
Carlitz \cite{Ca54}, $s_n(h_1,\dots,h_n;k)$ & $\displaystyle\frac{(-1)^{n+1}}{k}\sum_{f=1}^{k-1}\ka(-f/k)\prod_{i=1}^{n}\ka(h_if/k)$ for $h_1,\dots,h_n$ prime to $k$ & \cite[Theorem 1]{Ca54} without the factor $k_n^{n-2}$ \cite[p.~105]{Ko07} & Theorem~\ref{thmC} for $\D=(k_1,\dots,k_n,1\mid0,\dots,0,0)$, via the law of Beck, Diaz and Robins with $t=1$ (Remark~\ref{rem:BDR}) & $k_1,\dots,k_n$ pairwise coprime, $n\ge2$; zero shifts\\
\addlinespace[5pt]
Kozuka \cite{Ko07}, $s^{(n)}_{m,\chi}(a_1,\dots,a_n;k)$ & $\displaystyle\frac{\overline\chi(k)}{k^{m}}\Bigl(\Bigl(-\frac12\Bigr)^{n}B_{m,\chi}+\sum_{f=1}^{k-1}\prod_{i=1}^{n}\bigl(-\ka(a_if/k)\bigr)\,\Bt_{m,\e(f/k),\chi}(0)\Bigr)$ for $a_1,\dots,a_n$ prime to $k$, with $B_{m,\chi}$ and $\Bt_{m,\lambda,\chi}$ as in \eqref{eq:tauB} and \eqref{eq:twistdef} & \cite[Theorem 2]{Ko07} & Theorem~\ref{thmC} for $\D=(a_1,\dots,a_n,1\mid0,\dots,0,z\mid\one,\dots,\one,\overline\chi)$ with $-1<s_i<0$, expanded in $z$ at $z=0$ (Remark~\ref{rem:kozuka}) & $a_1,\dots,a_n$ pairwise coprime and prime to the modulus of $\chi$; $\chi$ primitive, nontrivial; zero shifts\\
\bottomrule
\end{tabular}
\end{sidewaystable}

\clearpage

Theorems~\ref{thmB} and~\ref{thmC} also give laws in which a class number appears. For example, let $p\equiv3\pmod4$ be a prime with $p>3$, let $\psi(n)=(\frac np)$ be the Legendre symbol modulo $p$, and let $a,b,c\in\N$ be pairwise coprime and prime to $p$. Then (Corollary~\ref{cor:sawclassno})
\[
\sum_{j=1}^{p-1}\psi(j)\,\Bbc_1(aj/p)\,\Bbc_1(bj/p)\,\Bbc_1(cj/p)=\Sigma_a+\Sigma_b+\Sigma_c+\frac{B_{3,\psi}}{3p^2}\Bigl(\frac{bc\,\psi(a)}{a^2}+\frac{ca\,\psi(b)}{b^2}+\frac{ab\,\psi(c)}{c^2}\Bigr)-\frac{h(-p)}{4},
\]
and (Corollary~\ref{cor:classno})
\[
\sum_{j=1}^{p-1}\psi(j)\cot\frac{\pi aj}{p}\cot\frac{\pi bj}{p}\cot\frac{\pi cj}{p}
=-2\sqrt p\,\Bigl(\Sigma'_a+\Sigma'_b+\Sigma'_c-\frac{2B_{3,\psi}}{3abc}+\frac{a^2+b^2+c^2}{3abc}\,h(-p)\Bigr),
\]
where $h(-p)$ is the class number of $\Q(\sqrt{-p})$, $B_{3,\psi}$ is a generalized Bernoulli number, and $\Sigma_a,\Sigma_b,\Sigma_c$ and $\Sigma'_a,\Sigma'_b,\Sigma'_c$ are sums modulo $a$, $b$ and $c$, defined in Section~\ref{sec:classno}. In both laws, the class number enters through the generalized Bernoulli number $B_{1,\psi}=-h(-p)$. They parallel Rademacher's three-term law \cite[(30)]{Ra54},
\[
s(bc',a)+s(ca',b)+s(ab',c)=-\frac14+\frac{a^2+b^2+c^2}{12abc},
\]
where $a,b,c\in\N$ are pairwise coprime and the integers $a',b',c'$ satisfy $aa'\equiv1\pmod{bc}$, $bb'\equiv1\pmod{ca}$ and $cc'\equiv1\pmod{ab}$. In the first law, $-h(-p)/4$ takes the place of $-\frac14$, and in the second, the term \mbox{$(a^2+b^2+c^2)/(3abc)$} appears with $h(-p)$ as a factor.

\subsection{Relation to earlier work}\label{sec:earlier}
\begin{figure}[!ht]
\centering
\begin{tikzpicture}[
  box/.style={draw, rounded corners=2pt, align=center, font=\scriptsize, inner
sep=2.5pt, text width=2.5cm},
  sbox/.style={box, text width=2.2cm},
  arr/.style={-{Stealth[length=1.8mm]}, thick},
  darr/.style={-{Stealth[length=1.8mm]}, thick, dashed},
  lab/.style={fill=white, font=\tiny, inner sep=1pt, align=center}]
\node[box] (G) at (-4.8,-2.0) {Theorem~\ref{thm:gf}\\ $n$-variable\\ product formula};
\node[box, text width=2.9cm] (R) at (-0.35,-2.0) {Theorem~\ref{thm:R}\\ generating-function\\ law, with complex\\ Apostol parameters};
\node[box] (BC) at (4.4,-2.0) {Beck and Chavez\\ \cite[Theorem 2]{BC11}};
\node[box] (U) at (-6.7,-4.6) {\textbf{Corollary~\ref{thm:U}}\\ two-factor law,\\ all boundary terms};
\node[box, text width=2.9cm] (B) at (-2.4,-4.6) {\textbf{Theorem~\ref{thmB}}\\ sawtooth law,\\ with characters,\\ boundary terms =\\ continuous averages};
\node[box] (A) at (2.3,-4.6) {\textbf{Proposition~\ref{prop:tel}},\\ \textbf{Theorem~\ref{thmA}}\\ twisted elliptic\\ law, its cusps};
\node[box] (C) at (6.8,-4.6) {\textbf{Theorem~\ref{thmC}}\\ cotangent law,\\ with characters};
\node[box] (R7) at (-6.7,-7.0) {\cite[Theorem 7]{RJ},\\ two-variable\\ product formula};
\node[sbox] (IR) at (-3.3,-7.0) {\cite[Theorem 1]{IJNT},\\ \cite[Theorem 1]{RJ}};
\node[box] (NF) at (0.2,-7.0) {laws for newform\\ Dedekind sums\\ \cite{SVY20,Tr26},\\ Remark~\ref{rem:newform}};
\node[box] (Bk) at (6.8,-7.0) {Beck \cite[Theorem 2]{Bc03},\\ cotangent sums\\ of all orders};
\node[box, text width=2.0cm] (K2) at (-6.7,-8.9) {laws of Berndt,\\ Hardy-Berndt};
\node[box, text width=2.8cm] (K) at (-3.3,-8.9) {laws of Rademacher,\\ Apostol, Carlitz,\\ Hall-Wilson-Zagier};
\node[box] (DD) at (2.3,-8.9) {Dedekind's law\\ \eqref{eq:dedrec}};
\node[box] (Zg) at (6.8,-8.9) {Zagier \cite{Za73},\\ higher-dimensional\\ Dedekind sums};
\draw[arr] (G) -- (R);
\draw[arr] (R) -- (BC);
\draw[arr] (R) -- node[lab, pos=0.45, left=1pt]{Laurent\\ coefficients} (B);
\draw[arr] (R) -- node[lab, pos=0.4]{orbit sums} (A);
\draw[arr] (R) -- node[lab, pos=0.62]{integral over $\mathrm{Im}\,u$} (C);
\draw[darr] (A) -- node[lab, pos=0.5]{cusp $i\infty$} (B);
\draw[arr] (A) -- node[lab, pos=0.5]{cusp $0$} (C);
\draw[arr] (B) -- node[lab, above=1pt]{$n=2$} (U);
\draw[arr] (U) -- node[lab, pos=0.5]{$a=b=c=1$,\\ trivial characters} (R7);
\draw[arr] (U) -- (IR);
\draw[arr] (R7) -- (IR);
\draw[arr] (IR) -- (NF);
\draw[arr] (IR) -- (K2);
\draw[arr] (IR) -- (K);
\draw[arr] (K) -- (DD);
\draw[arr] (C) -- (Bk);
\draw[arr] (Bk) -- (Zg);
\draw[arr] (Zg) -- node[lab, pos=0.5]{$n=2$} (DD);
\end{tikzpicture}
\caption{The results and the reciprocity laws they contain. A solid arrow points
from a statement to one derived from it or contained in it, and the dashed arrow
marks an identification.}
\label{fig:structure}
\end{figure}
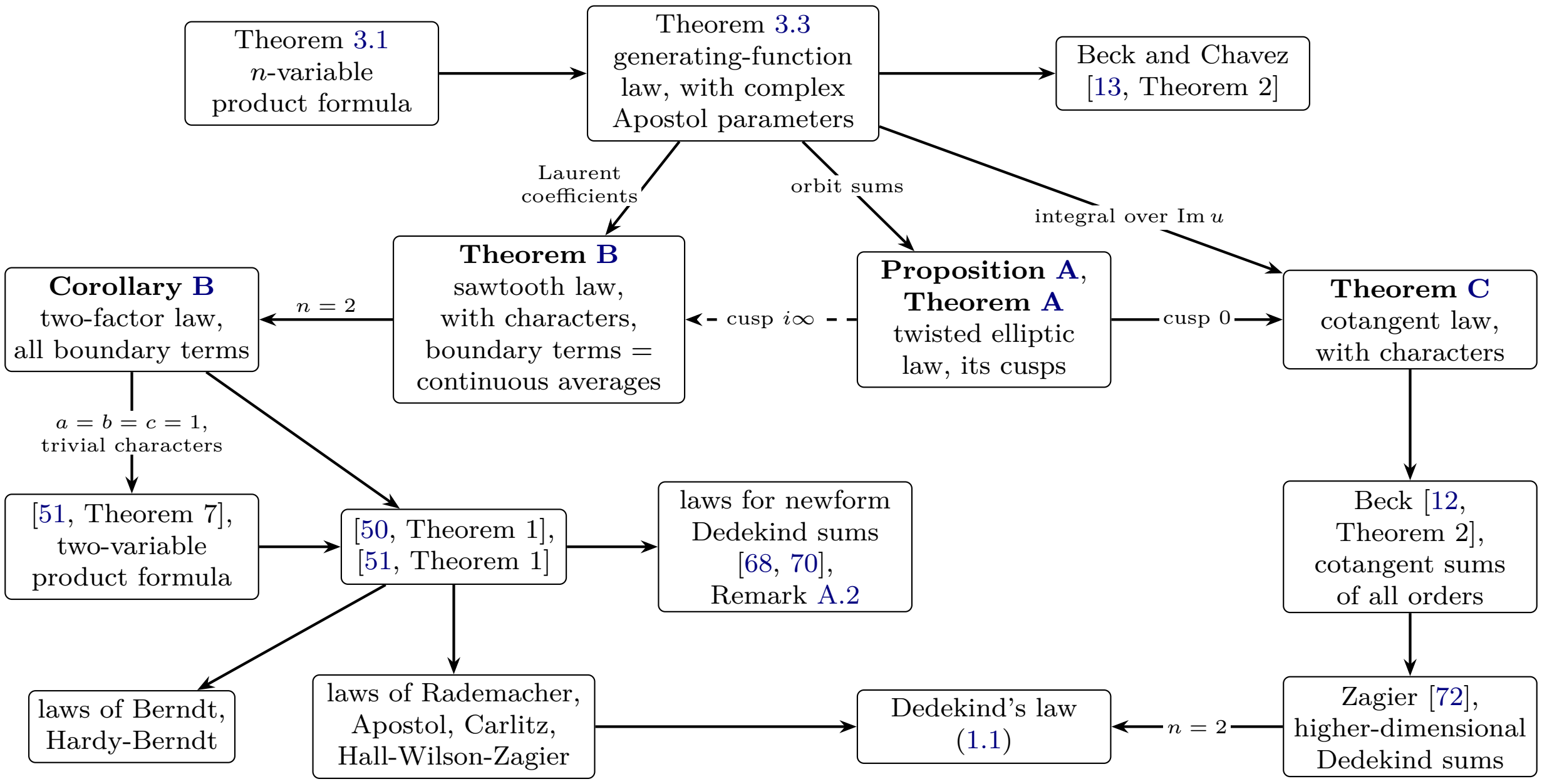

Figure~\ref{fig:structure} shows how the results depend on each other and which
known laws they contain.

The twisted elliptic law (Proposition~\ref{prop:tel}) comes from Theorem~\ref{thm:R} by
orbit sums, and at the cusp $i\infty$ it gives back Theorem~\ref{thm:R}, whose
coefficient form is Theorem~\ref{thmB} (Theorem~\ref{thmA}(i)). For $n=2$,
Theorem~\ref{thmB} gives Corollary~\ref{thm:U} (Section~\ref{sec:two}), whose case
$a=b=c=1$ with trivial characters is the two-variable product formula \cite[Theorem 7]{RJ} for
$\Bt$ and $\Bb$ (see \eqref{eq:RJ7}). The author originally derived \cite[Theorem 1]{RJ} and \cite[Theorem 1]{IJNT} from this formula and
its case $\lambda=\xi=1$ \cite[Lemma 6]{IJNT}, respectively. For the functions $\Bt$ and $\Bb$,
Corollary~\ref{thm:U} also contains \cite[Theorem 1]{IJNT} and \cite[Theorem 1]{RJ}
(Corollary~\ref{cor:special}), and through them the laws of Berndt and Hardy-Berndt, the laws for newform Dedekind sums (Remark~\ref{rem:newform}), and the laws of Rademacher, Apostol,
Carlitz and Hall-Wilson-Zagier, which contain Dedekind's law \eqref{eq:dedrec}. At
the cusp $0$, the twisted elliptic law gives Theorem~\ref{thmC}
(Theorem~\ref{thmA}(ii)), which contains Beck's law for cotangent sums of all
orders (Corollary~\ref{cor:beck}). Letting the shifts tend to $0$ in Beck's law gives
Zagier's law (Corollary~\ref{cor:zag}), whose case $n=2$ is Dedekind's law. The paths from the two cusps of Theorem~\ref{thmA} meet at Dedekind's law.

The untwisted forms of several of these results are due to Bayad and Raouj. Bayad \cite[Theorem 4.1]{Bay19} proved a reciprocity law for multiple elliptic Dedekind sums, which contains the elliptic law \eqref{eq:ellaw} and follows from it (Remark~\ref{rem:bayad41}). At the single cusp $i\infty$, he obtained untwisted laws of both kinds from different configurations of torsion points \cite[Theorems 4.4 and 4.9]{Bay19} (Remarks~\ref{rem:BS} and~\ref{rem:bayad49}). His law \cite[Theorem 4.9]{Bay19} is the generating-function law (Theorem~\ref{thm:R}) for $n\ge2$, trivial characters, Apostol parameters $1$ and generic shifts. At non-generic shifts, his law for multiple Dedekind-Rademacher sums formed with the functions $\Bb$ has correction terms that contain cotangent sums with auxiliary moduli and shifts. Outside two special cases \cite[Corollaries 4.10 and 4.11]{Bay19}, it gives the correction terms only as sums. Bayad and Raouj \cite[Theorem 7]{BR23} proved Beck's cotangent law of all orders at all shifts, for at least three pairwise coprime moduli, with the local terms in closed form (Section~\ref{sec:nongeneric}). Earlier, Beck and Chavez \cite{BC11} proved the generating-function law for pairwise coprime moduli and generic shifts, which they note is implicit in the work of Sczech \cite{Sc84,Sc93}. In the same year, Bayad and Simsek \cite[Theorem 1.4 with $N=1$]{BS11} obtained it from their elliptic law for sums over the full torsion \cite[Theorem 1.1]{BS11}. For its relation to the cocycles constructed by Shintani's method, see the end of Section~\ref{sec:gfprod}. A case of Lemma~\ref{lem:cont} is due to Torres-Nova \cite{TN25} (Remark~\ref{rem:average}). Characters do not occur in these papers.

Our main result is Theorem~\ref{thmA}, which describes the twisted elliptic law (Proposition~\ref{prop:tel}), the law with Dirichlet characters, at all cusps. One law gives the sawtooth law at $i\infty$ and the cotangent law at $0$, with characters on every column. At every other cusp, only laws of these two kinds occur, and the limit is explicit. At the cusp $a_\gamma/c_\gamma$, the cotangent laws have moduli among the numbers $\gcd(a_\gamma,A_i)$ and $\gcd(a_\gamma,C)$, and the generating-function law has the moduli $A_i/\gcd(a_\gamma,A_i)$ and $C/\gcd(a_\gamma,C)$. Theorem~\ref{thmA} holds at all shifts. Without characters, the twisted elliptic law is the elliptic law \eqref{eq:ellaw}, which is equivalent to the cocycle relation of the elliptic cocycle of Charollois (Remark~\ref{rem:charollois}). At non-generic shifts, the twisted elliptic law and the cotangent law still hold once the terms with a factor at a pole are left out and one local term is added at each point where poles meet (Proposition~\ref{prop:tel} and Theorem~\ref{thmC}). The sawtooth law for the functions $\Bt$ needs no extra terms. Also new are the description of the
boundary terms as Gauss sums $G(\chi,\gamma)$ times continuous averages
(Theorem~\ref{thmB}), the closed form of the correction terms in Bayad's law \cite[Theorem 4.9]{Bay19} for all lattices that occur and any number of factors (Theorem~\ref{thm:twofam} and Remark~\ref{rem:bayad49}), and the applications in
Sections~\ref{sec:recip}, \ref{sec:two} and \ref{sec:cot}. Among them is the
two-factor law of Corollary~\ref{thm:U}, which unifies the author's laws with three Dirichlet
characters \cite{IJNT} and with Apostol-Bernoulli functions \cite{RJ}, and which we derive from Theorem~\ref{thmB}. Since the twisted functions are
finite linear combinations of untwisted ones, this two-factor law could also be
derived from the author's law \cite[Theorem 1]{RJ}, by expanding every factor and collecting the terms. Corollary~\ref{thm:U} states the result in closed form, with the characters in the sums themselves and the Gauss sums in the boundary terms, and
the law specializes term by term to both \cite[Theorem 1]{IJNT} and \cite[Theorem
1]{RJ} (Corollary~\ref{cor:special}).

Two-factor laws with characters were also
studied by Da\u{g}l\i{} and Can \cite{DC15}, by Can \cite{Can20}, and by He \cite{He26}, who uses Fourier series; their
reciprocity formulas are special cases of \cite[Theorem 1]{IJNT}, hence of
Corollary~\ref{thm:U}. The reciprocity law of Bayad and Raouj for multiple Dedekind-Rademacher sums \cite{BR10,BR11} is equivalent to the closed form in Corollary~\ref{cor:Einfty}, as noted there. With trivial characters and pairwise coprime moduli, the limit of Theorem~\ref{thmC} at zero shifts is the reciprocity law of Beck, Diaz and Robins for Fourier-Dedekind sums \cite[Theorem 8]{BDR02}, whose twists are of the same kind as the factors $\e(\fl{s}Y)$ in $L(Y;s)$ (Remark~\ref{rem:BDR}). The first-order law of
Corollary~\ref{cor:firstorder} is of a different kind, since there the Apostol
parameters are fixed and are not the summation variable.

Elliptic analogs of Dedekind sums and their reciprocity laws were also studied by
Sczech \cite{Sc84} for imaginary quadratic fields, by Egami \cite{Eg95} and
Bayad \cite{Ba01,Ba04} for Zagier's higher-dimensional Dedekind sums, and by Fukuhara and Yui
\cite{FY04} and Machide \cite{Ma06} for the sums of Apostol and of Hall-Wilson-Zagier, respectively.
Asano \cite{As07} computed the limits of the sums of \cite{Ba01} at division points as $\mathrm{Im}\,\tau\to\infty$ and proved a reciprocity law for them. We do not treat these laws here.

The elliptic law \eqref{eq:ellaw} holds for all $A_0,\dots,A_n\in\N$, and it
reduces to the case in which they have no common factor
(Remark~\ref{rem:charollois}). In that case, its average over the translates
$p_i\mapsto p_i-k_i/A_i$ is the cocycle relation, on the images of
$e_0,\dots,e_n$ in $\Z^{n+1}/\Z A$, of the elliptic cocycle of Charollois, announced in
\cite[\S3]{CS16} and defined in \cite[Definition 2.1.1]{Zh20}, which is built from products of
$n$ Kronecker theta functions. Its cocycle relation for all nonzero vectors reduces to these configurations, so it follows from \eqref{eq:ellaw} (Remark~\ref{rem:charollois}). For $A=(1,\dots,1)$, no average is needed, and
\eqref{eq:ellaw} itself is, after a linear change of variables, the cocycle
relation on a unimodular simplex. For $n=2$, this case is the Fay trisecant identity in
the form \cite[(13)]{CS16}. Conversely, by a second distribution relation (Lemma~\ref{lem:FAz}), \eqref{eq:ellaw} for any $A$ is a linear combination of its case $A=(1,\dots,1)$ (Remark~\ref{rem:charollois}). So the elliptic law and the cocycle relation of the elliptic cocycle are equivalent, and by Lemma~\ref{lem:twistcusps}, the twisted elliptic law is a linear combination of cases of the elliptic law. What the twisted law adds is a closed form with characters. The characters stand on every column and on the summation variable. The laws with characters of Berndt \cite{Be73}, of Cenkci, Can and Kurt \cite{CCK07} and of Can \cite{Can20} in Table~\ref{tab:data} are special cases of Corollary~\ref{thm:U}, which comes from the cusp $i\infty$. So are the exchange laws for the newform Dedekind sums of Stucker, Vennos and Young \cite{SVY20} and of Tranbarger \cite{Tr26}. At the cusp $0$, Kozuka's law for multiple Dedekind sums attached to a Dirichlet character \mbox{\cite[Theorem~2]{Ko07}}, which belong to the cotangent family (Table~\ref{tab:cot}), follows from Theorem~\ref{thmC} (Remark~\ref{rem:kozuka}).

\subsection{Organization of the paper}
The layout of this paper is as follows. Section~\ref{sec:prelim} collects the properties of the twisted functions.
Section~\ref{sec:recip} proves the sawtooth law (Theorem~\ref{thmB}), Section~\ref{sec:two} the
two-factor law (Corollary~\ref{thm:U}), and Section~\ref{sec:cot} the cotangent law (Theorem~\ref{thmC}), also at non-generic shifts, and two laws with a class number (Corollaries~\ref{cor:sawclassno} and~\ref{cor:classno}).
Section~\ref{sec:ell} proves the twisted elliptic law (Proposition~\ref{prop:tel}), also at non-generic shifts, and Theorem~\ref{thmA}(i) and (ii).
Section~\ref{sec:zero} proves the elliptic law \eqref{eq:ellaw} by the
residue theorem and the law at zero shifts (Theorem~\ref{thm:E}). Section~\ref{sec:cusps}
treats the other cusps and proves Theorem~\ref{thmA}(iii), and Appendix~\ref{app:earlier} shows how the earlier laws follow from ours.

\section{Twisted Apostol-Bernoulli functions}\label{sec:prelim}

\subsection{Apostol-Bernoulli polynomials and functions}
For $\lambda\in\C^\times$, the Apostol-Bernoulli polynomials of the introduction
have the generating function
\begin{equation}\label{eq:ABgf}
\frac{te^{xt}}{\lambda
e^t-1}=\sum_{N=0}^{\infty}\cB_{N,\lambda}(x)\frac{t^{N}}{N!}\qquad(|t|<2\pi\text{
if }\lambda=1,\ |t|<|\log\lambda|\text{ if }\lambda\ne1),
\end{equation}
with the principal branch of the logarithm. Thus $\cB_{N,1}=B_{N}$ is the
Bernoulli polynomial, $\cB_{0,\lambda}=[\lambda=1]$, and
$\cB_{1,\lambda}=1/(\lambda-1)$ for $\lambda\ne1$. The functions
$\Bt_{N,\lambda}$ and $\Bb_{N,\lambda}$ are defined in \eqref{eq:ABfun}.
Throughout, $\bB$ denotes one of $\cB,\Bt,\Bb$, as indicated.

\begin{lemma}[{\cite[Proposition 3 and (2.3)]{RJ}}]\label{lem:basic}
Let $N\ge0$, $x\in\R$ and $\lambda\in\C^\times$, with $\cB_{N,\lambda}$ as in \eqref{eq:ABgf} and $\Bt_{N,\lambda}$, $\Bb_{N,\lambda}$ as in \eqref{eq:ABfun}.
\begin{enumerate}[label=\textup{(\alph*)},leftmargin=*]
\item For $\bB=\Bt,\Bb$, $\bB_{N,\lambda}(x+1)=\lambda^{-1}\bB_{N,\lambda}(x)$.
\item For $\bB=\cB,\Bt,\Bb$ and $a\in\N$,
$a^{N-1}\sum_{\mu=0}^{a-1}\lambda^{\mu}\bB_{N,\lambda^a}(x+\mu/a)=\bB_{N,\lambda}(ax)$.
\item $\Bb_{N,\lambda}(-x)=(-1)^{N}\Bb_{N,\lambda^{-1}}(x)$ and
$\Bt_{N,\lambda}(-x)=(-1)^{N}\Bt_{N,\lambda^{-1}}(x)-[N=1]\,[x\in\Z]\,\lambda^{x}$.
\end{enumerate}
\end{lemma}

Part (a) is immediate from \eqref{eq:ABfun}. For $\bB=\cB$ and $\bB=\Bt$, we use
the generating functions
\begin{equation}\label{eq:kernel}
F^{\cB}_\lambda(X;u)=\sum_{N\ge0}\cB_{N,\lambda}(X)\frac{u^{N-1}}{N!}=\frac{e^{Xu}}{\lambda
e^u-1},\qquad F_\lambda(X;u)=\sum_{N\ge0}\Bt_{N,\lambda}(X)\frac{u^{N-1}}{N!}=\frac{\lambda^{-\fl{X}}e^{\{X\}u}}{\lambda
e^u-1},
\end{equation}
which we regard as meromorphic functions of $u\in\C$. Each has at most a simple
pole at $u=0$, and it has one exactly when $\lambda=1$. By
Lemma~\ref{lem:basic}(a), $F_\lambda(X+1;u)=\lambda^{-1}F_\lambda(X;u)$.

\subsection{Twisting}
Let $\psi$ be a Dirichlet character modulo $m$, let $\lambda\in\C^\times$, and let $\bB=\Bt$ or $\Bb$, as in \eqref{eq:ABfun}. For $N\ge0$, recall that the twisted Apostol-Bernoulli function of \eqref{eq:twistdef} is
\[
\bB_{N,\lambda,\psi}(x)=m^{N-1}\sum_{j \bmod m}\psi(j)\,\lambda^{j}\,\bB_{N,\lambda^{m}}\Bigl(\frac{j+x}{m}\Bigr)\qquad(x\in\R).
\]
By Lemma~\ref{lem:basic}(a), the summand in \eqref{eq:twistdef} is periodic in
$j$ with period $m$, so the sum may be taken over any complete residue system.
The normalization \eqref{eq:twistdef} differs from that of \cite{INT}, where
$\psi$ is evaluated at $j+x$. Ours is defined for all real $x$, which the
reciprocity laws require. We also use the generating function
\begin{equation}\label{eq:twistgf}
F_{\lambda,\psi}(x;w)=\sum_{N\ge0}\Bt_{N,\lambda,\psi}(x)\frac{w^{N-1}}{N!}=\sum_{j=0}^{m-1}\psi(j)\lambda^{j}F_{\lambda^m}\Bigl(\frac{j+x}{m};mw\Bigr).
\end{equation}

\begin{proposition}\label{prop:twist}
Let $\psi$ be a Dirichlet character modulo $m$, $\lambda,\alpha\in\C^\times$, $N\ge0$, $x,Y\in\R$, $a\in\N$, and $\bB=\Bt$ or $\Bb$, and let $\bB_{N,\lambda,\psi}$ be as in \eqref{eq:twistdef} and $G$ as in \eqref{eq:notation}.
\begin{enumerate}[label=\textup{(P\arabic*)},leftmargin=*]
\setcounter{enumi}{-1}
\item $\bB_{0,\lambda,\psi}(x)=[\lambda^m=1]\,G(\psi,\lambda)/m$.
\item $\bB_{N,\lambda,\psi}(x+m)=\lambda^{-m}\bB_{N,\lambda,\psi}(x)$.
\item $\bB_{N,\lambda,\psi}(-x)=(-1)^{N}\psi(-1)\bB_{N,\lambda^{-1},\psi}(x)-[\bB=\Bt]\,[N=1]\,[x\in\Z]\,\psi(x)\lambda^{x}$.
\item $\displaystyle\sum_{f \bmod
am}\psi(f)\,\alpha^{f}\,\bB_{N,\alpha^{am}}\Bigl(\frac{f+x}{am}+Y\Bigr)=(am)^{1-N}\,\bB_{N,\alpha,\psi}(x+amY)$,
and the summand is periodic in $f$ with period $am$.
\end{enumerate}
Moreover, with $F_\lambda$ as in \eqref{eq:kernel} and $F_{\lambda,\psi}$ as in \eqref{eq:twistgf}, as meromorphic functions of $u$,
\begin{equation}\label{eq:Raabegf}
\sum_{f=0}^{am-1}\psi(f)\,\alpha^{f}\,F_{\alpha^{am}}\Bigl(\frac{f+x}{am}+Y;u\Bigr)=F_{\alpha,\psi}\Bigl(x+amY;\frac{u}{am}\Bigr),
\end{equation}
and $F_{\lambda,\psi}(x+m;w)=\lambda^{-m}F_{\lambda,\psi}(x;w)$.
\end{proposition}

\begin{proof}
(P0) and (P1) follow from \eqref{eq:twistdef}, since $\bB_{0,\mu}=[\mu=1]$ and by Lemma~\ref{lem:basic}(a) with $\lambda^m$. For (P2), apply Lemma~\ref{lem:basic}(c) with $\lambda^m$ to the terms of \eqref{eq:twistdef} at $-x$ and replace $j$ by $-j$. The last term of (P2) comes from $j\equiv x\pmod m$. For (P3), write $f=j+m\mu$ with $0\le j<m$ and $0\le\mu<a$, and apply Lemma~\ref{lem:basic}(b) with $\lambda=\alpha^m$ to the sum over $\mu$. The periodicity follows from Lemma~\ref{lem:basic}(a). Identity \eqref{eq:Raabegf} is (P3) for $\bB=\Bt$, read as an identity of Laurent coefficients at $u=0$, and the last statement follows from (P1).
\end{proof}

\subsection{Periodized functions}
The functions $P_{u,\psi}(X)=\e(uX)\Bt_{1,\e(u),\psi}(X)$ of the introduction
combine an Apostol parameter and a generating variable into one complex number.

\begin{lemma}\label{lem:Pfun}
Let $\psi$ be a character modulo $m$, let $u\in\C$ with $\e(mu)\ne1$, and for $X\in\R$, let $P_{u,\psi}(X)=\e(uX)\,\Bt_{1,\e(u),\psi}(X)$ be the first expression in \eqref{eq:PE}, with $\Bt_{1,\lambda,\psi}$ as in \eqref{eq:twistdef}.
\begin{enumerate}[label=\textup{(\alph*)},leftmargin=*]
\item $P_{u,\psi}(X)=\sum_{j \bmod m}\psi(j)\,P_{mu}\bigl(\frac{j+X}{m}\bigr)$,
where $P_v(Y)=\e(v\{Y\})/(\e(v)-1)$, and $P_{u,\psi}(X+m)=P_{u,\psi}(X)$.
\item If $\ell,w\in\C$ and $u=\ell+w/(2\pi i)$, then, with $F_{\lambda,\psi}$ as in \eqref{eq:twistgf}, $P_{u,\psi}(X)=\e(\ell
X)F_{\e(\ell),\psi}(X;w)$. Equivalently, for $\lambda\in\C^\times$ with
$(\lambda e^w)^m\ne1$, we have $F_{\lambda,\psi}(X;w)=e^{Xw}\,\Bt_{1,\lambda
e^{w},\psi}(X)$.
\end{enumerate}
\end{lemma}

\begin{proof}
For $\mu\ne1$, we have $\Bt_{1,\mu}(Y)=\mu^{-\fl{Y}}/(\mu-1)$, so
$\e(vY)\Bt_{1,\e(v)}(Y)=\e(v\{Y\})/(\e(v)-1)=P_v(Y)$, a function of period $1$.
With \eqref{eq:twistdef} for $N=1$ and $\lambda=\e(u)$, this gives (a), since
$\e(uX)\e(u)^j=\e(mu\cdot(j+X)/m)$. For (b) with $m=1$, we have $\e(\ell
X)F_{\e(\ell)}(X;w)=P_u(X)$ by \eqref{eq:kernel}, and the general case follows from
\eqref{eq:twistgf} and (a). The second form of (b) is the case $\lambda=\e(\ell)$.
\end{proof}

\section{The sawtooth law}\label{sec:recip}

\subsection{Products of generating functions}\label{sec:gfprod}
For two factors, the identity \eqref{eq:master} of the introduction is the
partial fraction decomposition of $1/((\lambda e^u-1)(\xi e^v-1))$ behind the
reciprocity laws of \cite{IJNT,RJ} (see \cite[Lemma 6]{IJNT} and \cite[Theorem
7]{RJ}). It is a form of the finite version of Euler's product expansion of
$(1+x_1)\cdots(1+x_n)$, which He, Araci and Srivastava \cite{HAS16} used to
obtain identities for convolution sums of products of Apostol-type polynomials
with different parameters. Our starting point is to keep a separate variable $u_i$ for each factor.

\begin{theorem}[product formula]\label{thm:gf}
Let $\lambda_1,\dots,\lambda_n\in\C^\times$, $\Lambda=\lambda_1\cdots\lambda_n$,
$X_1,\dots,X_n\in\R$, and $U=u_1+\dots+u_n$. Let $F$ denote either the
polynomial kernel $F^{\cB}$ or the $\Bt$ kernel of \eqref{eq:kernel}. Then
\begin{equation}\label{eq:star}
\prod_{i=1}^{n}F_{\lambda_i}(X_i;u_i)=\sum_{k=1}^{n}F_{\Lambda}(X_k;U)\prod_{i<k}F_{\lambda_i}(X_i-X_k;u_i)\prod_{i>k}\bigl(-F_{\lambda_i^{-1}}(X_k-X_i;-u_i)\bigr)
\end{equation}
as meromorphic functions of $(u_1,\dots,u_n)\in\C^n$.
\end{theorem}

\begin{proof}
Put $E_i=\lambda_ie^{u_i}$, so that $E_1\cdots E_n=\Lambda e^{U}$. For the
polynomial kernel, $-F^{\cB}_{\lambda^{-1}}(-Y;-u)=e^{Yu}\lambda e^u/(\lambda
e^u-1)$, so the $k$-th term on the right of \eqref{eq:star} equals
\[
\frac{e^{X_kU}}{\Lambda
e^U-1}\prod_{i<k}\frac{e^{(X_i-X_k)u_i}}{E_i-1}\prod_{i>k}\frac{e^{(X_i-X_k)u_i}E_i}{E_i-1}=e^{\sum_iX_iu_i}\,\frac{1}{E_1\cdots
E_n-1}\prod_{i<k}\frac{1}{E_i-1}\prod_{i>k}\frac{E_i}{E_i-1},
\]
and \eqref{eq:master} shows that the sum over $k$ is
$e^{\sum_iX_iu_i}\prod_i(E_i-1)^{-1}$, the left side.

For the $\Bt$ kernel, we first record two expansions. Let $|\lambda e^u|>1$.
Summing geometric series from $\nu=\fl{X}+1$ and from $\nu=\lceil
Y\rceil=-\fl{-Y}$ respectively, we find
\begin{equation}\label{eq:latticeF}
F_\lambda(X;u)=\sum_{\substack{\nu\in\Z\\ \nu>X}}\lambda^{-\nu}e^{(X-\nu)u},\qquad
-F_{\lambda^{-1}}(-Y;-u)=\sum_{\substack{\nu\in\Z\\ \nu\ge
Y}}\lambda^{-\nu}e^{(Y-\nu)u}.
\end{equation}
For the second, both sides equal $\lambda^{\fl{-Y}+1}e^{(1-\{-Y\})u}/(\lambda
e^u-1)$, because $Y+\fl{-Y}=-\{-Y\}$. Now let $u$ lie in the nonempty open set
$\Omega=\{u\in\C^n:|\lambda_ie^{u_i}|>1\text{ for all }i\}$. Then $|\Lambda
e^U|>1$ as well, and by \eqref{eq:latticeF}, the left side of \eqref{eq:star} is
the absolutely convergent sum of $\prod_i\lambda_i^{-\nu_i}e^{(X_i-\nu_i)u_i}$
over all $\nu\in\Z^n$ with $\nu_i>X_i$ for every $i$. Put $t_i=\nu_i-X_i>0$, and
let $k$ be the smallest index with $t_k=\min_it_i$. Then $t_i>t_k$ for $i<k$ and
$t_i\ge t_k$ for $i>k$, and conversely these inequalities, together with
$t_k>0$, determine $k$. Writing $\nu_i=\nu_k+\mu_i$ for $i\ne k$, the points
with a given $k$ correspond bijectively to $\nu_k>X_k$ and integers $\mu_i$ with
$\mu_i>X_i-X_k$ for $i<k$ and $\mu_i\ge X_i-X_k$ for $i>k$, and
\[
\prod_{i=1}^n\lambda_i^{-\nu_i}e^{(X_i-\nu_i)u_i}=\Lambda^{-\nu_k}e^{(X_k-\nu_k)U}\prod_{i\ne
k}\lambda_i^{-\mu_i}e^{(X_i-X_k-\mu_i)u_i}.
\]
Summing over $\nu_k$ and the $\mu_i$ with \eqref{eq:latticeF}, we get the $k$-th
term of \eqref{eq:star}. Hence \eqref{eq:star} holds on $\Omega$. After
multiplication by $\prod_i(\lambda_ie^{u_i}-1)\cdot(\Lambda e^U-1)$, both sides
are entire functions on $\C^n$ that agree on $\Omega$, so they agree everywhere.
\end{proof}

The second part of this proof is a cone decomposition in the sense of Shintani \cite{Sh76}: the orthant $t_1,\dots,t_n>0$ is cut into the $n$ cones on which a given coordinate is the smallest, and \eqref{eq:star} is the resulting relation among the generating functions of the lattice points of these cones. The cocycles constructed by Shintani's method are built from such generating functions of cones, by Solomon \cite{So98} on $PGL_2(\Q)$, by Hu and Solomon \cite{HS01} on $PGL_3(\Q)$, and by Hill \cite{Hi07} and Charollois, Dasgupta and Greenberg \cite{CDG15} on $GL_n(\Q)$, and reciprocity laws for Dedekind sums and for higher-dimensional Dedekind sums have been derived by this method (see \cite{So98,HS01,Ch00} and \cite[\S2]{Hi07}). By \cite{CDG15}, the Shintani cocycle and the Eisenstein cocycle of Sczech \cite{Sc93} differ by an explicit coboundary and a polar cocycle.

For $n=2$, comparing Laurent coefficients in \eqref{eq:star}, we obtain the product
formula \cite[Theorem 7]{RJ} (see \eqref{eq:RJ7} below) in the case
$\lambda_1\lambda_2\ne1$, for the polynomials and for the functions $\Bt$. For
polynomials, it is due to He and Wang \cite[Corollary 3.5]{HW12}. For all $\lambda_1,\lambda_2$ and for the functions $\Bt$ and $\Bb$, it is a case of Corollary~\ref{thm:U}.

\subsection{The generating-function law}
In the rest of this section, $\bB=\Bt$, and $\D$ is an $n$-datum as in
\eqref{eq:datum}, with $a_i\in\Z$, $c\in\N$, $A_i=a_im_i$, $C=cm_0$ and
condition \eqref{eq:Cn}. Its generating function is
\begin{equation}\label{eq:GD}
\cG_{\D}(w_1,\dots,w_n)=\sum_{h \bmod
C}\chi(h)\,\gamma^{h}\prod_{i=1}^{n}F_{\alpha_i,\psi_i}\bigl(X_i(h);w_i\bigr)=\sum_{\br\in\Z_{\ge0}^n}\Phi_{\br}(\D)\prod_{i=1}^{n}\frac{w_i^{r_i-1}}{r_i!},
\end{equation}
a meromorphic function on $\C^n$. The expansion on the right is its Laurent
expansion at $0$.

\begin{lemma}\label{lem:period}
For every $n$-datum $\D$ as in \eqref{eq:datum} and \eqref{eq:Cn}, the summands in \eqref{eq:Phidef} and \eqref{eq:GD} are periodic in $h$ with period $C$, and every rotation $\D_k$ of \eqref{eq:rot} satisfies \eqref{eq:Cn}.
\end{lemma}

\begin{proof}
Replacing $h$ by $h+C$ adds $A_i=a_im_i$ to the argument of the $i$-th factor,
which by (P1) multiplies it by $\alpha_i^{-A_i}$, while $\gamma^h$ acquires
$\gamma^C$. The product of these factors is $1$ by \eqref{eq:Cn}. For $\D_k$,
condition \eqref{eq:Cn} reads
$\prod_{i<k}\alpha_i^{-A_i}\prod_{i>k}(\alpha_i^{-1})^{A_i}\gamma^{C}=\alpha_k^{A_k}$,
which is \eqref{eq:Cn} for $\D$.
\end{proof}

\begin{theorem}[generating-function law]\label{thm:R}
\emergencystretch=1em
Let $\D$ be an $n$-datum as in \eqref{eq:datum} and \eqref{eq:Cn} with $a_1,\dots,a_n\in\N$, and let $\cG$ be as in \eqref{eq:GD}, $\D_k$ as in \eqref{eq:rot} and $\ve_k$ as in \eqref{eq:notation}. Then, as meromorphic functions of $w\in\C^n$ and with $W=C^{-1}\sum_{i=1}^{n}A_iw_i$,
\[
\cG_{\D}(w_1,\dots,w_n)=\sum_{k=1}^{n}\ve_k\,\cG_{\D_k}(w_1,\dots,w_{k-1},-w_{k+1},\dots,-w_n,W).
\]
\end{theorem}

\begin{proof}
Let $0\le f_i<A_i$ for $1\le i\le n$ and $0\le h<C$ be integers. Apply
\eqref{eq:star} (with the $\Bt$ kernel) to $\lambda_i=\alpha_i^{A_i}$,
$u_i=A_iw_i$ and
\[
X_i=\frac{f_i+x_i}{A_i}+\frac{h+z}{C}.
\]
Then $\Lambda=\gamma^{C}$ by \eqref{eq:Cn} and $U=CW$. Multiply by
$\chi(h)\gamma^h\prod_i\psi_i(f_i)\alpha_i^{f_i}$ and sum over all
$f_1,\dots,f_n,h$. On the left, applying \eqref{eq:Raabegf} to each $f_i$-sum,
with $Y=(h+z)/C$, we get $\cG_{\D}(w)$.

On the right, fix $k$ and put $\theta=(f_k+x_k)/A_k$. Then $X_k=\theta+(h+z)/C$
and $X_i-X_k=(f_i+x_i)/A_i-\theta$, so only the factor $F_{\gamma^C}(X_k;CW)$
depends on $h$, and by \eqref{eq:Raabegf} (for the character $\chi$ modulo
$m_0$),
\[
\sum_{h=0}^{C-1}\chi(h)\gamma^{h}F_{\gamma^{C}}\Bigl(\frac{h+z}{C}+\theta;CW\Bigr)=F_{\gamma,\chi}(z+C\theta;W).
\]
For $i<k$, we have
$\sum_{f_i}\psi_i(f_i)\alpha_i^{f_i}F_{\alpha_i^{A_i}}((f_i+x_i)/A_i-\theta;A_iw_i)=F_{\alpha_i,\psi_i}(x_i-A_i\theta;w_i)$ by \eqref{eq:Raabegf}.
For $i>k$, the summand
$\psi_i(f_i)\alpha_i^{f_i}F_{\alpha_i^{-A_i}}(\theta-(f_i+x_i)/A_i;-A_iw_i)$ is
periodic in $f_i$ with period $A_i$, by Lemma~\ref{lem:basic}(a); replacing
$f_i$ by $-f_i$ and applying \eqref{eq:Raabegf} with $\alpha_i^{-1}$, we get
\[
\sum_{f_i}\psi_i(f_i)\alpha_i^{f_i}F_{\alpha_i^{-A_i}}\Bigl(\theta-\frac{f_i+x_i}{A_i};-A_iw_i\Bigr)=\psi_i(-1)\,F_{\alpha_i^{-1},\psi_i}(A_i\theta-x_i;-w_i).
\]
Collecting the signs $-1$ of the factors with $i>k$, the $k$-th term becomes
$\ve_k$ times
\[
\sum_{f_k=0}^{A_k-1}\psi_k(f_k)\alpha_k^{f_k}\prod_{i<k}F_{\alpha_i,\psi_i}(x_i-A_i\theta;w_i)\prod_{i>k}F_{\alpha_i^{-1},\psi_i}(A_i\theta-x_i;-w_i)\;F_{\gamma,\chi}(z+C\theta;W),
\]
which is $\cG_{\D_k}(w_1,\dots,w_{k-1},-w_{k+1},\dots,-w_n,W)$ by \eqref{eq:rot}
and \eqref{eq:GD}. By Lemma~\ref{lem:period} for $\D_k$, the sum over $0\le
f_k<A_k$ may be read as a sum modulo $A_k$.
\end{proof}

\subsection{Boundary terms}
The boundary terms come from the pole of $F_{\gamma,\chi}(X;W)$ at $W=0$. To
evaluate them, we need a continuous version of Theorem~\ref{thm:R}, in which the
summation over $h$ is replaced by an integral. For $1\le k\le n$, let
$\D_k^\flat$ be the array obtained from $\D_k$ by deleting the column
$(c,z,\chi,\gamma)$. Its generating function is
\begin{equation}\label{eq:GDflat}
\cG_{\D_k^\flat}(v)=\sum_{f \bmod
A_k}\psi_k(f)\,\alpha_k^{f}\prod_{i<k}F_{\alpha_i,\psi_i}(x_i-A_i\theta_f;v_i)\prod_{i>k}F_{\alpha_i^{-1},\psi_i}(A_i\theta_f-x_i;v_i),
\end{equation}
and its summand is periodic in $f$ with period $A_k$ when
$\alpha_1^{A_1}\cdots\alpha_n^{A_n}=1$, by the argument of
Lemma~\ref{lem:period}.

\begin{lemma}\label{lem:cont}
Let $\D$ be an $n$-datum as in \eqref{eq:datum} and \eqref{eq:Cn} with $a_1,\dots,a_n\in\N$ and $\alpha_1^{A_1}\cdots\alpha_n^{A_n}=1$, and put $U=\sum_iA_iw_i$. Then, with $F_{\alpha,\psi}$ as in \eqref{eq:twistgf}, $\ve_k$ as in \eqref{eq:notation} and $\cG_{\D_k^\flat}$ as in \eqref{eq:GDflat}, as meromorphic functions of $w\in\C^n$,
\[
U\int_0^1\prod_{i=1}^{n}F_{\alpha_i,\psi_i}(A_iy+x_i;w_i)\,dy=\sum_{k=1}^{n}\ve_k\,\cG_{\D_k^\flat}(w_1,\dots,w_{k-1},-w_{k+1},\dots,-w_n).
\]
The integrand is a periodic function of $y$ with period $1$.
\end{lemma}

\begin{proof}
Fix $w$ outside the polar sets of all factors, which do not depend on the
arguments. Let $0\le f_i<A_i$ be integers and $y\in\R$, and apply
\eqref{eq:star} with the $\Bt$ kernel to $\lambda_i=\alpha_i^{A_i}$,
$u_i=A_iw_i$ and $X_i=(f_i+x_i)/A_i+y$. Then $\Lambda=1$, and in the $k$-th term,
only the factor $F_1(X_k;U)=F_1(\theta+y;U)$, with $\theta=(f_k+x_k)/A_k$,
depends on $y$, since $X_i-X_k=(f_i+x_i)/A_i-\theta$. By \eqref{eq:kernel},
\[
\int_0^1F_1(\theta+y;U)\,dy=\frac{1}{e^U-1}\int_0^1e^{\{\theta+y\}U}\,dy=\frac{1}{e^U-1}\int_0^1e^{tU}\,dt=\frac1U.
\]
Integrate \eqref{eq:star} over $0\le y\le1$, multiply by
$\prod_i\psi_i(f_i)\alpha_i^{f_i}$ and sum over all $f_i$. On the left,
\eqref{eq:Raabegf} with $Y=y$ turns the $f_i$-sum of the $i$-th factor into
$F_{\alpha_i,\psi_i}(x_i+A_iy;w_i)$. On the right, the sums over $f_i$, $i\ne k$,
are evaluated exactly as in the proof of Theorem~\ref{thm:R}, and give
$\ve_k\,\cG_{\D_k^\flat}$ at the point
$(w_1,\dots,w_{k-1},-w_{k+1},\dots,-w_n)$, divided by $U$. Replacing $y$ by
$y+1$ adds $A_i$ to the $i$-th argument, which by Proposition~\ref{prop:twist}
multiplies the integrand by $\prod_i\alpha_i^{-A_i}=1$.
\end{proof}

\begin{proof}[Proof of Theorem~\ref{thmB}]
By (P0), $F_{\gamma,\chi}(X;W)=R/W+H(X;W)$ with
$R=[\gamma^{m_0}=1]G(\chi,\gamma)/m_0$ and
$H(X;W)=\sum_{N\ge1}\Bt_{N,\gamma,\chi}(X)W^{N-1}/N!$ holomorphic at $W=0$.
Split every $\cG_{\D_k}$ in Theorem~\ref{thm:R} accordingly. The part with $H$
is the function $\cG^{H}_{\D_k}$ obtained from $\cG_{\D_k}$ by replacing
$F_{\gamma,\chi}$ with $H$, and the part with $R/W$ is
$(R/W)\,\cG_{\D_k^\flat}$, since $F_{\gamma,\chi}$ is the only factor of
$\cG_{\D_k}$ that involves the column $(c,z,\chi,\gamma)$. If $R\ne0$, then
$\gamma^{m_0}=1$, hence $\gamma^C=1$ and $\prod_i\alpha_i^{A_i}=1$ by
\eqref{eq:Cn}, and by Lemma~\ref{lem:cont} with $U=CW$, we obtain
\[
\frac RW\sum_{k=1}^n\ve_k\,\cG_{\D_k^\flat}(w_1,\dots,w_{k-1},-w_{k+1},\dots,-w_n)=RC\int_0^1\prod_{i=1}^nF_{\alpha_i,\psi_i}(A_iy+x_i;w_i)\,dy.
\]
Since $RC=[\gamma^{m_0}=1]\,c\,G(\chi,\gamma)$, Theorem~\ref{thm:R} becomes
\begin{multline}\label{eq:Bgf}
\cG_{\D}(w)-[\gamma^{m_0}=1]\,c\,G(\chi,\gamma)\int_0^1\prod_{i=1}^nF_{\alpha_i,\psi_i}(A_iy+x_i;w_i)\,dy\\
=\sum_{k=1}^n\ve_k\,\cG^{H}_{\D_k}(w_1,\dots,w_{k-1},-w_{k+1},\dots,-w_n,W),
\end{multline}
and this also holds if $R=0$. For $0<|w_i|<\rho$, with $\rho$ small, the Laurent
series $w_iF_{\alpha_i,\psi_i}(X;w_i)=\sum_r\Bt_{r,\alpha_i,\psi_i}(X)w_i^r/r!$
converge uniformly for $X$ in compact sets, so the integral in \eqref{eq:Bgf}
may be expanded termwise, and it equals
$\sum_{\br}\int_0^1\prod_i\Bt_{r_i,\alpha_i,\psi_i}(A_iy+x_i)\,dy\,\prod_iw_i^{r_i-1}/r_i!$.
Hence the left side of \eqref{eq:Bgf} is
$\sum_{\br}(\Phi_{\br}(\D)-\Phi^{\cont}_{\br}(\D))\prod_iw_i^{r_i-1}/r_i!$.

Now multiply \eqref{eq:Bgf} by $w_1\cdots w_n$. In the $k$-th term on the right,
expand $\cG^H_{\D_k}$ by \eqref{eq:GD}. Its variables are $\ve'_iw_i$ for $i\ne
k$, with $\ve'_i=1$ for $i<k$ and $\ve'_i=-1$ for $i>k$, and $W$, and the last
index $N$ runs over $N\ge1$ only. After multiplication by $w_1\cdots w_n$, the
monomial $\prod_{i\ne k}(\ve'_iw_i)^{j_i-1}/j_i!\cdot W^{N-1}/N!$ becomes
$\prod_{i\ne k}\ve_i'^{\,j_i-1}w_i^{j_i}/j_i!\cdot w_kW^{N-1}/N!$. Since
$(-1)^{n-k}\prod_{i>k}\ve_i'^{\,j_i-1}=\prod_{i>k}(-1)^{j_i}$, the $k$-th term
equals
\[
\prod_{i>k}\psi_i(-1)\sum_{(j_i)_{i\ne k}}\sum_{N\ge1}\Phi_{(j_i)_{i\ne
k},N}(\D_k)\prod_{i>k}(-1)^{j_i}\prod_{i\ne
k}\frac{w_i^{j_i}}{j_i!}\cdot\frac{w_kW^{N-1}}{N!}.
\]
By the multinomial theorem, the coefficient of $w_k^{r_k-1}\prod_{i\ne
k}w_i^{r_i-j_i}$ in $W^{N-1}=C^{1-N}(\sum_iA_iw_i)^{N-1}$ is
$C^{1-N}\binom{N-1}{r_k-1,(r_i-j_i)_{i\ne k}}A_k^{r_k-1}\prod_{i\ne
k}A_i^{r_i-j_i}$ when $N=N_k$, and $0$ otherwise. Comparing coefficients of
$\prod_iw_i^{r_i}$ and multiplying by $|\br|!\prod_iA_i^{1-r_i}$ yields the
identity, since $|\br|!/(N_k!\prod_{i\ne k}j_i!)=\binom{|\br|}{(j_i)_{i\ne
k},N_k}$.
\end{proof}

\begin{remark}\label{rem:average}
Suppose $\gamma^{m_0}=1$ and write $h=j+m_0t$ with $0\le j<m_0$ and $0\le t<c$.
Then $\chi(h)\gamma^h=\chi(j)\gamma^j$ and $X_i(h)=A_it/c+A_i(j+z)/C+x_i$, so
\[
\Phi_{\br}(\D)=\sum_{j=0}^{m_0-1}\chi(j)\gamma^j\sum_{t=0}^{c-1}g_j\Bigl(\frac
tc\Bigr),\qquad g_j(y)=\prod_{i=1}^n\Bt_{r_i,\alpha_i,\psi_i}\Bigl(A_iy+A_i\frac{j+z}{C}+x_i\Bigr).
\]
Each $g_j$ has period $1$, by (P1) and $\prod_i\alpha_i^{A_i}=\gamma^C=1$, so
$c\int_0^1g_j(y)\,dy=c\int_0^1\prod_i\Bt_{r_i,\alpha_i,\psi_i}(A_iy+x_i)\,dy$
does not depend on $j$ or $z$. Replacing each sum $\sum_tg_j(t/c)$ by
$c\int_0^1g_j$ therefore gives $\Phi^{\cont}_{\br}(\D)$. For Bernoulli
functions, distinct pairwise coprime moduli and zero shifts,
Lemma~\ref{lem:cont} is due to Torres-Nova \cite[Theorem 3.1]{TN25}, who proves
it by integration by parts for more general periodic functions.
\end{remark}

\begin{corollary}[first-order law]\label{cor:firstorder}
Let $\D$ be an $n$-datum as in \eqref{eq:datum} and \eqref{eq:Cn} with $a_1,\dots,a_n\in\N$, trivial characters $\psi_i=\one$ \textup{(}so that $A_i=a_i$\textup{)}, and Apostol parameters $\alpha_i\ne1$ and $\gamma^{m_0}=1$, and form the sums $\Phi$ of \eqref{eq:Phidef} with $\bB=\Bt$. Then, with $G$ as in \eqref{eq:notation} and $\D_k$ as in \eqref{eq:rot},
\[
\Phi_{1,\dots,1}(\D)-c\,G(\chi,\gamma)\int_0^1\prod_{i=1}^n\Bt_{1,\alpha_i}(A_iy+x_i)\,dy=\sum_{k=1}^n(-1)^{n-k}\,\Phi_{1,\dots,1}(\D_k),
\]
where $\Bt_{1,\alpha}(x)=\alpha^{-\fl x}/(\alpha-1)$.
\end{corollary}

\begin{proof}
Since $\Bt_{0,\alpha}=[\alpha=1]=0$ for $\alpha\ne1$, every term of
Theorem~\ref{thmB} with $\br=(1,\dots,1)$ in which a factor column of $\D_k$
has order $0$ vanishes, so only the terms with $N_k=1$ remain, and the
multinomial coefficients equal $n!$ on both sides. With trivial characters,
$\ve_k=(-1)^{n-k}$.
\end{proof}

\section{The two-factor law}\label{sec:two}

In this section, $n=2$. We write a $2$-datum as
$\D=(a,b,c;x,y,z;\psi,\delta,\chi;\alpha,\beta,\gamma)$, that is, as the array
of \eqref{eq:Phitwo}, with $A$, $B$ and $C$ as there, so that \eqref{eq:Cn} reads
$\alpha^{A}\beta^{B}=\gamma^{C}$. Its sums $\Phi_{r,s}(\D)$ are given by \eqref{eq:Phitwo}, for $\bB=\Bt$ and for $\bB=\Bb$, and the two rotations are
$\D_1=(b,c,a;-y,z,x;\delta,\chi,\psi;\beta^{-1},\gamma,\alpha)$ and
$\D_2=(-a,c,b;x,z,y;\psi,\chi,\delta;\alpha,\gamma,\beta)$. For $\bB=\Bt$,
Theorem~\ref{thmB} gives the law with the boundary term $\Phi^{\cont}_{r,s}$. In
the two-factor law, Corollary~\ref{thm:U}, the boundary terms are finite sums
(Lemma~\ref{lem:Ucont}), and the law also covers the functions $\Bb$.

Corollary~\ref{thm:U} contains \cite[Theorem 1]{IJNT} (the case
$\alpha=\beta=\gamma=1$) and \cite[Theorem 1]{RJ} (the case of trivial
characters); see Corollary~\ref{cor:special}. We derive it from the sawtooth law. For $\bB=\Bt$, it is Theorem~\ref{thmB} for $n=2$ with the boundary term evaluated by the following lemma, and the passage from $\Bt$ to $\Bb$ produces its last term.

\begin{lemma}[boundary term for two factors]\label{lem:Ucont}
Let $a,b\in\N$ and $x,y\in\R$, let $\psi,\delta$ be Dirichlet characters modulo $m_\psi,m_\delta$, put $A=am_\psi$ and $B=bm_\delta$, and let $\alpha,\beta\in\C^\times$ satisfy $\alpha^{A}\beta^{B}=1$. Then for all integers $r,s\ge0$, with $\Bt_{N,\alpha,\psi}$ as in \eqref{eq:twistdef} and $G$ as in \eqref{eq:notation},
\begin{multline*}
\binom{r+s}{s}A^{1-r}B^{1-s}\int_0^1\Bt_{r,\alpha,\psi}(At+x)\,\Bt_{s,\beta,\delta}(Bt+y)\,dt\\
=[r,s\ge1]\,(-1)^{s-1}A^{1-r-s}\sum_{g \bmod B}\delta(g)\,\beta^{g}\,\Bt_{r+s,\alpha,\psi}\Bigl(x-\frac{A(g+y)}{B}\Bigr)\\
+[r=s=0]\,[\alpha^{m_\psi}=\beta^{m_\delta}=1]\;ab\,G(\psi,\alpha)\,G(\delta,\beta),
\end{multline*}
and the summand is periodic in $g$ with period $B$.
\end{lemma}

\begin{proof}
Write $I_{r,s}$ for the integral, and for $N\ge0$, put
$S_N=\sum_{g \bmod B}\delta(g)\beta^{g}\Bt_{N,\alpha,\psi}(x-A(g+y)/B)$. Replacing $g$ by $g+B$ multiplies $\beta^{g}$ by $\beta^{B}$ and, by (P1), the last factor by $\alpha^{A}$, so the summand is periodic in $g$ with period $B$. Apply Lemma~\ref{lem:cont} to the $2$-datum with the columns $(a,x,\psi,\alpha)$, $(b,y,\delta,\beta)$ and $(1,0,\one,1)$, for which \eqref{eq:Cn} is the condition $\alpha^{A}\beta^{B}=1$, $\ve_1=-\delta(-1)$ and $\ve_2=1$. Its term with $k=1$ does not depend on $w_1$. Multiply by $w_1w_2$ and expand all functions $F$ by \eqref{eq:twistgf}, the integral termwise as in the proof of Theorem~\ref{thmB}. With $J_{r,s}=I_{r,s}/(r!\,s!)$, we get
\[
(Aw_1+Bw_2)\sum_{r,s\ge0}J_{r,s}\,w_1^{r}w_2^{s}=w_2\sum_{N\ge0}S_N\frac{w_1^{N}}{N!}+w_1Q(w_2)
\]
with a power series $Q$ in $w_2$. Comparing the coefficients of $w_1^{r+1}w_2^{s}$ for $r\ge1$ and of $w_2^{s+1}$ gives $J_{r,0}=J_{0,s}=0$ and $J_{r,s}=(-B)^{s-1}A^{-s}S_{r+s}/(r+s)!$ for $r,s\ge1$. Since $\binom{r+s}{s}r!\,s!=(r+s)!$, this is the lemma for $(r,s)\ne(0,0)$. Finally, $I_{0,0}=[\alpha^{m_\psi}=\beta^{m_\delta}=1]\,G(\psi,\alpha)\,G(\delta,\beta)/(m_\psi m_\delta)$ by (P0), and $AB=ab\,m_\psi m_\delta$.
\end{proof}

\begin{proof}[Proof of Corollary~\ref{thm:U}]
First, let $\bB=\Bt$. In Theorem~\ref{thmB} for $n=2$ and $\br=(r,s)$, the term with $k=2$ is the first sum of Corollary~\ref{thm:U} and the term with $k=1$ is the second, since
$\binom{r+s}{j,N}\binom{N-1}{s-1,r-j}=\binom{r+s}{j}\binom{r+s-1-j}{s-1}$ and
$\binom{r+s}{j,N}\binom{N-1}{r-1,s-j}=\binom{r+s}{j}\binom{r+s-1-j}{r-1}$ for
$N=r+s-j$. For $s=0$, the first sum vanishes and Theorem~\ref{thmB} has no term with $k=2$, and likewise for $r=0$ and $k=1$. So Theorem~\ref{thmB} says that $\binom{r+s}{s}A^{1-r}B^{1-s}\bigl(\Phi_{r,s}(\D)-\Phi^{\cont}_{r,s}(\D)\bigr)$ is the sum of the first two sums of Corollary~\ref{thm:U}, where
\[
\Phi^{\cont}_{r,s}(\D)=[\gamma^{m_\chi}=1]\;c\,G(\chi,\gamma)\int_0^1\Bt_{r,\alpha,\psi}(At+x)\,\Bt_{s,\beta,\delta}(Bt+y)\,dt.
\]
If $\gamma^{m_\chi}=1$, then $\gamma^{C}=1$, hence $\alpha^{A}\beta^{B}=1$ by \eqref{eq:Cn}, and by Lemma~\ref{lem:Ucont}, $\binom{r+s}{s}A^{1-r}B^{1-s}\,\Phi^{\cont}_{r,s}(\D)$ is the sum of the third and fourth terms of Corollary~\ref{thm:U}. If $\gamma^{m_\chi}\ne1$, then $\Phi^{\cont}_{r,s}(\D)$ and these two terms vanish. Since the last term of Corollary~\ref{thm:U} is absent for $\bB=\Bt$, this proves the corollary for $\bB=\Bt$.

Now let $\bB=\Bb$. By \eqref{eq:ABfun} and \eqref{eq:twistdef}, for a Dirichlet character $\psi$ modulo $m$, $\lambda\in\C^\times$, $N\ge0$ and $X\in\R$, we have
\begin{equation}\label{eq:corr}
\Bb_{N,\lambda,\psi}(X)=\Bt_{N,\lambda,\psi}(X)+[N=1]\,[X\in\Z]\,\frac{\psi(-X)\,\lambda^{-X}}{2}.
\end{equation}
Indeed, the term $j$ of \eqref{eq:twistdef} differs for $\Bb$ and $\Bt$ only if $N=1$ and $(j+X)/m\in\Z$, that is, only if $X\in\Z$ and $j\equiv-X\pmod m$, and then by $\psi(j)\lambda^{j}(\lambda^{m})^{-(j+X)/m}/2=\psi(-X)\lambda^{-X}/2$. For $\theta\in\R$, we put
\begin{equation}\label{eq:weights}
\begin{aligned}
\omega_\psi(\theta)&=[x-A\theta\in\Z]\;\psi(A\theta-x)\,\alpha^{A\theta-x},\\
\omega_\delta(\theta)&=[y-B\theta\in\Z]\;\delta(B\theta-y)\,\beta^{B\theta-y},\\
\omega_\chi(\theta)&=[z+C\theta\in\Z]\;\chi(-z-C\theta)\,\gamma^{-z-C\theta}.
\end{aligned}
\end{equation}
For integers $f,g,h$, we have $\omega_\psi((f+x)/A)=\psi(f)\alpha^{f}$, $\omega_\delta((g+y)/B)=\delta(g)\beta^{g}$ and $\omega_\chi(-(h+z)/C)=\chi(h)\gamma^{h}$, and these weights vanish at all other $\theta$. With $\theta=-(h+z)/C$ in the first sum, $\theta=(g+y)/B$ in the second and $\theta=(f+x)/A$ in the third, we therefore have
\begin{equation}\label{eq:heights}
\begin{aligned}
\Phi_{r,s}(\D)&=\sum_{\theta}\omega_\chi(\theta)\,\bB_{r,\alpha,\psi}(x-A\theta)\,\bB_{s,\beta,\delta}(y-B\theta),\\
\Phi_{j,N}(\D_2)&=\sum_{\theta}\omega_\delta(\theta)\,\bB_{j,\alpha,\psi}(x-A\theta)\,\bB_{N,\gamma,\chi}(z+C\theta),\\
\Phi_{j,N}(\D_1)&=\sum_{\theta}\omega_\psi(\theta)\,\bB_{j,\beta^{-1},\delta}(B\theta-y)\,\bB_{N,\gamma,\chi}(z+C\theta),
\end{aligned}
\end{equation}
for $\bB=\Bt$ and for $\bB=\Bb$, where $\theta$ runs over $\R/\Z$ and only finitely many terms are nonzero. The summands have period $1$ in $\theta$. Indeed, under $\theta\mapsto\theta+1$, the weight $\omega_\psi(\theta)$ and the functions with the character $\psi$ in \eqref{eq:heights} are multiplied by $\alpha^{A}$, the weight $\omega_\delta(\theta)$ and the functions with $\delta$ by $\beta^{B}$, and the weight $\omega_\chi(\theta)$ and the functions with $\chi$ by $\gamma^{-C}$, by \eqref{eq:weights} and (P1). So by \eqref{eq:Cn}, every product of three of them, one for each character, has period $1$ in $\theta$. By \eqref{eq:corr}, the functions of order $1$ satisfy
\begin{equation}\label{eq:corr1}
\begin{aligned}
\Bb_{1,\alpha,\psi}(x-A\theta)&=\Bt_{1,\alpha,\psi}(x-A\theta)+\tfrac12\,\omega_\psi(\theta),\\
\Bb_{1,\beta,\delta}(y-B\theta)&=\Bt_{1,\beta,\delta}(y-B\theta)+\tfrac12\,\omega_\delta(\theta),\\
\Bb_{1,\gamma,\chi}(z+C\theta)&=\Bt_{1,\gamma,\chi}(z+C\theta)+\tfrac12\,\omega_\chi(\theta),\\
\Bb_{1,\beta^{-1},\delta}(B\theta-y)&=\Bt_{1,\beta^{-1},\delta}(B\theta-y)+\tfrac12\,\delta(-1)\,\omega_\delta(\theta).
\end{aligned}
\end{equation}
For $N\ge0$, we put
\begin{equation}\label{eq:Delta}
\begin{aligned}
\Delta_{\psi,N}&=\frac12\sum_{\theta}\omega_\delta(\theta)\,\omega_\chi(\theta)\,\Bt_{N,\alpha,\psi}(x-A\theta),&
\Delta_{\delta,N}&=\frac12\sum_{\theta}\omega_\psi(\theta)\,\omega_\chi(\theta)\,\Bt_{N,\beta,\delta}(y-B\theta),\\
\Delta_{\chi,N}&=\frac12\sum_{\theta}\omega_\psi(\theta)\,\omega_\delta(\theta)\,\Bt_{N,\gamma,\chi}(z+C\theta),&
\Delta_H&=\sum_{\theta}\omega_\psi(\theta)\,\omega_\delta(\theta)\,\omega_\chi(\theta),
\end{aligned}
\end{equation}
with $\theta$ again over $\R/\Z$. For $\theta=-(h+z)/C$, we have $x-A\theta=u_h$ and $y-B\theta=v_h$, so
\[
\Delta_H=\sum_{h\in H}\chi(h)\,\gamma^{h}\,\psi(-u_h)\,\delta(-v_h)\,\alpha^{-u_h}\beta^{-v_h},
\]
and the last term of the corollary is $-[r=s=1]\,\Delta_H/2$. Write $\overline\Phi$ and $\widetilde\Phi$ for the sums formed with $\Bb$ and with $\Bt$. Inserting \eqref{eq:corr1} into \eqref{eq:heights} and expanding the products, we get
\begin{align}
\overline\Phi_{r,s}(\D)-\widetilde\Phi_{r,s}(\D)&=[r=1]\,\Delta_{\delta,s}+[s=1]\,\Delta_{\psi,r}+[r=s=1]\,\tfrac14\Delta_H,\label{eq:dif0}\\
\overline\Phi_{j,N}(\D_2)-\widetilde\Phi_{j,N}(\D_2)&=[j=1]\,\Delta_{\chi,N}+[N=1]\,\Delta_{\psi,j}+[j=N=1]\,\tfrac14\Delta_H,\label{eq:dif2}\\
\overline\Phi_{j,N}(\D_1)-\widetilde\Phi_{j,N}(\D_1)&=\delta(-1)\Bigl([j=1]\,\Delta_{\chi,N}+[N=1]\,(-1)^{j}\bigl(\Delta_{\delta,j}+[j=1]\,\tfrac12\Delta_H\bigr)\notag\\
&\qquad\qquad+[j=N=1]\,\tfrac14\Delta_H\Bigr).\label{eq:dif1}
\end{align}
For \eqref{eq:dif1}, we used (P2) in the form $\Bt_{j,\beta^{-1},\delta}(B\theta-y)=(-1)^{j}\delta(-1)\bigl(\Bt_{j,\beta,\delta}(y-B\theta)+[j=1]\,\omega_\delta(\theta)\bigr)$.

The third and fourth terms of the corollary are the same for $\Bb$ and for $\Bt$, since $r+s\ge2$ in the third. So by the case $\bB=\Bt$, it remains to compare the corrections \eqref{eq:dif0}, \eqref{eq:dif2} and \eqref{eq:dif1} on the two sides of the corollary, with $N=r+s-j$. In the second sum, the factor $\delta(-1)$ of \eqref{eq:dif1} cancels the factor $\delta(-1)$ of the sum. The terms $\Delta_{\chi,r+s-1}$ come from $j=1$, with the coefficients $(r+s)\binom{r+s-2}{s-1}C^{2-r-s}$ in the first sum and $-(r+s)\binom{r+s-2}{r-1}C^{2-r-s}$ in the second. They cancel for $r,s\ge1$, and for $r=0$ or $s=0$, each of the two is absent or has the coefficient $0$. The terms $\Delta_{\psi,j}$ come from $j=r+s-1$ in the first sum, which has such a term only for $s\le1$, with the coefficient $(r+s)\binom{0}{s-1}A^{2-r-s}=[s=1]\,(r+1)A^{1-r}$, which by \eqref{eq:dif0} is the coefficient of $\Delta_{\psi,r}$ on the left. The terms $\Delta_{\delta,j}$ come from $j=r+s-1$ in the second sum, which has such a term only for $r\le1$. The signs $(-1)^{j}$ of the sum and of \eqref{eq:dif1} cancel, so the coefficient is $(r+s)\binom{0}{r-1}B^{2-r-s}=[r=1]\,(s+1)B^{1-s}$, which by \eqref{eq:dif0} is the coefficient of $\Delta_{\delta,s}$ on the left. Finally, $\Delta_H$ occurs on the left only for $r=s=1$ and on the right only in terms with $j=N=1$, hence with $r+s=2$. For $(r,s)=(2,0)$ and $(0,2)$, these terms are absent or have the coefficient $0$, as before. For $r=s=1$, the terms with $j=1$ of the two sums have the coefficients $2$ and $-2$, so $\Delta_H$ has the coefficient $2\cdot\frac14$ on the left, $2\cdot\frac14$ in the first sum and $-2\,\bigl(-\frac12+\frac14\bigr)=\frac12$ in the second. So the corrections of the two sums exceed the correction of the left side by $\Delta_H/2$, and the last term of the corollary, which is $-\Delta_H/2$, restores the equality. The periodicity of the summands follows from (P1) and \eqref{eq:Cn}, as in Lemma~\ref{lem:period}.
\end{proof}

For $a=b=c=1$ and trivial characters, each sum $\Phi$ has one term. With $X=x-y$, $Y=y+z$, $\lambda=\alpha$ and $\xi=\beta$, so that $\gamma=\lambda\xi$, Corollary~\ref{thm:U} becomes
\begin{align}
\binom{r+s}{s}\bB_{r,\lambda}(X+Y)\bB_{s,\xi}(Y)&=\sum_{j=0}^{r}\binom{r+s}{j}\binom{r+s-1-j}{s-1}\bB_{j,\lambda}(X)\bB_{r+s-j,\lambda\xi}(Y)\notag\\
&\quad+\sum_{j=0}^{s}\binom{r+s}{j}\binom{r+s-1-j}{r-1}(-1)^{j}\bB_{j,\xi^{-1}}(X)\bB_{r+s-j,\lambda\xi}(X+Y)\notag\\
&\quad+[r,s\ge1]\,[\lambda\xi=1]\,(-1)^{s-1}\bB_{r+s,\lambda}(X)+[r=s=0]\,[\lambda=\xi=1]\notag\\
&\quad-[\bB=\Bb]\,[r=s=1]\,[X,Y\in\Z]\,\frac{\lambda^{-X-Y}\xi^{-Y}}{2}\label{eq:RJ7}
\end{align}
for $r,s\ge0$, $X,Y\in\R$ and $\lambda,\xi\in\C^\times$. This is the two-variable product formula \cite[Theorem 7]{RJ} for the functions $\Bt$ and $\Bb$.

\begin{corollary}\label{cor:special}
\textup{(a)} For trivial characters $\psi,\delta,\chi$, Corollary~\ref{thm:U} is
\cite[Theorem 1]{RJ} for $\bB=\Bt$ and $\bB=\Bb$.

\textup{(b)} For $\alpha=\beta=\gamma=1$, Corollary~\ref{thm:U} is
\cite[Theorem 1]{IJNT} for $\bB=\Bt$ and $\bB=\Bb$.

\noindent Consequently, for the functions $\Bt$ and $\Bb$, Corollary~\ref{thm:U} contains every reciprocity law
contained in \cite[Theorem 1]{IJNT} or \cite[Theorem 1]{RJ}; see the lists in
\cite[Section 1]{IJNT} and \cite[Section 1]{RJ}.
\end{corollary}

\begin{proof}
\emergencystretch=2em
(a) For trivial characters, $A=a$, $B=b$, $C=c$ and $G(\one,\lambda)=1$. The left side, the first sum and the fourth term of Corollary~\ref{thm:U} are then those of \cite[Theorem 1]{RJ}, and since $\bB_{0,1}=1$, the third term is its term with the sum $\Phi_{r+s,0}(-a,c,b;x,z,y;\alpha,\gamma,\beta)$. In the second sum, \cite{RJ} has the shift $-y-b+1$ in place of $-y$ in the first column of $\D_1$, together with a factor $\beta^{b-1}$, and the two forms agree by Lemma~\ref{lem:basic}(a). In the last term, with $d=\gcd(a,b,c)$, the set $H$ is empty unless $(x,y,z)=(a,b,-c)t+(u,v,w)$ with $t\in\R$ and $u,v,w\in\Z$, and then $H=\{-w+kc/d:0\le k<d\}$ modulo $c$, which gives the last term of \cite[Theorem 1]{RJ}. (That theorem also covers the Apostol-Bernoulli polynomials, which are not quasi-periodic and are not treated here.)

(b) For $\alpha=\beta=\gamma=1$, we have $G(\chi,1)=[\chi\text{ principal}]\,\varphi(m_\chi)$, and similarly for $\psi$ and $\delta$. In the notation of \cite{IJNT}, the second sum of Corollary~\ref{thm:U} is $\delta(-1)\Psi_{s,r}(b,c,a;-y,z,x;\delta,\chi,\psi)$, and by (P2), applied to the first factor of $\Phi_{j,r+s-j}(\D_2)$, the first sum is $\psi(-1)\Psi_{r,s}(a,c,b;-x,z,y;\psi,\chi,\delta)$ minus a term with $j=1$, which occurs only for $\bB=\Bt$. By \eqref{eq:twistdef} and the multiplication formula \cite[(2.2)]{IJNT}, the third term of Corollary~\ref{thm:U} takes the form that it has in \cite{IJNT}. Moving the two sums $\Psi$ to the left and changing all signs, we get \cite[Theorem 1]{IJNT} term by term.
\end{proof}

\section{The cotangent law}\label{sec:cot}

\subsection{The periodized law}
We first rewrite the generating-function law (Theorem~\ref{thm:R}) in terms of the functions $P_{u,\psi}$ of
Lemma~\ref{lem:Pfun}, which combine the Apostol parameter and the generating variable.

\begin{proposition}\label{prop:periodized}
Let $\D$ be an $n$-datum as in \eqref{eq:datum} and \eqref{eq:Cn} with $a_1,\dots,a_n\in\N$, let $u_1,\dots,u_n\in\C$ with $m_iu_i\notin\Z$, let $l\in\Z$, and suppose that $\sigma=C^{-1}(\sum_iA_iu_i+l)$ satisfies $m_0\sigma\notin\Z$. Let $X_i(h)$, $\theta_f$ and $\ve_k$ be as in \eqref{eq:Phidef} and \eqref{eq:notation}, and $P_{u,\psi}$ as in \eqref{eq:PE}. Then
\begin{multline*}
\sum_{h \bmod C}\chi(h)\,\e\Bigl(\frac{lh}{C}\Bigr)\prod_{i=1}^nP_{u_i,\psi_i}\bigl(X_i(h)\bigr)
=\sum_{k=1}^n\ve_k\sum_{f \bmod
A_k}\psi_k(f)\prod_{i<k}P_{u_i,\psi_i}(x_i-A_i\theta_f)\\
\times\prod_{i>k}P_{-u_i,\psi_i}(A_i\theta_f-x_i)\;\e\Bigl(-l\Bigl(\frac
zC+\theta_f\Bigr)\Bigr)P_{\sigma,\chi}(z+C\theta_f).
\end{multline*}
\end{proposition}

\begin{proof}
Give $\D$ the Apostol parameters $\alpha_i=\e(u_i)$ and $\gamma=\e(\sigma)$,
which satisfy \eqref{eq:Cn} because $C\sigma-\sum_iA_iu_i=l$ is an integer.
Since $\e(m_iu_i)\ne1$, (P0) shows that $F_{\alpha_i,\psi_i}(X;w)$ and
$F_{\alpha_i^{-1},\psi_i}(X;w)$ are holomorphic at $w=0$, with values
$\Bt_{1,\alpha_i,\psi_i}(X)$ and $\Bt_{1,\alpha_i^{-1},\psi_i}(X)$, and the same
holds for $F_{\gamma,\chi}$ because $\e(m_0\sigma)\ne1$. Putting $w=0$ in
Theorem~\ref{thm:R}, we therefore obtain
\begin{multline*}
\sum_{h}\chi(h)\gamma^h\prod_i\Bt_{1,\alpha_i,\psi_i}\bigl(X_i(h)\bigr)=\sum_k\ve_k\sum_f\psi_k(f)\alpha_k^f\prod_{i<k}\Bt_{1,\alpha_i,\psi_i}(x_i-A_i\theta_f)\\
\times\prod_{i>k}\Bt_{1,\alpha_i^{-1},\psi_i}(A_i\theta_f-x_i)\,\Bt_{1,\gamma,\chi}(z+C\theta_f).
\end{multline*}
Now write $\Bt_{1,\e(v),\psi}(Y)=\e(-vY)P_{v,\psi}(Y)$ for every factor. Put
$\sigma'=C^{-1}\sum_iA_iu_i=\sigma-l/C$. On the left, the phases multiply to
$\e(\sigma h)\prod_i\e(-u_iX_i(h))=\e(lh/C)\,\e(-\sigma'z-\sum_iu_ix_i)$. In the
$k$-th term, the weight $\alpha_k^f$ and the phases of the factors give
\[
\e\Bigl(u_kf-\sum_{i<k}u_i(x_i-A_i\theta_f)+\sum_{i>k}u_i(A_i\theta_f-x_i)-\sigma(z+C\theta_f)\Bigr)=\e\Bigl(-\sum_iu_ix_i-\sigma'z\Bigr)\,\e\Bigl(-l\Bigl(\frac
zC+\theta_f\Bigr)\Bigr),
\]
since $\sum_{i\ne k}u_iA_i-\sigma C=-u_kA_k-l$ and $A_k\theta_f=f+x_k$.
Multiplying by $\e(\sigma'z+\sum_iu_ix_i)$, we get the proposition.
\end{proof}

\subsection{An integral over the Apostol parameter}

\begin{lemma}\label{lem:integral}
Let $\psi$ be a character modulo $m$, let $s\in\R$ with $ms\notin\Z$, and let
$X\in\R$ with $(j+X)/m\notin\Z$ whenever $\psi(j)\ne0$. With $P_{u,\psi}$ as in \eqref{eq:PE} and $L_\psi$ defined by the first expression in \eqref{eq:Lpsi}, $g(t)=P_{s+it,\psi}(X)$ is a smooth function of $t\in\R$, $g$ and $g'$ decay
exponentially as $|t|\to\infty$, and
\[
\int_{-\infty}^{\infty}P_{s+it,\psi}(X)\,dt=-i\,L_\psi(X;s).
\]
\end{lemma}

\begin{proof}
By Lemma~\ref{lem:Pfun}(a), $P_{s+it,\psi}(X)=\sum_j\psi(j)P_{ms+imt}((j+X)/m)$,
so after the substitution $t\mapsto t/m$, it suffices to treat $m=1$. By
periodicity, we may assume $0<X<1$. Then $g(t)=\Omega(s+it)$ with
$\Omega(v)=\e(Xv)/(\e(v)-1)$. The function $\Omega$ is meromorphic with simple
poles at $v\in\Z$, its residue at $v=0$ is $1/(2\pi i)$, and
$\Omega(v+1)=\e(X)\Omega(v)$. For $\mathrm{Im}\,v\ge1$, we have
$|\Omega(v)|\le2e^{-2\pi X\,\mathrm{Im}\,v}$, and for $\mathrm{Im}\,v\le-1$, we
have $|\Omega(v)|=|\e((X-1)v)|/|1-\e(-v)|\le2e^{-2\pi(1-X)|\mathrm{Im}\,v|}$. The same bounds, with other constants, hold for $\Omega'$. For real
$\rho\notin\Z$, put $I(\rho)=\int_{\R}\Omega(\rho+it)\,dt$. By Cauchy's theorem,
$I(\rho)$ depends only on $\fl{\rho}$, and $I(\rho+1)=\e(X)I(\rho)$. Integrating
over the boundary of the rectangles $\rho-1<\mathrm{Re}\,v<\rho$,
$|\mathrm{Im}\,v|<T$ with $0<\rho<1$ and letting $T\to\infty$, we get
$i(I(\rho)-I(\rho-1))=2\pi i\cdot\frac{1}{2\pi i}=1$. Hence
$I(\rho)(1-\e(-X))=-i$, that is $I(\rho)=-i\ka(X)$ for $0<\rho<1$, and
$I(\rho)=-i\,\e(\fl{\rho}X)\ka(X)=-iL(X;\rho)$ in general.
\end{proof}

\subsection{Proof of the cotangent law}

\begin{proof}[Proof of Theorem~\ref{thmC}]
Take $l=0$ in Proposition~\ref{prop:periodized} and put $u_i=s_i+it_i$ with
$t_i\in\R$, so that $\sigma$ there becomes $\sigma+iT$ with
$T=C^{-1}\sum_iA_it_i$. Since $m_is_i\notin\Z$ and $m_0\sigma\notin\Z$,
Proposition~\ref{prop:periodized} applies for every $t\in\R^n$, and by
genericity, all arguments of the factors are admissible in
Lemma~\ref{lem:integral}. Integrate the identity over $t\in\R^n$. On the left,
the $i$-th factor depends on $t_i$ alone, so the integrand is a product of
exponentially decaying functions. By Lemma~\ref{lem:integral}, we get
$(-i)^n\sum_h\chi(h)\prod_iL_{\psi_i}(X_i(h);s_i)$. In the $k$-th term, the
factor with index $i\ne k$ depends on $t_i$ alone, through $-u_i=-s_i-it_i$ for
$i>k$, and the last factor depends on $T$ alone. In the variables $(t_i)_{i\ne
k}$ and $T$, we have $dt_1\cdots dt_n=(C/A_k)\,dT\prod_{i\ne k}dt_i$, the
integrand is again a product of exponentially decaying functions. By
Lemma~\ref{lem:integral}, we get $(-i)^n(C/A_k)$ times the $k$-th term of
Theorem~\ref{thmC}. Fubini's theorem applies throughout. Divide by $(-i)^n$.

For arbitrary shifts, we use residues. For $\psi$ modulo $m$, we have $L_\psi(X+m;s)=L_\psi(X;s)$. Since $A_i=a_im_i$ and $C=cm_0$, $\Lambda_\D$ has period $1$. The function $L(Y;s)=\e(\fl{s}Y)/(1-\e(-Y))$ has simple poles at the integers, with residue $1/(2\pi i)$, and $L(-Y;-s)=-L(Y;s)$. Hence $L_\psi(X;s)$ has simple poles at the integers $X$ with $\psi(-X)\ne0$, with residue $\psi(-X)/(2\pi i)$, and $L_\psi(-X;-s)=-\psi(-1)L_\psi(X;s)$. At a pole $-(h+z)/C$ of the last factor at which no other factor has a pole, the last factor has residue $\chi(h)/(2\pi iC)$ and the other factors are $L_{\psi_i}(X_i(h);s_i)$, so the residue of $\Lambda_\D$ is $(2\pi iC)^{-1}$ times the term with index $h$ on the left side. At a pole $\theta_f$ of the $k$-th factor at which no other factor has a pole, the $k$-th factor has residue $-\psi_k(f)/(2\pi iA_k)$, and $L_{\psi_i}(x_i-A_i\theta_f;s_i)=-\psi_i(-1)L_{\psi_i}(A_i\theta_f-x_i;-s_i)$ for $i>k$, so the residue is $-(2\pi iC)^{-1}$ times the term with indices $k$ and $f$ on the right side, with its factors $\ve_k$ and $C/A_k$. At generic real shifts, every pole is a pole of a single factor, and the terms with $\chi(h)=0$ or $\psi_k(f)=0$ vanish, so the residues in the strip add up to $(2\pi iC)^{-1}$ times the difference of the two sides, which is $0$.

Now take a rectangle $x_0\le\mathrm{Re}\,w\le x_0+1$, $|\mathrm{Im}\,w|\le T$ such that no pole of a factor lies on its boundary and every pole with $x_0<\mathrm{Re}\,w<x_0+1$ lies inside it. By periodicity, the sum of the residues in the strip $0\le\mathrm{Re}\,w<1$ is $(2\pi i)^{-1}$ times the integral of $\Lambda_\D$ over the boundary of the rectangle. For shifts near given ones, $x_0$ and $T$ can be kept fixed, so this sum depends holomorphically on the shifts. It vanishes at generic real shifts, which are dense in $\R^{n+1}$, so it vanishes at all real shifts by continuity, and at all complex shifts by analytic continuation. The identity with local terms follows by sorting the points of the strip by the number of factors that have a pole there, since a term with $\chi(h)\ne0$, or with $\psi_k(f)\ne0$, has a factor at a pole exactly when another factor of $\Lambda_\D$ has a pole at its point.
\end{proof}

\subsection{The laws of Beck and Zagier}

\begin{corollary}\label{cor:kappa}
Let $J$ be a finite nonempty set, $A\in\N^J$, and let $y\in\R^J$ be generic,
that is, $A_jy_i-A_iy_j\notin\gcd(A_i,A_j)\Z$ for all distinct $i,j\in J$. Then, with $\ka$ as in \eqref{eq:kappaL},
\[
Z(J):=\sum_{j\in J}\frac{1}{A_j}\sum_{f \bmod A_j}\;\prod_{i\in
J\setminus\{j\}}\ka\Bigl(A_i\frac{f+y_j}{A_j}-y_i\Bigr)=1.
\]
\end{corollary}

\begin{proof}
For $|J|=1$, the sum is $A_j/A_j=1$. Let $|J|\ge2$, write $J=\{0,1,\dots,n\}$,
and apply Theorem~\ref{thmC} with trivial characters, $(c,z)=(A_0,y_0)$,
$(a_i,x_i)=(A_i,-y_i)$ for $i\ge1$, and $0<s_i<1$ so small that $0<\sigma<1$.
The genericity of $y$ is the genericity of the shifts of this datum. The factors
on the left, the factors with $i<k$ and the last factor are values of $\ka$, and
the factors with $i>k$ are values of $-\ka(-\,\cdot\,)$, whose signs cancel
$(-1)^{n-k}$. Replace $f$ by $-f$ in the $k$-th term. Its factors become
$\ka(A_i(f+y_k)/A_k-y_i)$ for $i\ne0,k$ and
$\ka(-(A_0(f+y_k)/A_k-y_0))=1-\ka(A_0(f+y_k)/A_k-y_0)$. After division by $A_0$,
the identity reads $Z(J)=Z(J\setminus\{0\})$. Since $Z(J)$ is symmetric in the
columns, every column may play the role of the column $0$, and by induction on
$|J|$, we get $Z(J)=1$.
\end{proof}

\begin{remark}\label{rem:pf}
With $E_i=\e(y_i)$, Corollary~\ref{cor:kappa} is the identity
$\sum_j\frac{1}{A_j}\sum_{\lambda}\prod_{i\ne j}(1-\lambda^{A_i}E_i)^{-1}=1$,
where $\lambda$ runs over the solutions of $\lambda^{A_j}E_j=1$. This is the
partial fraction expansion of $\prod_j(1-z^{A_j}E_j)^{-1}$, a rational function
that vanishes at infinity, evaluated at $z=0$. Thus Corollary~\ref{cor:kappa}
also has a direct proof. Our derivation shows that it is a degeneration of the
same law as the sawtooth laws, and the derivation applies with characters and real
parameters as well (Theorem~\ref{thmC}).
\end{remark}

For a finite set $J$, $A\in\N^J$ and generic $y\in\R^J$, put
\begin{equation}\label{eq:CJ}
\mathcal C(J)=\sum_{j\in J}\frac{1}{A_j}\sum_{f \bmod A_j}\;\prod_{i\in
J\setminus\{j\}}\cot\pi\Bigl(A_i\frac{f+y_j}{A_j}-y_i\Bigr).
\end{equation}
Following Beck \cite{Bc03},
for $a\in\N^{d+1}$, $\mathbf m\in\Z_{\ge0}^{d+1}$ and $z\in\C^{d+1}$, put
\begin{equation}\label{eq:beckc}
\mathfrak c\left(\begin{array}{c|ccc}a_0&a_1&\cdots&a_d\\ m_0&m_1&\cdots&m_d\\ z_0&z_1&\cdots&z_d\end{array}\right)=\frac{1}{a_0^{m_0+1}}\sum_{f
\bmod a_0}\;\prod_{j=1}^{d}\cot^{(m_j)}\pi\Bigl(a_j\frac{f+z_0}{a_0}-z_j\Bigr),
\end{equation}
where $\cot^{(m)}$ is the $m$-th derivative of the cotangent.

\begin{corollary}\label{cor:beck}
Let $J=\{0,\dots,d\}$, let $A\in\N^J$, let $y\in\R^J$ be generic as in Corollary~\ref{cor:kappa}, and let $\mathcal C(J)$ be as in \eqref{eq:CJ}. Then $\mathcal C(J)=(-1)^{d/2}$ if $d$ is even and $\mathcal C(J)=0$ if $d$ is odd. For $\mathbf m\in\Z_{\ge0}^J$ with $\mathbf m\ne0$, the partial derivative $\partial_y^{\mathbf m}\mathcal C(J)$ vanishes, and, with $|\mathbf m|=\sum_jm_j$ and $\mathfrak c$ as in \eqref{eq:beckc},
\[
(-\pi)^{-|\mathbf m|}\,\partial_y^{\mathbf m}\mathcal
C(J)=\sum_{n=0}^{d}(-1)^{m_n}m_n!\sum_{\mathbf l}\;\prod_{j\ne
n}\frac{A_j^{l_j}}{l_j!}\;\mathfrak c\left(\begin{array}{c|c}A_n&(A_j)_{j\ne
n}\\ m_n&(m_j+l_j)_{j\ne n}\\ y_n&(y_j)_{j\ne n}\end{array}\right),
\]
where $\mathbf l$ runs over $\Z_{\ge0}^{J\setminus\{n\}}$ with $\sum_jl_j=m_n$.
The right side is the left side of Beck's reciprocity theorem \cite[Theorem
2]{Bc03}, and Beck's genericity condition is the genericity of $y$. Hence
Theorem~\ref{thmC} implies \cite[Theorem 2]{Bc03}, for real shifts and, by
analytic continuation, for complex shifts. For arbitrary $y\in\C^J$, let $\mathcal C^*(J)$ be the sum \eqref{eq:CJ} with the terms that have a factor at a pole left out, or equivalently with $\cot\pi X=0$ for $X\in\Z$, and put $g_J(w)=\prod_{j\in J}\cot\pi(A_jw-y_j)$. Then $\mathcal C^*(J)+\pi\sum_{w_0}\Res_{w=w_0}g_J(w)$ is $(-1)^{d/2}$ if $d$ is even and $0$ if $d$ is odd, where $w_0$ runs over the points of the strip $0\le\mathrm{Re}\,w<1$ at which at least two factors of $g_J$ have a pole. For pairwise coprime moduli, its case $y=0$ is Corollary~\ref{cor:zag}, and for $d=2$, it contains Dieter's three-term law \cite[Theorem 2.3]{Di84} \textup{(}Section~\ref{sec:nongeneric}\textup{)}.
\end{corollary}

\begin{proof}
Write $\ka=\frac12(1-i\cot\pi(\cdot))$ and expand the products in
Corollary~\ref{cor:kappa}. For a nonempty $U\subseteq J$ and $j\in U$, the term
$\frac{1}{A_j}\sum_f\prod_{i\in U\setminus\{j\}}\cot\pi(A_i(f+y_j)/A_j-y_i)$
depends only on the columns in $U$, so, grouping the terms by $U=S\cup\{j\}$,
we get $Z(J)=2^{1-|J|}\sum_{\emptyset\ne U\subseteq J}(-i)^{|U|-1}\mathcal C(U)$,
with $\mathcal C(\{j\})=1$. Corollary~\ref{cor:kappa} holds for every nonempty
subset of $J$, so $\sum_{\emptyset\ne U\subseteq K}(-i)^{|U|-1}\mathcal
C(U)=2^{|K|-1}$ for all nonempty $K\subseteq J$. By M\"obius inversion on subsets,
\[
(-i)^{|J|-1}\mathcal C(J)=\sum_{\emptyset\ne U\subseteq
J}(-1)^{|J|-|U|}2^{|U|-1}=\tfrac12\bigl(1-(-1)^{|J|}\bigr),
\]
which is the first claim. Since $\mathcal C(J)$ is constant on the open set of
generic $y$, its derivatives vanish there. For the formula,
$\partial/\partial y_l$ acts on the term of $\mathcal C(J)$ with modulus $A_n$,
$n\ne l$, only through the factor $l$, and it raises the order of that cotangent
by one with the factor $-\pi$; on the term with modulus $A_l$, it acts on every
factor $i\ne l$, raising its order by one with the factor $\pi A_i/A_l$. In the
notation $\mathfrak c$, the second rule raises $m_l$ by one, which accounts for
the power of $A_l$ in the normalization. Applying $\partial_y^{\mathbf m}$ and
expanding $(\sum_{j\ne n}A_j\,\partial_j)^{m_n}$, where $\partial_j$ raises the
order of the factor $j$, by the multinomial theorem, we get $(-\pi)^{|\mathbf m|}$
times the right side.

For the last statement, put $\ka_U(w)=\prod_{j\in U}\ka(A_jw-y_j)$ and $g_U(w)=\prod_{j\in U}\cot\pi(A_jw-y_j)$ for nonempty $U\subseteq J$, and let $Z^\#(U)$ and $\mathcal C^\#(U)$ be $2\pi i$ and $\pi$ times the sums of the residues of $\ka_U$ and $g_U$ at the points of the strip $0\le\mathrm{Re}\,w<1$. At a pole $(f+y_j)/A_j$ of the $j$-th factor alone, the residues of $\ka_U$ and $g_U$ are $(2\pi iA_j)^{-1}$ and $(\pi A_j)^{-1}$ times the products of the other factors there. So $Z^\#(U)$ and $\mathcal C^\#(U)$ are $Z(U)$ and $\mathcal C(U)$ at generic real $y$, $Z^\#(\{j\})=\mathcal C^\#(\{j\})=1$, and $\mathcal C^\#(J)$ is the left side of the last statement. Apply Theorem~\ref{thmC} to the datum in the proof of Corollary~\ref{cor:kappa}, now with arbitrary $y\in\C^J$. Since $\ka(-Y)=1-\ka(Y)$, we have $\Lambda_\D(w)=\ka_{J\setminus\{0\}}(-w)-\ka_J(-w)$. The residue of a function of $-w$ at $w_0$ is minus the residue of the function at $-w_0$, and the points $-w_0$ run over the strip $-1<\mathrm{Re}\,w\le0$, which is again a period. So Theorem~\ref{thmC} gives $Z^\#(J)=Z^\#(J\setminus\{0\})$, and $Z^\#(J)=1$ as in the proof of Corollary~\ref{cor:kappa}. Expanding $\ka=\frac12(1-i\cot\pi(\cdot))$ gives $Z^\#(J)=2^{1-|J|}\sum_{\emptyset\ne U\subseteq J}(-i)^{|U|-1}\mathcal C^\#(U)$, and the M\"obius inversion above gives the value of $\mathcal C^\#(J)$.
\end{proof}

\begin{corollary}\label{cor:zag}
Let $A_0,\dots,A_n\in\N$ be pairwise coprime. Then Zagier's law \eqref{eq:zag} holds.
\end{corollary}

\begin{proof}
Let the shifts tend to $0$ in Corollary~\ref{cor:beck}, with $d=n$. Choose
$\eta\in\R^{n+1}$ such that $y=\epsilon\eta$ is generic for all small
$\epsilon>0$. In $\mathcal C(J)$, the terms with $f\ne0$ converge to the left side of
\eqref{eq:zag}, because $A_if/A_j\notin\Z$ for $i\ne j$, and the terms with
$f=0$ are $\pi$ times the sum of the residues of
$\prod_j\cot\pi(A_jz-\epsilon\eta_j)$ at its poles near $0$, which tends to
$\pi\Res_{z=0}\prod_j\cot(\pi A_jz)$. Since $\mathcal C(J)$ is $(-1)^{n/2}$ for even $n$ and $0$ for odd $n$, the limit is \eqref{eq:zag}.
\end{proof}

The case $c=0$ of Corollary~\ref{cor:Ezero} gives a direct proof of Corollary~\ref{cor:zag}, which also explains the
constant term.

\subsection{Non-generic shifts}\label{sec:nongeneric}
At non-generic shifts, the local terms of Corollary~\ref{cor:beck} are explicit. Let $w_0$ be a point at which the factors of $g_J$ with indices in $I\subseteq J$ have a pole and the others do not, and let $r=|I|$. Then, with $[t^{r-1}]$ the coefficient of $t^{r-1}$,
\begin{equation}\label{eq:localterm}
\pi\Res_{w=w_0}g_J(w)=\frac{(2i)^{r-1}}{\prod_{i\in I}A_i}\,[t^{r-1}]\prod_{i\in I}\frac{A_it}{2}\coth\frac{A_it}{2}\prod_{\ell\in J\setminus I}\cot\pi\Bigl(A_\ell w_0-y_\ell+\frac{A_\ell t}{2\pi i}\Bigr),
\end{equation}
by the substitution $w=w_0+t/(2\pi i)$, as in the proof of Corollary~\ref{cor:Ezero}, since $\cot\pi(A_iw-y_i)=i\coth(A_it/2)$ for $i\in I$. Here $\frac x2\coth\frac x2=\sum_{k\ge0}B_{2k}(0)\,x^{2k}/(2k)!$, and the factors with $\ell\notin I$ expand into derivatives of the cotangent at the points $\pi(A_\ell w_0-y_\ell)$.

For $d=2$ and pairwise coprime moduli, two factors $i\ne j$ of $g_J$ have a common pole if and only if $A_iy_j-A_jy_i\in\Z$, and then at exactly one point $w_{ij}$ of the strip $0\le\mathrm{Re}\,w<1$. Let $\ell$ be the third index. By \eqref{eq:localterm}, $\pi\Res_{w=w_{ij}}g_J(w)$ is $-(A_\ell/(A_iA_j))\csc^2\pi(A_\ell w_{ij}-y_\ell)$ if the third factor has no pole at $w_{ij}$, and it is $-(A_0^2+A_1^2+A_2^2)/(3A_0A_1A_2)$, which is minus the sum of $A_\ell/(3A_iA_j)$ over the three pairs, if the third factor has a pole there. Hence the last statement of Corollary~\ref{cor:beck} becomes
\begin{equation}\label{eq:dieter}
\mathcal C^*(J)=-1+\sum_{\{i,j\}}\frac{A_\ell}{A_iA_j}\,c_2(A_\ell w_{ij}-y_\ell),
\end{equation}
where the sum runs over the pairs $\{i,j\}$ with $A_iy_j-A_jy_i\in\Z$, $\ell$ is the third index, and $c_2(X)=\csc^2\pi X$ for $X\notin\Z$ and $c_2(X)=\frac13$ for $X\in\Z$. For $(A_0,A_1,A_2)=(c,a,b)$ and $(y_0,y_1,y_2)=(z,x,y)$, the sum $\mathcal C^*(J)$ is $\mathfrak e(a,b,c\mid x,y,z)+\mathfrak e(b,c,a\mid y,z,x)+\mathfrak e(c,a,b\mid z,x,y)$, with Dieter's sums $\mathfrak e$ of Table~\ref{tab:cot} and his convention $\cot\pi X=0$ for $X\in\Z$ \cite[(2.1)]{Di84}, and \eqref{eq:dieter} is Dieter's three-term law \cite[Theorem 2.3]{Di84}, which he states for real shifts, with $c_2$ as in \cite[(2.4)]{Di84}.

Corollary~\ref{cor:beck} contains the non-generic cases of order $0$ of \cite[Section 4]{Bc03}. For $d\ge2$ and pairwise coprime moduli, Bayad and Raouj prove Beck's law of all orders at all shifts, with the local terms in closed form \cite[Theorem 7]{BR23}. At non-generic real shifts, their law is the limit of Beck's law at generic shifts (Corollary~\ref{cor:beck}). Its case of order $0$ and real shifts is the last statement of Corollary~\ref{cor:beck} for these moduli, and for $d=2$, it is Dieter's law \cite[Section 4.3]{BR23}. The form of Theorem~\ref{thmC} at arbitrary shifts and the last statement of Corollary~\ref{cor:beck} also follow directly from the residue theorem on a period rectangle, as in the proof of Corollary~\ref{cor:Ezero}. Indeed, $L_\psi(X;s)\e(-sX)$ decays exponentially as $\mathrm{Im}\,X\to\pm\infty$, by \eqref{eq:kappaL} and \eqref{eq:Lpsi}, so $\Lambda_\D$ does too, because $C\sigma=\sum_iA_is_i$, and $g_J$ tends to $(\mp i)^{d+1}$. For $g_J$ and its derivatives, this is the method of \cite[Section 5.2]{BR23}.

\subsection{Two laws with a class number}\label{sec:classno}
Let $\chi$ be a primitive character modulo $f>1$, and let
\begin{equation}\label{eq:tauB}
\tau(\chi)=\sum_{j \bmod f}\chi(j)\,\e(j/f),\qquad B_{k,\chi}=f^{k-1}\sum_{j=0}^{f-1}\chi(j)B_k(j/f)
\end{equation}
be its Gauss sum and its generalized Bernoulli numbers. For $\lambda^f\ne1$,
$\Bt_{1,\lambda,\chi}(0)=G(\chi,\lambda)/(\lambda^f-1)$ by
\eqref{eq:twistdef}.

Now let $\chi$ be odd, let $a,b,c\in\N$ be pairwise coprime and prime to $f$, and let $\D$ be the datum with columns $(a,0,\one,1)$, $(b,0,\one,1)$, $(c,0,\one,1)$ and $(1,0,\chi,1)$. Theorem~\ref{thmB}, applied to $\D$, gives a law for twisted sums of products of three sawtooth functions (Corollary~\ref{cor:sawclassno}), and Theorem~\ref{thmC}, applied to $\D$, gives one for twisted sums of products of three cotangents (Corollary~\ref{cor:classno}).

\begin{corollary}\label{cor:sawclassno}
Let $\chi$ be an odd primitive character modulo $f>1$, and let $a,b,c\in\N$ be pairwise coprime and prime to $f$. Then, with $B_{k,\chi}$ as in \eqref{eq:tauB},
\[
\sum_{j=1}^{f-1}\chi(j)\,\Bbc_1(aj/f)\,\Bbc_1(bj/f)\,\Bbc_1(cj/f)=\Sigma_a+\Sigma_b+\Sigma_c+\frac{B_{3,\chi}}{3f^2}\Bigl(\frac{bc\,\overline\chi(a)}{a^2}+\frac{ca\,\overline\chi(b)}{b^2}+\frac{ab\,\overline\chi(c)}{c^2}\Bigr)+\frac{B_{1,\chi}}{4},
\]
where
\[
\Sigma_a=\sum_{k=1}^{a-1}\Bigl(\Bbc_1(bk/a)\,\Bbc_1(ck/a)\,\Bbc_{1,\chi}(fk/a)-\frac{c\,\Bbc_1(bk/a)+b\,\Bbc_1(ck/a)}{2f}\,\Bbc_{2,\chi}(fk/a)\Bigr),
\]
with $\Bbc_{N,\chi}$ as in \eqref{eq:twistdef}, and $\Sigma_b,\Sigma_c$ are obtained by permuting $(a,b,c)$. In particular, if $p\equiv3\pmod4$ is a prime $>3$, $\chi=\psi$ is the Legendre symbol modulo $p$, and $h(-p)$ is the class number of $\Q(\sqrt{-p})$, then the last term is $-h(-p)/4$.
\end{corollary}

\begin{proof}
Since $G(\chi,1)=0$, the boundary term vanishes, and the left side of Theorem~\ref{thmB} for $\D$ and $\br=(1,1,1)$ is $6\,\Phi_{1,1,1}(\D)$. After division by $6$, the theorem reads
\begin{align*}
&\sum_{h=1}^{f-1}\chi(h)\Btc_1(ah/f)\Btc_1(bh/f)\Btc_1(ch/f)\\
&\quad=\sum_{k=0}^{a-1}\Bigl(\Btc_1(bk/a)\Btc_1(ck/a)\Btc_{1,\chi}(fk/a)-\tfrac{c\Btc_1(bk/a)+b\Btc_1(ck/a)}{2f}\Btc_{2,\chi}(fk/a)+\tfrac{bc}{3f^2}\Btc_{3,\chi}(fk/a)\Bigr)\\
&\quad-\sum_{k=0}^{b-1}\Bigl(\Btc_1(-ak/b)\Btc_1(ck/b)\Btc_{1,\chi}(fk/b)+\tfrac{a\Btc_1(ck/b)-c\Btc_1(-ak/b)}{2f}\Btc_{2,\chi}(fk/b)-\tfrac{ac}{3f^2}\Btc_{3,\chi}(fk/b)\Bigr)\\
&\quad+\sum_{k=0}^{c-1}\Bigl(\Btc_1(-ak/c)\Btc_1(-bk/c)\Btc_{1,\chi}(fk/c)+\tfrac{b\Btc_1(-ak/c)+a\Btc_1(-bk/c)}{2f}\Btc_{2,\chi}(fk/c)+\tfrac{ab}{3f^2}\Btc_{3,\chi}(fk/c)\Bigr),
\end{align*}
where the three sums are the terms of the rotations $\D_1$, $\D_2$ and $\D_3$. Since $\Btc$ agrees with $\Bbc$ at every argument that is not an integer, the left side is that of the corollary, and since $\Btc_1(-x)=-\Btc_1(x)$ for $x\notin\Z$, the first two parts of the three sums give $\Sigma_a,\Sigma_b,\Sigma_c$ from $k\ne0$ and $\Btc_1(0)^2\,\Btc_{1,\chi}(0)=B_{1,\chi}/4$ from $k=0$, since $B_{2,\chi}=0$. The parts with $\Btc_{3,\chi}$ give the term with $B_{3,\chi}$, since $\sum_{k\bmod A}\Btc_{3,\chi}(fk/A)=A^{-2}\,\overline\chi(A)B_{3,\chi}$ for $\gcd(A,f)=1$, by \eqref{eq:twistdef} and the multiplication theorem for $B_3$. The case $\chi=\psi$ follows, since $B_{1,\psi}=-h(-p)$.
\end{proof}

For $\chi=\psi$, the term $-h(-p)/4$ takes the place of the constant $-\frac14$ of Rademacher's three-term law \cite{Ra54}, which is the case $r=s=1$ \cite[(5.3)]{Mi57} of the law of Mikol\'as in Table~\ref{tab:data}.

\begin{corollary}\label{cor:classno}
Let $\chi$, $a$, $b$ and $c$ be as in Corollary~\ref{cor:sawclassno}. Then, with $\tau(\overline\chi)$ and $B_{k,\overline\chi}$ as in \eqref{eq:tauB},
\[
\sum_{j=1}^{f-1}\chi(j)\cot\frac{\pi aj}{f}\cot\frac{\pi bj}{f}\cot\frac{\pi cj}{f}
=-\frac{2if}{\tau(\overline\chi)}\Bigl(\Sigma'_a+\Sigma'_b+\Sigma'_c-\frac{2B_{3,\overline\chi}}{3abc}-\frac{a^2+b^2+c^2}{3abc}\,B_{1,\overline\chi}\Bigr),
\]
where
$\Sigma'_a=\frac1a\sum_{k=1}^{a-1}\cot\frac{\pi bk}{a}\cot\frac{\pi ck}{a}\,\Bt_{1,\e(-k/a),\overline\chi}(0)$, with $\Bt_{1,\lambda,\overline\chi}$ as in \eqref{eq:twistdef}, and $\Sigma'_b,\Sigma'_c$ are obtained by permuting $(a,b,c)$. In particular, for $p$, $\psi$ and $h(-p)$ as in Corollary~\ref{cor:sawclassno}, the factor $-2if/\tau(\overline\chi)$ is $-2\sqrt p$, and the last term in the parentheses is $\frac{a^2+b^2+c^2}{3abc}\,h(-p)$.
\end{corollary}

\begin{proof}
Put $T(z)=\sum_{j=1}^{f-1}\chi(j)\cot\pi(z+j/f)$ and $g(z)=\cot(\pi az)\cot(\pi bz)\cot(\pi cz)T(z)$. We first show that the left side of the corollary is
\[
\pi\Res_{z=0}g(z)+\frac1a\sum_{k=1}^{a-1}\cot\frac{\pi bk}{a}\cot\frac{\pi ck}{a}\,T\Bigl(\frac ka\Bigr)
\]
plus the two sums obtained by permuting $(a,b,c)$. For $s_1,s_2,s_3\notin\Z$ with $f\sigma=as_1+bs_2+cs_3\notin\Z$, Theorem~\ref{thmC} for $\D$ reads
\begin{multline*}
\sum_{h=1}^{f-1}\chi(h)L(ah/f;s_1)L(bh/f;s_2)L(ch/f;s_3)=\frac fa\sum_{k=1}^{a-1}L(bk/a;-s_2)L(ck/a;-s_3)L_\chi(fk/a;\sigma)\\
-\frac fb\sum_{k=1}^{b-1}L(-ak/b;s_1)L(ck/b;-s_3)L_\chi(fk/b;\sigma)+\frac fc\sum_{k=1}^{c-1}L(-ak/c;s_1)L(-bk/c;s_2)L_\chi(fk/c;\sigma)\\
-2\pi if\Res_{w=0}\Lambda_\D(w),
\end{multline*}
where $\Lambda_\D(w)=L(-aw;s_1)L(-bw;s_2)L(-cw;s_3)L_\chi(fw;\sigma)$. Here the terms with $h=0$ and $k=0$ are left out, since they have a factor at a pole, and the last term is the local term at $w=0$, which is the only point of the strip $0\le\mathrm{Re}\,w<1$ at which two factors of $\Lambda_\D$ have a pole, since $a,b,c$ are pairwise coprime and prime to $f$ and $\chi(0)=0$. We add these identities over the eight choices of signs in $(s_1,s_2,s_3)=(\pm\frac1{4a},\pm\frac1{4b},\pm\frac1{4c})$. In all eight cases, $f\sigma$ is $\pm\frac14$ or $\pm\frac34$, so $L_\chi(fz;\sigma)=T(z)/(2if)$ by \eqref{eq:kappaL} and \eqref{eq:Lpsi}, since $\sum_j\chi(j)=0$. Each of the other factors depends on one of the signs only, and $L(Y;s)+L(Y;-s)=-i\cot\pi Y$ for $0<s<1$. So the left sides add up to $i$ times the left side of the corollary, the three sums on the right add up to $i$ times the three sums in the claim, and the local terms add up to $i\pi\Res_{z=0}g(z)$.

For primitive $\chi$, $\chi(N)=\tau(\overline\chi)^{-1}\sum_k\overline\chi(k)\e(kN/f)$ and $\sum_N\e(N\theta)/(N+x)=\pi\e(-\theta x)(\cot\pi x+i)$ for $0<\theta<1$, where the sum is the limit of the sums over $|N|\le M$, give
\[
T(z)=-\frac{2if}{\tau(\overline\chi)}\,\Bt_{1,\e(-z),\overline\chi}(0),
\]
and $\Bt_{1,\e(-z),\overline\chi}(0)=\sum_{N\ge1}B_{N,\overline\chi}\,(-2\pi iz)^{N-1}/N!$ near $z=0$, by Lemma~\ref{lem:Pfun}(b) and \eqref{eq:twistgf}. Since $B_{2,\overline\chi}=0$ and $\cot(\pi az)\cot(\pi bz)\cot(\pi cz)=(\pi^3abcz^3)^{-1}-(a^2+b^2+c^2)(3\pi abcz)^{-1}+O(z)$, we get
\[
\pi\Res_{z=0}g(z)=-\frac{2if}{\tau(\overline\chi)}\Bigl(-\frac{2B_{3,\overline\chi}}{3abc}-\frac{a^2+b^2+c^2}{3abc}\,B_{1,\overline\chi}\Bigr).
\]
The case $\chi=\psi$ follows, since $\overline\psi=\psi$, $\tau(\psi)=i\sqrt p$ and $B_{1,\psi}=-h(-p)$.
\end{proof}

The polynomial $a^2+b^2+c^2$ of Rademacher's law reappears here, with the class number as a factor of its coefficient. For $a=b=c=1$, the sums $\Sigma'_a,\Sigma'_b,\Sigma'_c$ are empty and
the corollary gives $\sum_{j=1}^{p-1}\psi(j)\cot^3(\pi j/p)=2\sqrt p\,(2B_{3,\psi}/3-h(-p))$, the case $n=3$ of the evaluation of cotangent power sums in \cite[Theorem~1]{CANT22}. In terms of $g$, the identity in the proof says that the residues of $g$ in the strip $0\le\mathrm{Re}\,z<1$ add up to $0$. Since $T(z)\to0$ uniformly in $\mathrm{Re}\,z$ as $\mathrm{Im}\,z\to\pm\infty$ and the cotangents stay bounded, this also follows directly by integrating $g$ over the boundary of a period rectangle. This is the method of Berndt and Zaharescu \cite{BZ04}, a contour integral of a function built from the Gauss sum, with which they evaluated sums of quotients of powers of sines by class numbers.

Corollary~\ref{cor:classno} follows from the case $n=3$, $m=1$ of Kozuka's law \cite[Theorem 2]{Ko07} for $\overline\chi$ (Remark~\ref{rem:kozuka}), together with its case $n=2$, $m=1$ (Snyder's law \cite[p.~301]{Sn88}) for the pairs $(a,b)$, $(b,c)$ and $(c,a)$. Kozuka works with sawtooth sums and the generalized Bernoulli number $B_{1,\overline\chi}$, and writes neither the cotangent sum nor the class number.

\section{The twisted elliptic law}\label{sec:ell}

\subsection{Orbit sums and Kronecker's theta function}\label{sec:orbit}

\begin{lemma}\label{lem:kronecker}
Let $\psi$ be a character modulo $m$, $\tau\in\Hb$, $u\in\C$ with
$mu\notin\Z+m\tau\Z$, and $X\in\R$ with $(j+X)/m\notin\Z$ whenever $\psi(j)\ne0$, and let $P_{u,\psi}$ and $\cE^\tau_{u,\psi}$ be as in \eqref{eq:PE}. Then the series $\cE^\tau_{u,\psi}(X)$ converges absolutely, locally uniformly in $u$, and
\[
\cE^\tau_{u,\psi}(X)=\sum_{j \bmod
m}\psi(j)\,\cE^{m\tau}_{mu}\Bigl(\frac{j+X}{m}\Bigr),\qquad
\cE^\tau_{u,\psi}(X+m)=\cE^\tau_{u,\psi}(X).
\]
For $m=1$, $0<X<1$ and $u\notin\Z+\Z\tau$, $\cE^\tau_u(X)=(2\pi i)^{-1}\e(uX)F_\tau(X\tau,u)$, with $F_\tau$ as in \eqref{eq:Ftau}.
\end{lemma}

\begin{proof}
By Lemma~\ref{lem:Pfun}(a), $P_{u+\nu\tau,\psi}(X)=\sum_j\psi(j)P_{mu+\nu
m\tau}((j+X)/m)$, which gives the two displayed relations once convergence is
known for $m=1$. Let $m=1$ and $0<X<1$, and put $q=\e(\tau)$. Then
$P_{u+\nu\tau}(X)=\e(uX)q^{\nu X}/(\e(u)q^\nu-1)$. For $\nu\to+\infty$, the
denominator tends to $-1$, and for $\nu\to-\infty$, we may write the term as
$\e(u(X-1))q^{\nu(X-1)}/(1-\e(-u)q^{-\nu})$, whose denominator tends to $1$.
Hence the terms are $O(|q|^{\nu X})$ and $O(|q|^{|\nu|(1-X)})$, locally
uniformly in $u$. Kronecker's formula (see \cite{We76} and \cite[\S3, Theorem (vii)]{Za91}), which in our normalization reads $F_\tau(z,u)=-2\pi i\sum_{\nu\in\Z}\e(\nu z)/(1-\e(u)q^\nu)$
for $0<\mathrm{Im}\,z<\mathrm{Im}\,\tau$, gives the last statement with
$z=X\tau$.
\end{proof}

At non-generic shifts, some terms of Theorem~\ref{thm:A} below may have a factor at a pole, and the orbit sum of such a factor diverges. As a function of $Z$, $F_\tau(Z,v)$ has period $1$, satisfies $F_\tau(Z+\tau,v)=\e(-v)F_\tau(Z,v)$, and has simple poles at the points of $\Z+\Z\tau$, with residue $1$ at $Z=0$ \cite[\S3, Theorem (ii) and (v)]{Za91}, and $F_\tau(-Z,-v)=-F_\tau(Z,v)$, since $\theta$ is odd. Let $\psi$ be a character modulo $m$, let $A=am$ with $a\in\N$, and let $mu\notin\Z+\Z\tau/a$. By Lemma~\ref{lem:kronecker} at $\tau/A$, $\cE^{\tau/A}_{u,\psi}(X)=\sum_j\psi(j)\cE^{\tau/a}_{mu}((j+X)/m)$, and by its last statement at $\tau/a$, extended to all real arguments that are not integers by periodicity, we have
\begin{equation}\label{eq:Emero}
\cE^{\tau/A}_{u,\psi}(X)=\frac{1}{2\pi i}\sum_{j \bmod m}\psi(j)\,\e\bigl(u(j+X)\bigr)F_{\tau/a}\Bigl(\frac{(j+X)\tau}{A},mu\Bigr)
\end{equation}
whenever the orbit sum converges. The summands depend only on $j$ modulo $m$, and we use \eqref{eq:Emero} to define $\cE^{\tau/A}_{u,\psi}$ as a meromorphic function of $X\in\C$. It has period $m$, is multiplied by $\e(Au/\tau)$ under $X\mapsto X+A/\tau$, has simple poles exactly at the points $j+\nu A/\tau$ with $j,\nu\in\Z$ and $\psi(-j)\ne0$, with residue $\psi(-X)A/(2\pi i\tau)$ at an integer $X$ with $\psi(-X)\ne0$, and satisfies $\cE^{\tau/A}_{-u,\psi}(-X)=-\psi(-1)\cE^{\tau/A}_{u,\psi}(X)$.

\subsection{Proof of the twisted elliptic law}
For $\D$, $\tau$, $u_1,\dots,u_n$, $l$ and $\sigma$ as in Theorem~\ref{thm:A} below, but with arbitrary complex shifts $x_1,\dots,x_n,z$, put
\begin{equation}\label{eq:LambdaE}
\Lambda^\tau_{\D,l}(w)=\e(-lw)\prod_{i=1}^{n}\cE^{\tau/A_i}_{u_i,\psi_i}(x_i-A_iw)\;\cE^{\tau/C}_{\sigma,\chi}(z+Cw)\qquad(w\in\C),
\end{equation}
with $\cE$ as in \eqref{eq:Emero}, so that $\Lambda^\tau_{\D,0}$ is the function $\Lambda^\tau_\D$ of Proposition~\ref{prop:tel}.

\begin{theorem}[twisted elliptic law with an additive character]\label{thm:A}
\emergencystretch=1.5em
Let $\D$ be an $n$-datum as in \eqref{eq:datum} and \eqref{eq:Cn} with $a_1,\dots,a_n\in\N$, let $\tau\in\Hb$, $u_1,\dots,u_n\in\C$ and $l\in\Z$, and put $\sigma=C^{-1}(\sum_iA_iu_i+l)$. Suppose that $m_iu_i\notin\Z+\Z\tau/a_i$ for all $i$ and that $m_0\sigma\notin\Z+\Z\tau/c$. Let $X_i(h)$, $\theta_f$ and $\ve_k$ be as in \eqref{eq:Phidef} and \eqref{eq:notation}, and $\cE$ as in \eqref{eq:PE}. If the shifts are generic \textup{(}Section~\ref{sec:datum}\textup{)}, then
\begin{multline*}
\sum_{h \bmod C}\chi(h)\,\e\Bigl(\frac{lh}{C}\Bigr)\prod_{i=1}^{n}\cE^{\tau/A_i}_{u_i,\psi_i}\bigl(X_i(h)\bigr)
=\sum_{k=1}^{n}\ve_k\sum_{f \bmod
A_k}\psi_k(f)\prod_{i<k}\cE^{\tau/A_i}_{u_i,\psi_i}(x_i-A_i\theta_f)\\
\times\prod_{i>k}\cE^{\tau/A_i}_{-u_i,\psi_i}(A_i\theta_f-x_i)\;\e\Bigl(-l\Bigl(\frac
zC+\theta_f\Bigr)\Bigr)\cE^{\tau/C}_{\sigma,\chi}(z+C\theta_f).
\end{multline*}
For arbitrary shifts $x_1,\dots,x_n,z\in\C$, the function $\Lambda=\Lambda^\tau_{\D,l}$ of \eqref{eq:LambdaE} is an elliptic function for the lattice $\Z+\Z\tau^{-1}$. At a pole $w=-(h+z)/C$ of its last factor at which no other factor has a pole, its residue is $(2\pi i\tau)^{-1}\e(lz/C)$ times the term with index $h$ on the left side, and at a pole $w=\theta_f$ of its $k$-th factor at which no other factor has a pole, it is $-(2\pi i\tau)^{-1}\e(lz/C)$ times the term with indices $k$ and $f$ on the right side. Hence the identity holds when the terms with a factor at a pole are left out on both sides and $-2\pi i\tau\,\e(-lz/C)\sum_{w_0}\Res_{w=w_0}\Lambda(w)$, the sum of the local terms, is added to the right side, where $w_0$ runs over the points of a period parallelogram at which at least two factors of $\Lambda$ have a pole, and a factor $\cE^{\tau/A}_{u,\psi}(X)$, whose character $\psi$ is $\psi_i$ or $\chi$, is at a pole when $X=j+\nu A/\tau$ with $j,\nu\in\Z$ and $\psi(-j)\ne0$. For $l=0$ and real shifts, this is Proposition~\ref{prop:tel}, which for trivial characters is a
case of the elliptic law \eqref{eq:ellaw} (Proposition~\ref{prop:residue}).
\end{theorem}

\begin{proof}
For $\nu\in\Z^n$, apply Proposition~\ref{prop:periodized} to the parameters
$u_i+\nu_i\tau/A_i$. Then $\sigma$ becomes $\sigma+N\tau/C$ with
$N=\nu_1+\dots+\nu_n$, and the hypotheses of Proposition~\ref{prop:periodized}
hold, because $m_i(u_i+\nu_i\tau/A_i)=m_iu_i+\nu_i\tau/a_i$ and
$m_0(\sigma+N\tau/C)=m_0\sigma+N\tau/c$ are not integers. Sum the resulting
identities over $\nu\in\Z^n$. By genericity, no argument of a factor is an
integer, so by Lemma~\ref{lem:kronecker}, every orbit sum below converges
absolutely. On the left, the sum is the product of the $n$ series
$\sum_{\nu_i}P_{u_i+\nu_i\tau/A_i,\psi_i}(X_i(h))=\cE^{\tau/A_i}_{u_i,\psi_i}(X_i(h))$.
In the $k$-th term, the factor with index $i\ne k$ depends on $\nu$ only through
$\nu_i$, the factor $P_{\sigma+N\tau/C,\chi}(z+C\theta_f)$ only through $N$, and
the weights $\e(lh/C)$ and $\e(-l(z/C+\theta_f))$ not at all. Since
$\nu\mapsto((\nu_i)_{i\ne k},N)$ is a bijection of $\Z^n$, the sum of the $k$-th
terms is the product of the series
$\cE^{\tau/A_i}_{u_i,\psi_i}(x_i-A_i\theta_f)$ for $i<k$,
$\cE^{\tau/A_i}_{-u_i,\psi_i}(A_i\theta_f-x_i)$ for $i>k$, and
$\cE^{\tau/C}_{\sigma,\chi}(z+C\theta_f)$; for $i>k$, we use
$\sum_{\nu_i}P_{-u_i-\nu_i\tau/A_i,\psi_i}=\cE^{\tau/A_i}_{-u_i,\psi_i}$.
Absolute convergence justifies all rearrangements.

For arbitrary shifts, $\Lambda$ has period $1$, since $A_i=a_im_i$ and $C=cm_0$. Under $w\mapsto w+\tau^{-1}$, its factors are multiplied by $\e(-A_iu_i/\tau)$, $\e(C\sigma/\tau)$ and $\e(-l/\tau)$, whose product is $1$ because $C\sigma=\sum_iA_iu_i+l$. Modulo $\Z+\Z\tau^{-1}$, the poles of the last factor are the points $-(h+z)/C$ with $\chi(h)\ne0$, and those of the $k$-th factor are the points $\theta_f$ with $\psi_k(f)\ne0$. At $-(h+z)/C$, the last factor has residue $\chi(h)/(2\pi i\tau)$, $\e(-lw)=\e(l(h+z)/C)$, and the other factors are $\cE^{\tau/A_i}_{u_i,\psi_i}(X_i(h))$. At $\theta_f$, the $k$-th factor has residue $-\psi_k(f)/(2\pi i\tau)$, $\e(-l\theta_f)=\e(lz/C)\e(-l(z/C+\theta_f))$, and $\cE^{\tau/A_i}_{u_i,\psi_i}(x_i-A_i\theta_f)=-\psi_i(-1)\cE^{\tau/A_i}_{-u_i,\psi_i}(A_i\theta_f-x_i)$ for $i>k$, which gives $\ve_k$. A term with $\chi(h)\ne0$, or with $\psi_k(f)\ne0$, has a factor at a pole exactly when another factor of $\Lambda$ has a pole at its point, and the other terms without a factor at a pole vanish. So the residue theorem for $\Lambda$, sorted by the number of factors that have a pole at each point, gives the identity with the local terms. For real shifts, every pole of $\Lambda$ is congruent modulo $\Z+\Z\tau^{-1}$ to a real one, and two real points are congruent only when they differ by an integer, so the points $w_0$ are those of $[0,1)$ at which at least two factors have a pole, as in Proposition~\ref{prop:tel}.
\end{proof}

Let the characters be trivial. Then \eqref{eq:Emero} and $F_\tau(-Z,-v)=-F_\tau(Z,v)$ show that $\Lambda(w)$ is $-(2\pi i)^{-n-1}\e(\sigma z+\sum_iu_ix_i)$ times $H(-w\tau)$, with $H$ as in \eqref{eq:H} for $A_0=C$, $p_0=z\tau/C$, $u_0=-\sigma$ and $p_i=-x_i\tau/A_i$, where $\sum_{i=0}^nA_iu_i=-l$. So the form of Theorem~\ref{thm:A} at arbitrary shifts is, up to a nonzero factor, the last statement of Proposition~\ref{prop:residue} for these $p$ and $u$. With characters, $\Lambda$ is a linear combination of such functions, by the last statement of Lemma~\ref{lem:twistcusps}.

\subsection{Proof of \texorpdfstring{Theorem~\ref{thmA}(i) and~\ref{thmA}(ii), the cusps $i\infty$ and~$0$}{Theorem A(i) and A(ii), the cusps i∞ and 0}}
We now prove parts (i) and (ii) of Theorem~\ref{thmA}. Corollary~\ref{cor:cusp-infty} treats the cusp
$i\infty$, and Corollary~\ref{cor:cusp0} the cusp $0$.

\begin{corollary}[the cusp $i\infty$]\label{cor:cusp-infty}
Let $\D$ be as in Theorem~\ref{thm:A}, with real shifts, and let $u\in\C^n$ and $l\in\Z$ with $m_iu_i\notin\Z$ for all $i$ and $m_0\sigma\notin\Z$, where $\sigma=C^{-1}(\sum_iA_iu_i+l)$ as in Theorem~\ref{thm:A}. As $\mathrm{Im}\,\tau\to\infty$, every factor in Theorem~\ref{thm:A} that is not at a pole tends to the corresponding function $P_{u,\psi}$ of \eqref{eq:PE}, and Theorem~\ref{thm:A} becomes Proposition~\ref{prop:periodized}, where at non-generic shifts, the local term at a point $w_0\in[0,1)$ tends to the sum of the terms of Proposition~\ref{prop:periodized} on its right side with $\theta_f-w_0\in\Z$ minus the sum of those on its left side with $-(h+z)/C-w_0\in\Z$. For $u_i=\ell_i+w_i/(2\pi i)$ with $\ell_i,w_i\in\C$, Proposition~\ref{prop:periodized} is
Theorem~\ref{thm:R} at the point $w$ for the Apostol parameters
$\alpha_i=\e(\ell_i)$ and $\gamma=\e(C^{-1}(\sum_iA_i\ell_i+l))$, and every
datum satisfying \eqref{eq:Cn} has parameters of this form, with $l=0$ when $\gcd(A_1,\dots,A_n,C)=1$. Thus the cusp
$i\infty$ of Theorem~\ref{thm:A} is the generating-function law
\textup{(Theorem~\ref{thm:R})} for every datum, at the points $w$ where the hypotheses hold, which form a dense open set, and Theorem~\ref{thmB} is its Laurent expansion.
\end{corollary}

\begin{proof}
For $\mathrm{Im}\,\tau$ large, the hypotheses of Theorem~\ref{thm:A} hold,
because the imaginary part of $m_iu_i+\nu\tau/a_i$ is nonzero for $\nu\ne0$, and
similarly for $m_0\sigma$. By the bounds in the proof of
Lemma~\ref{lem:kronecker}, the sum of the terms with $\nu\ne0$ of each orbit sum
tends to $0$ as $|q|\to0$, since the denominators stay bounded away from $0$
once $|q|$ is small. The second statement follows from Lemma~\ref{lem:Pfun}(b)
and the phase computation in the proof of Proposition~\ref{prop:periodized},
read backwards. Finally, given $\alpha_i$ and $\gamma$ satisfying \eqref{eq:Cn},
choose $\ell_i$ with $\e(\ell_i)=\alpha_i$; then
$\e(C^{-1}\sum_iA_i\ell_i)^C=\gamma^C$, so
$\gamma=\e(C^{-1}(\sum_iA_i\ell_i+l))$ for some $l\in\Z$. Replacing $\ell_i$ by $\ell_i+k_i$ and $l$ by $l-\sum_iA_ik_i+Cm$, with $k_i,m\in\Z$, changes neither the $\alpha_i$ nor $\gamma$, so $l$ can be taken to be $0$ when $\gcd(A_1,\dots,A_n,C)=1$.

For the local terms, let $\Lambda$ be as in \eqref{eq:LambdaE}, let $w_0$ be real, and put $w=w_0+\xi/\tau$. By \eqref{eq:Emero}, the $j$-th summand of the $i$-th factor of $\Lambda$ is $\psi_i(j)F_{\tau/a_i}(Y\tau/a_i-\xi,m_iu_i)$ times $(2\pi i)^{-1}\e(m_iu_iY-u_iA_i\xi/\tau)$, with $Y=(j+x_i-A_iw_0)/m_i$ real, and the summands of the last factor are similar, with $+\xi$. If $Y\notin\Z$, then by Kronecker's formula, as in the proof of Theorem~\ref{thm:twofam}, this summand tends to $\psi_i(j)P_{m_iu_i}(Y)$, its value in $P_{u_i,\psi_i}(x_i-A_iw_0)$, uniformly for $|\xi|\le\frac12$. If $Y\in\Z$, then by quasi-periodicity and Lemma~\ref{lem:Fq}, it tends uniformly on $|\xi|=\frac12$ to $\psi_i(j)(\cot\pi m_iu_i-\cot\pi\xi)/(2i)$, which tends to $\psi_i(j)P_{m_iu_i}(Y\mp0)$ as $\mathrm{Im}\,\xi\to\pm\infty$, since $(\cot\pi v+i)/(2i)=\e(v)/(\e(v)-1)$ and $(\cot\pi v-i)/(2i)=1/(\e(v)-1)$. For the last factor, $\cot\pi\xi$ enters with the opposite sign, and $P_{m_0\sigma}(Y\pm0)$ appears. Put $\Lambda^\infty(w)=\e(-lw)\prod_iP_{u_i,\psi_i}(x_i-A_iw)\,P_{\sigma,\chi}(z+Cw)$ for real $w$. Then $\Lambda(w_0+\xi/\tau)$ converges uniformly on $|\xi|=\frac12$ to a polynomial $G$ in $\cot\pi\xi$, and since $x_i-A_iw$ decreases and $z+Cw$ increases with $w$, $G(\pm i\infty)=\Lambda^\infty(w_0\pm0)$. For large $\mathrm{Im}\,\tau$, $\Lambda(w_0+\xi/\tau)$ has no pole with $0<|\xi|\le\frac12$. Hence $\tau\Res_{w=w_0}\Lambda=\Res_{\xi=0}\Lambda(w_0+\xi/\tau)$ tends to $\Res_{\xi=0}G$, which is $(2\pi i)^{-1}(G(-i\infty)-G(i\infty))$ by the argument in the proof of Corollary~\ref{cor:Ezero}, since $G$ has period $1$. So the local term at $w_0$ tends to $\e(-lz/C)(\Lambda^\infty(w_0+0)-\Lambda^\infty(w_0-0))$.

By \eqref{eq:PE}, $\Lambda^\infty$ is $\e(\sigma z+\sum_iu_ix_i)$ times a product of functions $\Bt_{1,\lambda,\psi}$, which are constant between consecutive integers, so it is constant on every interval that contains no pole of a factor of $\Lambda$. At a pole of one factor alone, $\e(-lz/C)$ times its jump is minus the term with index $h$ on the left side of Proposition~\ref{prop:periodized}, or the term with indices $k$ and $f$ on its right side, as in the proof of Theorem~\ref{thm:A}, since $P_v(Y)-P_v(Y-0)=-1$ at every integer $Y$. In general, choose real numbers $t_1>\dots>t_n$ and $\zeta$ with $\zeta+t_n>0$, and replace
$x_i$ by $x_i+\epsilon A_it_i$ and $z$ by $z+\epsilon C\zeta$. For all small
$\epsilon>0$, the new shifts are generic, and every argument of a factor in
Proposition~\ref{prop:periodized} increases by a positive multiple of $\epsilon$; for instance,
$X_i(h)$ increases by $\epsilon A_i(\zeta+t_i)$, $x_i-A_i\theta_f$ by $\epsilon
A_i(t_i-t_k)$ for $i<k$, $A_i\theta_f-x_i$ by $\epsilon A_i(t_k-t_i)$ for $i>k$,
and $z+C\theta_f$ by $\epsilon C(\zeta+t_k)$. The poles near $w_0$ are then poles of one factor each, and the sum of the jumps of $\Lambda^\infty$ at them tends to its jump at $w_0$ as $\epsilon\to0^+$, since $\Lambda^\infty(w)$ depends continuously on the shifts at every $w$ that is not a pole of a factor of $\Lambda$. Since the functions $P_{u,\psi}$ are continuous from the right, the corresponding terms tend to those of the stated sum.
\end{proof}

At the cusp $0$, we use Riemann sums.

\begin{lemma}\label{lem:riemann}
If $g\in C^1(\R)$ and $g,g'\in L^1(\R)$, then
$\epsilon\sum_{\nu\in\Z}g(\nu\epsilon)\to\int_\R g(t)\,dt$ as $\epsilon\to0^+$.
\end{lemma}

\begin{proof}
\spaceskip=\fontdimen2\font plus \fontdimen3\font minus 1.15\fontdimen4\font For each $\nu$, $|\epsilon
g(\nu\epsilon)-\int_{\nu\epsilon}^{(\nu+1)\epsilon}g(t)\,dt|\le\epsilon\int_{\nu\epsilon}^{(\nu+1)\epsilon}|g'(t)|\,dt$.
Summing over $\nu$, we get $|\epsilon\sum_\nu g(\nu\epsilon)-\int
g|\le\epsilon\|g'\|_1$.
\end{proof}

\begin{corollary}[the cusp $0$]\label{cor:cusp0}
Keep the hypotheses of Theorem~\ref{thmC}, with real shifts, and take $u_i=s_i$ in
\eqref{eq:Achar}. For $\tau=i\epsilon$ with $\epsilon>0$, the hypotheses of
Proposition~\ref{prop:tel} hold, and as $\epsilon\to0^+$,
\[
\tau\,\cE^{\tau/A}_{s,\psi}(X)\to A\,L_\psi(X;s)
\]
for each factor, with $\cE$ and $L_\psi$ as in \eqref{eq:PE} and \eqref{eq:Lpsi}. Hence $\tau^n$ times the identity \eqref{eq:Achar} tends
to $A_1\cdots A_n$ times the identity of Theorem~\ref{thmC}, term by term, and at non-generic shifts, $\tau^n$ times its local term at each point tends to $A_1\cdots A_n$ times the local term of Theorem~\ref{thmC} at that point. In particular,
Proposition~\ref{prop:tel} implies Theorem~\ref{thmC} at real shifts.
\end{corollary}

\begin{proof}
Since $m_is_i$ is real and not an integer, $m_is_i\notin\Z+\Z i\epsilon/a_i$,
and similarly for $m_0\sigma$. With $\epsilon'=\epsilon/A$, we have
$(\tau/A)\cE^{\tau/A}_{s,\psi}(X)=i\epsilon'\sum_\nu g(\nu\epsilon')$ with
$g(t)=P_{s+it,\psi}(X)$. By Lemmas~\ref{lem:integral} and \ref{lem:riemann}, this
tends to $i\int g=L_\psi(X;s)$, which gives the limit. Multiply the identity
\eqref{eq:Achar} by $\tau^n$ and distribute one factor $\tau$ to each of the
$n$ factors of every term. The left side tends to $\prod_iA_i$ times the left
side of Theorem~\ref{thmC}, and the $k$-th term tends to $\prod_{i\ne k}A_i\cdot
C$ times the $k$-th term of Theorem~\ref{thmC} without its factor $C/A_k$, that
is, to $\prod_iA_i$ times the $k$-th term of Theorem~\ref{thmC}.

At non-generic shifts, we also need the limit near the poles. Let $v\notin\Z$ be real, and put $\tau''=-a/\tau=ia/\epsilon$. By \eqref{eq:Emero} and the transformation law $F_{-1/\tau}(z/\tau,u/\tau)=\tau\,\e(zu/\tau)F_\tau(z,u)$ \cite[\S3, Theorem (vi)]{Za91}, we have $(\tau/a)\cE^{\tau/a}_v(Y)=(2\pi i)^{-1}F_{\tau''}(Y,-v\tau'')$ as meromorphic functions of $Y$. Since $F_{\tau''}$ is symmetric, quasi-periodicity and oddness give $F_{\tau''}(Y,U-\tau'')=\e(Y)F_{\tau''}(Y,U)$ and $F_{\tau''}(Y,U)=-F_{\tau''}(-U,-Y)$, and Kronecker's formula gives
\[
\frac{\tau}{a}\,\cE^{\tau/a}_v(Y)=\e(\fl{v}Y)\sum_{\nu\in\Z}\frac{\e(\nu\{v\}\tau'')}{1-\e(-Y)\e(\nu\tau'')},
\]
which tends to $\e(\fl{v}Y)/(1-\e(-Y))=L(Y;v)$ as $\epsilon\to0^+$, uniformly on compact subsets of $\C\setminus\Z$. By \eqref{eq:Emero}, $\tau\cE^{\tau/A}_{s,\psi}(X)=a\sum_j\psi(j)(\tau/a)\cE^{\tau/a}_{ms}((j+X)/m)$, so by \eqref{eq:Lpsi}, it tends to $AL_\psi(X;s)$ uniformly on compact sets that avoid the poles of $L_\psi$. Hence $\tau^{n+1}\Lambda^\tau_\D$ tends to $A_1\cdots A_nC\,\Lambda_\D$ uniformly on small circles around each point $w_0$, inside which $\Lambda^\tau_\D$ has no other pole for small $\epsilon$, and its residues at $w_0$ converge.
\end{proof}

\begin{remark}\label{rem:transformation}
Kronecker's theta function satisfies
$F_{-1/\tau}(z/\tau,u/\tau)=\tau\,\e(zu/\tau)F_\tau(z,u)$ \cite[\S3, Theorem (vi)]{Za91}. With
$z=X\tau$ and Lemma~\ref{lem:kronecker}, we get, for $0<X<1$,
\[
\tau\,\cE^\tau_u(X)=\frac{1}{2\pi i}\,F_{-1/\tau}\Bigl(X,\frac u\tau\Bigr).
\]
So at the cusp $0$, the factors of \eqref{eq:Achar} are values of Kronecker's
theta function of the curve $\C/(\Z+\Z(-1/\tau))$ whose first argument is the
real point $X$, while $-1/\tau\to i\infty$, and whose second argument $u/\tau$ moves with $\tau$. By Corollary~\ref{cor:cusp0}, they tend to the cotangent functions $L$ of \eqref{eq:kappaL}. Indeed, for real $u=s$ and real $X$, both not integers, the last display, the symmetry $F_\tau(z,u)=F_\tau(u,z)$ and Lemma~\ref{lem:kronecker} give
\[
\tau\,\cE^{\tau}_{s}(X)=\e(sX)\,\cE^{-1/\tau}_{X}(-s),
\]
and $L(X;s)=\e(sX)P_X(-s)$. So the cotangent functions are, up to the phase $\e(sX)$, the functions \eqref{eq:Pu} with argument and parameter exchanged. At the points $X\tau$ along the other
period, Kronecker's function tends instead to the functions $P_u$ of
\eqref{eq:Pu}. This is the sense in which the sawtooth law and the cotangent law
are the two cusps of the elliptic law. Corollary~\ref{cor:cusp0} uses
the transformation law only for the local terms. Theorem~\ref{thmA}(iii) extends this picture to all
cusps (Section~\ref{sec:cusps}).
\end{remark}

\section{Zero shifts}\label{sec:zero}

The elliptic law \eqref{eq:ellaw}, as stated, needs generic shifts. We prove it
by the residue theorem, which also gives it at all shifts, with one local term at each point where poles meet, and then let all shifts vanish. At
zero shifts, the poles of the factors collide, and the residue at the origin is a new term.

\subsection{The residue theorem behind the elliptic law}\label{sec:residue}
Let $J$ be a finite set with $|J|\ge2$, let $A\in\N^J$ and $\tau\in\Hb$, and let
$p,u\in\C^J$ satisfy $u_i\notin\Z+\Z\tau/A_i$ for all $i$ and
\begin{equation}\label{eq:Ucond}
\sum_{i\in J}A_iu_i\in\Z.
\end{equation}
By the properties of $F_\tau$ recalled in Section~\ref{sec:orbit}, the $i$-th factor of
\begin{equation}\label{eq:H}
H(Z)=\prod_{i\in J}F_{\tau/A_i}(Z-p_i,u_i)
\end{equation}
has period $1$ and is multiplied by $\e(-A_iu_i)$ under $Z\mapsto Z+\tau$, so
that $H$ is an elliptic function for $\Z+\Z\tau$ by \eqref{eq:Ucond}. Modulo
$\Z+\Z\tau$, the $j$-th factor has simple poles at the points $p_j+f\tau/A_j$,
$f$ modulo $A_j$, with residues $\e(-fu_j)$. For $j\in J$, put
\begin{equation}\label{eq:Tj}
T_j(\tau;p,u)=\sum_{f \bmod A_j}\e(-fu_j)\prod_{i\in
J\setminus\{j\}}F_{\tau/A_i}\Bigl(p_j-p_i+\frac{f\tau}{A_j},u_i\Bigr).
\end{equation}

\begin{proposition}\label{prop:residue}
Let $J$, $A$, $\tau$, $p$ and $u$ be as in \eqref{eq:Ucond}, and let $T_j$ be as in \eqref{eq:Tj}. If $p_j-p_i\notin\Z+\Z\tau/\operatorname{lcm}(A_i,A_j)$ for all distinct $i,j\in
J$, then
\begin{equation}\label{eq:reslaw}
\sum_{j\in J}T_j(\tau;p,u)=0.
\end{equation}
For $J=\{0,1,\dots,n\}$, this is the elliptic law \eqref{eq:ellaw}. For $\D$, $\tau$, $u_1,\dots,u_n$ and $\sigma$ as in Proposition~\ref{prop:tel}, and for $A_0=C$, $p_0=z\tau/C$, $u_0=-\sigma$ and $p_i=-x_i\tau/A_i$ for $i\ge1$, the identity \eqref{eq:reslaw} is $(2\pi
i)^n\e(-\sigma z-\sum_iu_ix_i)$ times the identity \eqref{eq:Achar} with trivial
characters. Without the hypothesis on $p$, \eqref{eq:reslaw} holds when the terms of the $T_j$ with a factor at a pole are left out and $\sum_{Z_0}\Res_{Z=Z_0}H(Z)$ is added to its left side, where $Z_0$ runs over the points modulo $\Z+\Z\tau$ at which at least two factors of $H$ have a pole.
\end{proposition}

\begin{proof}
Under the hypothesis, no two poles of different factors of $H$ coincide, so $T_j$
is the sum of the residues of $H$ at the poles of its $j$-th factor, and the
residues of an elliptic function in a period parallelogram add up to $0$. In the
second statement, \eqref{eq:Ucond} holds because $C\sigma=\sum_iA_iu_i$, and the
hypothesis on the $p_i$ is the genericity of the shifts. By
Lemma~\ref{lem:kronecker}, extended to all real $X\notin\Z$ by periodicity,
$\cE^{\tau}_v(X)=(2\pi i)^{-1}\e(vX)F_\tau(X\tau,v)$. Hence the $h$-th term of
the left side of \eqref{eq:Achar} is $(2\pi i)^{-n}\e(\sigma z+\sum_iu_ix_i)$
times the $h$-th term of $T_0$. In the $f$-th term of the $k$-th sum on the
right, we use $F_\tau(-z,-u)=-F_\tau(z,u)$ for the $n-k$ factors with $i>k$ and
for the last factor. The signs from the factors with $i>k$ cancel
$\ve_k=(-1)^{n-k}$, the sign from the last factor remains, and the term becomes
$-(2\pi i)^{-n}\e(\sigma z+\sum_iu_ix_i)$ times the term of $T_k$ with $-f$ in
place of $f$. Without the hypothesis on $p$, the residue of $H$ at a pole of the $j$-th factor at which no other factor has a pole is still the corresponding term of $T_j$, and a term of $T_j$ has a factor at a pole exactly when its point is a pole of another factor. This gives the last statement.
\end{proof}

When the shifts vanish, every factor of $H$ has a pole at $Z=0$, and the residue
there is no longer a product of values of the factors. This residue is the
subject of the rest of the section.

\subsection{A lemma on Kronecker's theta function}

\begin{lemma}[{\cite[\S3, Theorem (iii)]{Za91}}]\label{lem:Fq}
Let $\tau\in\Hb$ and $q=\e(\tau)$, with $F_\tau$ as in \eqref{eq:Ftau}. For $|\mathrm{Im}\,z|<\mathrm{Im}\,\tau$ and
$|\mathrm{Im}\,u|<\mathrm{Im}\,\tau$,
\[
F_\tau(z,u)=\pi\cot\pi z+\pi\cot\pi
u+4\pi\sum_{j,k\ge1}\sin\bigl(2\pi(jz+ku)\bigr)\,q^{jk}.
\]
In particular, $F_\tau(z,u)\to\pi(\cot\pi z+\cot\pi u)$ as
$\mathrm{Im}\,\tau\to\infty$, uniformly for $z$ and $u$ in compact subsets of
$\C\setminus\Z$.
\end{lemma}

\subsection{The law at zero shifts}

\begin{theorem}[zero shifts, {\cite[Theorem 4.2(ii)]{Bay19}}]\label{thm:E}
Let $A_0,\dots,A_n\in\N$ be pairwise coprime, let $\tau\in\Hb$, and let
$u_0,\dots,u_n\in\C$ satisfy $u_i\notin\Z+\Z\tau/A_i$ and $\sum_iA_iu_i\in\Z$. Then, with $F_\tau$ as in \eqref{eq:Ftau},
\[
\sum_{j=0}^{n}\sum_{f=1}^{A_j-1}\e(-fu_j)\prod_{i\ne
j}F_{\tau/A_i}\Bigl(\frac{f\tau}{A_j},u_i\Bigr)=-\Res_{Z=0}\prod_{i=0}^{n}F_{\tau/A_i}(Z,u_i).
\]
\end{theorem}

\begin{proof}
Take $p=0$ in \eqref{eq:H}. Modulo $\Z+\Z\tau$, the poles of $H$ are $Z=0$ and
the points $f\tau/A_j$ with $1\le f\le A_j-1$. Since the $A_i$ are pairwise
coprime, $f\tau/A_j\notin\Z+\Z\tau/A_i$ for $i\ne j$, so only the $j$-th factor
is singular at $f\tau/A_j$, and the residue of $H$ there is
$\e(-fu_j)\prod_{i\ne j}F_{\tau/A_i}(f\tau/A_j,u_i)$. The residues of $H$ add up
to $0$. So Theorem~\ref{thm:E} is the case $p=0$ of the last statement of Proposition~\ref{prop:residue}.
\end{proof}

\subsection{The two cusps at zero shifts}
Let $\mathrm{td}(x)=x/(1-e^{-x})$, the power series of the Todd class. By Lemma~\ref{lem:Fq}, as
$\mathrm{Im}\,\tau\to\infty$,
\begin{equation}\label{eq:Qlim}
\frac{x}{2\pi i}\,F_\tau\Bigl(\frac{x}{2\pi i},u\Bigr)\to\frac x2\coth\frac x2+\frac{x}{2i}\cot\pi
u=\mathrm{td}(x)+\cB_{1,\lambda}\,x\qquad(\lambda=\e(u)).
\end{equation}
We now let $\mathrm{Im}\,\tau\to\infty$ in Theorem~\ref{thm:E}, and then prove directly a law that contains its limit at the cusp $0$.

\begin{corollary}[the cusp $i\infty$]\label{cor:Einfty}
Let $A_0,\dots,A_n\in\N$ be pairwise coprime and let
$\lambda_0,\dots,\lambda_n\in\C^\times\setminus\{1\}$ with
$\lambda_0^{A_0}\cdots\lambda_n^{A_n}=1$. Then, with $\Bt_{1,\lambda}(x)=\lambda^{-\fl{x}}/(\lambda-1)$,
\[
\sum_{j=0}^{n}\sum_{f=1}^{A_j-1}\lambda_j^{-f}\prod_{i\ne
j}\Bt_{1,\lambda_i}\Bigl(\frac{fA_i}{A_j}\Bigr)=-\frac{\lambda_0\lambda_1\cdots\lambda_n-1}{(\lambda_0-1)(\lambda_1-1)\cdots(\lambda_n-1)}.
\]
The right side is $-[t^n]\prod_i(\mathrm{td}(t)+\cB_{1,\lambda_i}t)$, where $\mathrm{td}(t)=t/(1-e^{-t})$, $\cB_{1,\lambda}=1/(\lambda-1)$ and $[t^n]$ denotes the coefficient of $t^n$.
\end{corollary}

\begin{proof}
\binoppenalty=10000 Choose $u_i$ with $\e(u_i)=\lambda_i$. Then $\sum_iA_iu_i\in\Z$, and the
hypotheses of Theorem~\ref{thm:E} hold when $\mathrm{Im}\,\tau$ is large. Let
$\mathrm{Im}\,\tau\to\infty$. For real $X\notin\Z$ and $\tau'=\tau/A_i$, by
Lemma~\ref{lem:kronecker} and the proof of Corollary~\ref{cor:cusp-infty}, we have
$F_{\tau'}(X\tau',u_i)=2\pi i\,\e(-u_iX)\cE^{\tau'}_{u_i}(X)\to2\pi
i\,\e(-u_iX)P_{u_i}(X)=2\pi i\,\Bt_{1,\lambda_i}(X)$, so with $X=fA_i/A_j$, the
left side of Theorem~\ref{thm:E} tends to $(2\pi i)^n$ times the left side of the
corollary. By Lemma~\ref{lem:Fq}, the residue on the right tends to
$\Res_{Z=0}\prod_i\pi(\cot\pi Z+\cot\pi u_i)$, which is $(2\pi
i)^n[t^n]\prod_i(\mathrm{td}(t)+\cB_{1,\lambda_i}t)$ by \eqref{eq:Qlim} with
$x=t=2\pi iZ$. To evaluate this coefficient, note that
$\mathrm{td}(t)+\cB_{1,\lambda}t=t(\lambda-e^{-t})/((\lambda-1)(1-e^{-t}))$, so
that it is the residue at $t=0$ of
$\prod_i(\lambda_i-e^{-t})/((\lambda_i-1)(1-e^{-t}))$. The substitution
$s=1-e^{-t}$, $dt=ds/(1-s)$, turns it into
\[
[s^n]\,\frac{1}{1-s}\prod_{i=0}^n\Bigl(1+\frac{s}{\lambda_i-1}\Bigr)=\prod_{i=0}^n\frac{\lambda_i}{\lambda_i-1}-\prod_{i=0}^n\frac{1}{\lambda_i-1},
\]
since the coefficient of $s^n$ is the sum of all elementary symmetric functions
of the $1/(\lambda_i-1)$ except the last. 
\end{proof}

The division-point formula of Bayad \cite[Theorem 4.5]{Bay19} is the case $\lambda_j=\e(\varphi_j/A_j)$ of Corollary~\ref{cor:Einfty} with real $\varphi_j$ and $A_j\ge2$, and the reciprocity law of Bayad and Raouj \cite[Theorem 1.2]{BR10}, \cite[Theorem 1]{BR11} is equivalent to the closed form in this corollary (Appendix~\ref{app:zero}). The identity of Corollary~\ref{cor:Einfty} is elementary. The step function $\ell\mapsto\prod_i\Bt_{1,\lambda_i}(A_i\ell)$ has period $1$, its jump at $f/A_j$ with $1\le f\le A_j-1$ is $-\lambda_j^{-f}\prod_{i\ne j}\Bt_{1,\lambda_i}(fA_i/A_j)$, its jump at $0$ is $-(\lambda_0\cdots\lambda_n-1)/\prod_i(\lambda_i-1)$, and its jumps over a period add up to $0$.

\begin{corollary}[Zagier's law with twists]\label{cor:Ezero}
Let $A_0,\dots,A_n\in\N$ be pairwise coprime, let $c_0,\dots,c_n\in\C$, and put
\[
\mathfrak h(c)=\frac{1}{2i}\Bigl(\prod_{i=0}^n(c_i+i)-\prod_{i=0}^n(c_i-i)\Bigr).
\]
Then
\[
\sum_{j=0}^{n}\frac{1}{A_j}\sum_{f=1}^{A_j-1}\prod_{i\ne j}\Bigl(\cot\frac{\pi
A_if}{A_j}+c_i\Bigr)=\mathfrak h(c)-\pi\Res_{z=0}\prod_{i=0}^{n}(\cot\pi
A_iz+c_i),
\]
where, with $[t^n]$ the coefficient of $t^n$,
\[
\pi\Res_{z=0}\prod_i(\cot\pi A_iz+c_i)=(2i)^n(A_0\cdots A_n)^{-1}[t^n]\prod_i\Bigl(\frac{A_it}2\coth\frac{A_it}2-\frac{ic_i}{2}A_it\Bigr).
\]
If $c_i=\cot\pi w_i$ with $\sum_iw_i\in\Z$, then $\mathfrak h(c)=0$.
\end{corollary}

\begin{proof}
The function $g(z)=\prod_i(\cot\pi A_iz+c_i)$ has period $1$, and its poles in
the strip $0\le\mathrm{Re}\,z<1$ are $z=0$ and the points $f/A_j$ with $1\le
f\le A_j-1$, where only the $j$-th factor is singular and the residue of $g$ is
$(\pi A_j)^{-1}\prod_{i\ne j}(\cot(\pi A_if/A_j)+c_i)$. As
$\mathrm{Im}\,z\to\pm\infty$, $\cot\pi A_iz\to\mp i$ uniformly in
$\mathrm{Re}\,z$. Integrating $g$ over the boundary of the rectangle
$x_0\le\mathrm{Re}\,z\le x_0+1$, $|\mathrm{Im}\,z|\le T$, with $x_0$ chosen so
that no pole lies on its vertical sides, and letting $T\to\infty$, the vertical
sides cancel and the horizontal sides give
$\prod_i(c_i+i)-\prod_i(c_i-i)=2i\,\mathfrak h(c)$. So the residues in the strip
add up to $\mathfrak h(c)/\pi$, which is the identity. For the residue term,
substitute $z=t/(2\pi i)$, so that $\cot\pi A_iz=i\coth(A_it/2)$ and
$i\coth(A_it/2)+c_i=(2i/(A_it))\bigl(\frac{A_it}2\coth\frac{A_it}2-\frac{ic_i}2A_it\bigr)$.
Finally, $\e(w)=(c+i)/(c-i)$ for $c=\cot\pi w$, so
$\prod_i(c_i+i)=\e(\sum_iw_i)\prod_i(c_i-i)$, and $\mathfrak h(c)=0$ when
$\sum_iw_i\in\Z$.
\end{proof}

When $\mathfrak h(c)=0$ and no $c_i$ equals $\pm i$, Corollary~\ref{cor:Ezero} is the limit of Theorem~\ref{thm:E} at the cusp $0$, just as Corollary~\ref{cor:Einfty} is its limit at the cusp $i\infty$.

\begin{corollary}[the cusp $0$]\label{cor:Ecusp0}
Let $A_0,\dots,A_n\in\N$ be pairwise coprime, let $w_0,\dots,w_n\in\C\setminus\Z$ with $w_0+\dots+w_n=0$, and put $c_i=\cot\pi w_i$. Let $\tau\in\Hb$ with $\mathrm{Im}\,\tau>|\mathrm{Im}\,w_i|$ for all $i$. Then Theorem~\ref{thm:E} applies at $-1/\tau$ with the parameters $u_i=w_i/(A_i\tau)$. As $\mathrm{Im}\,\tau\to\infty$, its identity, divided by $(\pi\tau)^nA_0\cdots A_n$, tends to the identity of Corollary~\ref{cor:Ezero}, in which $\mathfrak h(c)=0$: the term with $j$ and $f$ on the left tends to the term with $j$ and $A_j-f$, and the right side tends to $-\pi\Res_{z=0}\prod_i(\cot\pi A_iz+c_i)$. Every case of Corollary~\ref{cor:Ezero} with $\mathfrak h(c)=0$ and $c_i\ne\pm i$ for all $i$ arises in this way.
\end{corollary}

\begin{proof}
By the transformation law $F_{-1/\tau}(z/\tau,u/\tau)=\tau\,\e(zu/\tau)F_\tau(z,u)$ \cite[\S3, Theorem (vi)]{Za91}, with $A_i\tau$, $A_iz$ and $w_i$ in place of $\tau$, $z$ and $u$, and by $\sum_iw_i=0$, we have $\prod_iF_{-1/(A_i\tau)}(z/\tau,u_i)=\tau^{n+1}G_\tau(z)$ with $G_\tau(z)=\prod_iA_iF_{A_i\tau}(A_iz,w_i)$. So in the variable $z=\tau Z$, every residue in Theorem~\ref{thm:E} at $-1/\tau$ is $\tau^n$ times a residue of $G_\tau$: the term with $j$ and $f$ is $\tau^n$ times the residue at $-f/A_j$, and the right side is $-\tau^n\Res_{z=0}G_\tau$. By Lemma~\ref{lem:Fq}, $G_\tau(z)$ tends to $\prod_i\pi A_i(\cot\pi A_iz+c_i)$ uniformly on compact sets that avoid the poles, so these residues tend to those of the limit, which are $\pi^nA_0\cdots A_n$ times the terms of Corollary~\ref{cor:Ezero}. The hypotheses of Theorem~\ref{thm:E} hold at $-1/\tau$ because $w_i\notin\Z+\Z A_i\tau$, and $\mathfrak h(c)=0$ and the last statement follow from $\e(w_i)=(c_i+i)/(c_i-i)$, as at the end of the proof of Corollary~\ref{cor:Ezero}.
\end{proof}

For $c=0$, we have $\mathfrak
h(0)=(i^{n+1}-(-i)^{n+1})/(2i)$, which is $(-1)^{n/2}$ for even $n$ and $0$ for
odd $n$, so Corollary~\ref{cor:Ezero} becomes Zagier's law \eqref{eq:zag}
\cite{Za73} with its constant term. Zagier expresses the residue through the
Hirzebruch $L$-polynomials.

The proof of Corollary~\ref{cor:Ezero} is Zagier's proof of his law with the
twists $c_i$ added, as in Bayad's proofs of \cite[Theorem 4.4]{Bay19} and
\cite[Th\'eor\`eme 2.1]{Ba04b}, and it shows where the constant in Zagier's law
comes from. At zero shifts, \cite[Th\'eor\`eme 2.1]{Ba04b} is
the case of Corollary~\ref{cor:Ezero} in which any number of the moduli equal $1$ and
all twists equal $\cot\pi\varphi$, with $\varphi=k/d$ for a divisor $d\ge2$ of
$A_0+\dots+A_n$. The term $\mathfrak h(c)$ vanishes for the twists that come
from the elliptic law, and the untwisted point $c=0$ is not among them when $n$
is even.

\section{The other cusps}\label{sec:cusps}

\subsection{Lattices at the cusps}\label{sec:lattices}

We now treat all cusps, in the normalization of Jacobi forms. For $\gamma=\bigl(\begin{smallmatrix}a_\gamma&b_\gamma\\ c_\gamma&d_\gamma\end{smallmatrix}\bigr)\in\mathrm{SL}_2(\Z)$, Kronecker's theta function satisfies
\begin{equation}\label{eq:Ftrans}
F_{\gamma\tau}\Bigl(\frac{z}{c_\gamma\tau+d_\gamma},\frac{u}{c_\gamma\tau+d_\gamma}\Bigr)=(c_\gamma\tau+d_\gamma)\,\e\Bigl(\frac{c_\gamma zu}{c_\gamma\tau+d_\gamma}\Bigr)F_\tau(z,u)
\end{equation}
\cite[\S3, Theorem (vi)]{Za91}, and Remark~\ref{rem:transformation} used the case
$\gamma=\bigl(\begin{smallmatrix}0&-1\\ 1&0\end{smallmatrix}\bigr)$. Throughout
this section, $J$, $A$, $p$ and $u$ are as in Section~\ref{sec:zero}, now with
$\sum_iA_iu_i=0$, and we put $n=|J|-1$, $M=\operatorname{lcm}_iA_i$ and
$B(p,u)=\sum_iA_ip_iu_i$. The group $\Gamma^0(M)$ consists of the
$\gamma\in\mathrm{SL}_2(\Z)$ with $b_\gamma\equiv0\pmod M$.

\begin{proposition}\label{prop:jacobi}
Let $J$, $A$, $\tau$, $p$ and $u$ be as in \eqref{eq:Ucond}, with $\sum_iA_iu_i=0$, put $n=|J|-1$, $M=\operatorname{lcm}_iA_i$ and $B(p,u)=\sum_iA_ip_iu_i$, and let $T_j$ be as in \eqref{eq:Tj}. For $\gamma\in\mathrm{SL}_2(\Z)$ with $M\mid b_\gamma$ and $j\in J$,
\[
T_j\Bigl(\gamma\tau;\frac{p}{c_\gamma\tau+d_\gamma},\frac{u}{c_\gamma\tau+d_\gamma}\Bigr)=(c_\gamma\tau+d_\gamma)^n\,\e\Bigl(-\frac{c_\gamma B(p,u)}{c_\gamma\tau+d_\gamma}\Bigr)\,T_j(\tau;p,u).
\]
\end{proposition}

\begin{proof}
Since $A_i\mid b_\gamma$, we have $\gamma\tau/A_i=\gamma_i(\tau/A_i)$ with
$\gamma_i=\bigl(\begin{smallmatrix}a_\gamma&b_\gamma/A_i\\ A_ic_\gamma&d_\gamma\end{smallmatrix}\bigr)\in\mathrm{SL}_2(\Z)$,
and $A_ic_\gamma\cdot\tau/A_i+d_\gamma=c_\gamma\tau+d_\gamma$. Hence by \eqref{eq:Ftrans}, we have
\begin{equation}\label{eq:Fi}
F_{\gamma\tau/A_i}\Bigl(\frac{w}{c_\gamma\tau+d_\gamma},\frac{u_i}{c_\gamma\tau+d_\gamma}\Bigr)=(c_\gamma\tau+d_\gamma)\,\e\Bigl(\frac{c_\gamma A_iwu_i}{c_\gamma\tau+d_\gamma}\Bigr)F_{\tau/A_i}(w,u_i)\qquad(w\in\C).
\end{equation}
In the $f$-th term on the left, the $i$-th factor has the first argument
$w/(c_\gamma\tau+d_\gamma)$ with $w=p_j-p_i+f(a_\gamma\tau+b_\gamma)/A_j$. Since $\gcd(a_\gamma,A_j)=1$, we may
write $a_\gamma f=g+A_j\ell$ with $\ell\in\Z$, where $g$ runs over the residues modulo
$A_j$ as $f$ does. Since $fb_\gamma/A_j\in\Z$, by the quasi-periodicity of $F$, we have
$F_{\tau/A_i}(w,u_i)=\e(-\ell A_iu_i)F_{\tau/A_i}(p_j-p_i+g\tau/A_j,u_i)$.
Multiplying these relations over $i\ne j$, together with \eqref{eq:Fi} and the
factor $\e(-fu_j/(c_\gamma\tau+d_\gamma))$, and using $\sum_{i\ne j}A_iu_i=-A_ju_j$ and
$c_\gamma(a_\gamma\tau+b_\gamma)+1=a_\gamma(c_\gamma\tau+d_\gamma)$, we find that the $f$-th term on the left is
$(c_\gamma\tau+d_\gamma)^n\e(-c_\gamma B(p,u)/(c_\gamma\tau+d_\gamma))$ times the $g$-th term of $T_j(\tau;p,u)$.
\end{proof}

For the other elements of $\mathrm{SL}_2(\Z)$, the lattices
$\Z+\Z\gamma\tau/A_i$, multiplied by $c_\gamma\tau+d_\gamma$, are still lattices containing
$\Z+\Z\tau$ with cyclic quotient of order $A_i$, but their new points need not
lie on the line through $\tau$.

\begin{proposition}\label{prop:cusps}
Let $J$, $A$, $\tau$, $p$, $u$, $n$ and $B(p,u)$ be as in Proposition~\ref{prop:jacobi}, and let $\gamma\in\mathrm{SL}_2(\Z)$. For $i\in J$, put $d_i=\gcd(a_\gamma,A_i)$ and
$e_i=A_i/d_i$, choose $t_i\in\Z$ with $(a_\gamma/d_i)\,t_i\equiv b_\gamma\pmod{e_i}$, and put
$y_i=t_i/d_i$ and
\[
\mathcal F_i(z)=d_iF_{d_i(\tau+y_i)/e_i}(d_iz,d_iu_i),
\]
with $F_\tau$ as in \eqref{eq:Ftau}. Then
\[
\prod_{i\in J}F_{\gamma\tau/A_i}\Bigl(\frac{z-p_i}{c_\gamma\tau+d_\gamma},\frac{u_i}{c_\gamma\tau+d_\gamma}\Bigr)=(c_\gamma\tau+d_\gamma)^{n+1}\,\e\Bigl(-\frac{c_\gamma B(p,u)}{c_\gamma\tau+d_\gamma}\Bigr)\prod_{i\in J}\mathcal F_i(z-p_i)
\]
as meromorphic functions of $z\in\C$.
\end{proposition}

\begin{proof}
The integer $t_i$ exists because $\gcd(a_\gamma/d_i,e_i)=1$. Put
$\tau_i=d_i(\tau+y_i)/e_i=(d_i\tau+t_i)/e_i$. Then
$\gamma\tau/A_i=\gamma_i\tau_i$ with
$\gamma_i=\bigl(\begin{smallmatrix}a_\gamma/d_i&(b_\gamma-(a_\gamma/d_i)t_i)/e_i\\ e_ic_\gamma&d_id_\gamma-c_\gamma t_i\end{smallmatrix}\bigr)\in\mathrm{SL}_2(\Z)$,
and the lower row of $\gamma_i$ evaluated at $\tau_i$ is $d_i(c_\gamma\tau+d_\gamma)$. Hence by
\eqref{eq:Ftrans} for $\gamma_i$ at the arguments $d_iw$ and $d_iu_i$, we get
$F_{\gamma\tau/A_i}(w/(c_\gamma\tau+d_\gamma),u_i/(c_\gamma\tau+d_\gamma))=(c_\gamma\tau+d_\gamma)\,\e(c_\gamma A_iwu_i/(c_\gamma\tau+d_\gamma))\,\mathcal
F_i(w)$. Take $w=z-p_i$, multiply over $i$, and use $\sum_iA_iu_i=0$.
\end{proof}

\looseness=-1 For $\gamma\in\Gamma^0(M)$, the integer $a_\gamma$ is prime to every $A_i$, so $d_i=1$
for all $i$ and we may take $y_i=0$. Then Proposition~\ref{prop:cusps} is the
identity behind Proposition~\ref{prop:jacobi}. In general, the right side is the
function \eqref{eq:H} for another configuration of lattices. Put
$S=\{i\in J:A_i\mid a_\gamma\}$. If $d_i=1$, then $y_i\in\Z$ with $a_\gamma y_i\equiv
b_\gamma\pmod{A_i}$, and the lattice $\Z+\Z(\tau+y_i)/A_i$ of $\mathcal
F_i(z)=F_{(\tau+y_i)/A_i}(z,u_i)$ is obtained by adding a point with imaginary
part $\mathrm{Im}\,\tau/A_i$, as before. If $i\in S$, we may take $y_i=0$, so
that $\mathcal F_i(z)=A_iF_{A_i\tau}(A_iz,A_iu_i)$, and the lattice
$\frac{1}{A_i}\Z+\Z\tau$ is obtained by adding real points. If $1<d_i<A_i$, the
lattice $\frac1{d_i}\Z+\Z\frac{\tau+y_i}{e_i}$ has new points of both kinds, and
$y_i$ can be chosen in $\Z$ exactly when $\gcd(d_i,e_i)=1$. The residue
theorem applies to $\prod_i\mathcal F_i(z-p_i)$ as it does to $H$, and by
Proposition~\ref{prop:cusps}, its residues are
$(c_\gamma\tau+d_\gamma)^{-n}\e(c_\gamma B(p,u)/(c_\gamma\tau+d_\gamma))$ times those of $H$ at $\gamma\tau$, pole by
pole.

\subsection{The two families}\label{sec:families}
We now compute the limit of the residue theorem, line by line, for all lattices that occur.
Let $\tau=x+iT$ with $x$ fixed. For $i$ in a finite set $J$, fix $d_i,e_i\in\N$,
$y_i\in\frac1{d_i}\Z$, $w_i\in\C$ with $\lambda_i=\e(w_i)\ne1$, and
$\alpha_i,\beta_i\in\R$, and assume $\sum_ie_iw_i\in\Z$. Put
$\tau_i=d_i(\tau+y_i)/e_i$, $p_i=\alpha_i\tau+\beta_i$,
$\mathcal G_i(z)=d_iF_{\tau_i}(d_i(z-p_i),w_i)$ and
$H(z)=\prod_{i\in J}\mathcal G_i(z)$. The lattice of $\mathcal G_i$ is
$\frac1{d_i}\Z+\Z\frac{\tau+y_i}{e_i}$, which contains $\Z+\Z\tau$ with index
$d_ie_i$, and $H$ is elliptic for $\Z+\Z\tau$. Its poles lie
on the lines $\mathrm{Im}\,z=\ell T$ with $e_i(\ell-\alpha_i)\in\Z$ for some $i$.
For such $\ell$, put $X_i=e_i(\ell-\alpha_i)$, $S_\ell=\{i:X_i\in\Z\}$,
$c_i=\cot\pi w_i$ and
$\mathfrak h_\ell=\frac{1}{2i}\bigl(\prod_{i\in S_\ell}(c_i+i)-\prod_{i\in
S_\ell}(c_i-i)\bigr)$, and let $R_\ell(T)$ be the sum of the residues of $H$ at
its poles on the line $\mathrm{Im}\,z=\ell T$ modulo $\Z+\Z\tau$.

\begin{theorem}[the lines at a cusp]\label{thm:twofam}
Let $\tau$, $J$, $d_i$, $e_i$, $y_i$, $w_i$, $\lambda_i$, $\alpha_i$, $\beta_i$ and $H$ be as in Section~\ref{sec:families}, let $\ell\in\R$ with $e_i(\ell-\alpha_i)\in\Z$ for some $i\in J$, and let $X_i$, $S_\ell$, $c_i$, $\mathfrak h_\ell$ and $R_\ell(T)$ be as defined there. As $T\to\infty$,
\[
R_\ell(T)\to\Bigl(\prod_{i\in J}d_i\Bigr)(2\pi
i)^{|J|-1}\Bigl(\prod_{i\in S_\ell}\lambda_i-1\Bigr)\prod_{i\in
J}\Bt_{1,\lambda_i}(X_i),\qquad\text{where }\Bt_{1,\lambda}(X)=\frac{\lambda^{-\fl{X}}}{\lambda-1}.
\]
Hence the limit of the residue theorem $\sum_\ell R_\ell=0$ is the identity
\[
\sum_{\ell}\Bigl(\prod_{i\in S_\ell}\lambda_i-1\Bigr)\prod_{i\in
J}\Bt_{1,\lambda_i}\bigl(e_i(\ell-\alpha_i)\bigr)=0
\]
among products of first-order Apostol-Bernoulli values, the sum being over
such $\ell$ modulo $1$. On each line, the residues tend to a constant times those of the periodic function
$\prod_{i\in S_\ell}\pi d_i(\cot\pi d_i(\xi-r_i)+c_i)$ of the real variable
$\xi=z-\ell\tau$, where $r_i=\beta_i+(\ell-\alpha_i)y_i$, and the residues
of this function add up to $\pi^{|S_\ell|-1}\,\mathfrak h_\ell\prod_{i\in
S_\ell}d_i$, a cotangent law.
\end{theorem}

\begin{proof}
Fix $\ell$ and write $z=\ell\tau+\xi$. Since $d_i\tau=e_i\tau_i-d_iy_i$, we
have $d_i(z-p_i)=X_i\tau_i+\rho$ with $\rho$ real. If $i\notin S_\ell$, then
$X_i\notin\Z$, and $F_{\tau_i}(X_i\tau_i+\rho,w_i)\to2\pi
i\,\lambda_i^{-\fl{X_i}}/(\lambda_i-1)$ uniformly for $\rho$ in a strip $|\mathrm{Im}\,\rho|\le\delta$, by Kronecker's formula (proof of Lemma~\ref{lem:kronecker}), so this factor is constant on the
line in the limit. If $i\in S_\ell$, then by quasi-periodicity,
$F_{\tau_i}(X_i\tau_i+\rho,w_i)=\lambda_i^{-X_i}F_{\tau_i}(\rho,w_i)$, which tends to
$\lambda_i^{-X_i}\pi(\cot\pi\rho+c_i)$ uniformly on compact sets avoiding the
poles (Lemma~\ref{lem:Fq}). The poles of $H$ on the line are those of the
factors with $i\in S_\ell$. They lie at the points $\xi=r_i+k/d_i$, which do not depend on $T$, and on small circles around these points, $H(\ell\tau+\xi)$ converges uniformly to the
function $g_\ell(\xi)=K_\ell\prod_{i\in S_\ell}\pi
d_i\lambda_i^{-X_i}(\cot\pi d_i(\xi-r_i)+c_i)$, where $K_\ell$ is the product of
the limits of the other factors. Hence $R_\ell(T)$ tends to the sum of the residues of $g_\ell$ modulo $1$. The function $g_\ell$ has period $1$, and
$\cot\pi d(\xi-r)\to\pm i$ as $\mathrm{Im}\,\xi\to\mp\infty$, so by the argument
in the proof of Corollary~\ref{cor:Ezero}, we get
$\sum\mathrm{Res}\,g_\ell=\frac{1}{2\pi i}\bigl(g_\ell(-i\infty)-g_\ell(+i\infty)\bigr)=K_\ell\,\pi^{|S_\ell|-1}\,\mathfrak h_\ell\prod_{i\in
S_\ell}d_i\lambda_i^{-X_i}$,
and the same argument without the factors $K_\ell$ and $\lambda_i^{-X_i}$
gives the last assertion. Since $c_i+i=2i\lambda_i/(\lambda_i-1)$ and
$c_i-i=2i/(\lambda_i-1)$, we have $\mathfrak
h_\ell=(2i)^{|S_\ell|-1}\bigl(\prod_{i\in S_\ell}\lambda_i-1\bigr)\prod_{i\in
S_\ell}(\lambda_i-1)^{-1}$. With $K_\ell=\prod_{i\notin S_\ell}2\pi
i\,d_i\Bt_{1,\lambda_i}(X_i)$ and
$\Bt_{1,\lambda_i}(X_i)=\lambda_i^{-X_i}/(\lambda_i-1)$ for $i\in S_\ell$, we get the stated limit.
\end{proof}

If no two of the functions $\mathcal G_i$ have a common pole, a condition that does not involve $T$, then all poles of $H$ and of the functions $g_\ell$ are simple, and the limit of the residue theorem, divided by $\pi^{|J|-1}\prod_id_i$, is the mixed law
\begin{equation}\label{eq:mixed}
\sum_{\ell}\;\prod_{i\notin S_\ell}2i\,\Bt_{1,\lambda_i}(X_i)\prod_{i\in S_\ell}\lambda_i^{-X_i}\sum_{j\in S_\ell}\frac{1}{d_j}\sum_{k \bmod d_j}\;\prod_{i\in S_\ell\setminus\{j\}}\Bigl(\cot\pi d_i\Bigl(r_j-r_i+\frac{k}{d_j}\Bigr)+c_i\Bigr)=0,
\end{equation}
in which $\ell$ runs as in the theorem. In general, the proof of Theorem~\ref{thm:twofam} shows that every residue of $H$ on a line tends to the corresponding residue of $g_\ell$, so \eqref{eq:mixed} holds with its local terms, that is, when the terms with a factor at a pole are left out and $\pi\sum_{\xi_0}\Res_{\xi=\xi_0}\prod_{i\in S_\ell}(\cot\pi d_i(\xi-r_i)+c_i)$ is added to its sum over $j$ and $k$ for each $\ell$, where $\xi_0$ runs over the points of $[0,1)$ at which at least two of these factors have a pole. For a line $\ell$, write $K_\ell$ for the product in \eqref{eq:mixed} before the sum over $j$, and $C_\ell$ for the sum over $j$ and $k$, with its local terms. Since $K_\ell\,\mathfrak h_\ell=(2i)^{|J|-1}\bigl(\prod_{i\in S_\ell}\lambda_i-1\bigr)\prod_{i\in J}\Bt_{1,\lambda_i}(X_i)$, as in the proof of Theorem~\ref{thm:twofam}, the left side of \eqref{eq:mixed} is
\begin{equation}\label{eq:split}
\sum_\ell K_\ell\,C_\ell=\sum_\ell K_\ell\,\bigl(C_\ell-\mathfrak h_\ell\bigr)+(2i)^{|J|-1}\sum_\ell\Bigl(\prod_{i\in S_\ell}\lambda_i-1\Bigr)\prod_{i\in J}\Bt_{1,\lambda_i}(X_i),
\end{equation}
and the two parts vanish by laws of the two kinds. By the last assertion of Theorem~\ref{thm:twofam}, $C_\ell=\mathfrak h_\ell$ for every $\ell$. This is a cotangent law: it is \eqref{eq:twistcot} for the set $S_\ell$, the moduli $d_i$, the shifts $d_ir_i$ and the constants $-c_i$, with its local terms when two of these factors have a common pole. The last sum is the left side of the identity of the theorem, which is a generating-function law: for $J=\{0,\dots,n\}$, it is Theorem~\ref{thm:R} at $w=0$ for the datum with trivial characters and the columns $(e_i,-e_i\alpha_i,\one,\lambda_i)$, $1\le i\le n$, and $(e_0,e_0\alpha_0,\one,\lambda_0^{-1})$, with the terms on each line combined. It is also elementary: its $\ell$-th term is $h(\ell-0)-h(\ell)$ for the step function $h(\ell)=\prod_{i\in J}\Bt_{1,\lambda_i}(e_i(\ell-\alpha_i))$, which has period $1$. So \eqref{eq:mixed} is a linear combination of cotangent laws, one on each line, with the coefficients $K_\ell$, and of one generating-function law for the moduli $e_i$. At every cusp, the elliptic law splits in this way.

\subsection{Proof of \texorpdfstring{Theorem~\ref{thmA}(iii), the other cusps}{Theorem A(iii), the other cusps}}\label{sec:proofAiii}
\begin{lemma}[the factors at a cusp]\label{lem:factorcusp}
Let $\gamma\in\mathrm{SL}_2(\Z)$, let $\psi$ be a character modulo $m$, let $A=am$ with $a\in\N$, let $u\in\C$ with $Au\notin\Z$, and let $X\in\R$ with $(j+X)/m\notin\Z$ whenever $\psi(j)\ne0$. Then, with $\cE$ as in \eqref{eq:Emero} and $Q$ as in \eqref{eq:Qpsi}, as $\mathrm{Im}\,\tau\to\infty$,
\[
(c_\gamma\tau+d_\gamma)^{-1}\,\cE^{\gamma\tau/A}_{u/(c_\gamma\tau+d_\gamma),\psi}(X)\to Q^{\gamma,A}_{u,\psi}(X).
\]
\end{lemma}

\begin{proof}
By \eqref{eq:Emero}, $\cE^{\tau/A}_{u,\psi}(X)=\sum_{j}\psi(j)\,\cE^{\tau/a}_{mu}((j+X)/m)$ for all $\tau$, where $j$ runs over the residues modulo $m$ with $\psi(j)\ne0$. So by \eqref{eq:Qpsi}, it suffices to treat the trivial character, where $\cE^{\tau/a}_v(Y)=(2\pi i)^{-1}\e(vY)F_{\tau/a}(Y\tau/a,v)$: for $v\in\C$ with $av\notin\Z$ and $Y\in\R\setminus\Z$, we show that $(c_\gamma\tau+d_\gamma)^{-1}\cE^{\gamma\tau/a}_{v/(c_\gamma\tau+d_\gamma)}(Y)$ tends to $Q^{\gamma,a}_v(Y)$. Let $\delta$ and $a'$ be as in \eqref{eq:Qtriv}, put $e=a/\delta$, choose $t\in\Z$ with $a't\equiv b_\gamma\pmod e$, which is possible because $\gcd(a',e)=1$, and put $\tau'=(\delta\tau+t)/e$ and $N=(b_\gamma-a't)/e$. As in the proof of Proposition~\ref{prop:cusps}, $\gamma\tau/a=\gamma'\tau'$ with $\gamma'=\bigl(\begin{smallmatrix}a'&N\\ ec_\gamma&\delta d_\gamma-c_\gamma t\end{smallmatrix}\bigr)\in\mathrm{SL}_2(\Z)$, so that $Nc_\gamma e\equiv-1\pmod{a'}$ and $N$ is an integer as in \eqref{eq:Qtriv}, and by \eqref{eq:Ftrans} for $\gamma'$,
\[
F_{\gamma\tau/a}\Bigl(\frac{w}{c_\gamma\tau+d_\gamma},\frac{v}{c_\gamma\tau+d_\gamma}\Bigr)=\delta\,(c_\gamma\tau+d_\gamma)\,\e\Bigl(\frac{c_\gamma awv}{c_\gamma\tau+d_\gamma}\Bigr)F_{\tau'}(\delta w,\delta v)\qquad(w\in\C).
\]
Take $w=Y(a_\gamma\tau+b_\gamma)/a$. Then $w/(c_\gamma\tau+d_\gamma)=Y\gamma\tau/a$ and $\delta w=a'Y\tau'+NY$, and since $c_\gamma(a_\gamma\tau+b_\gamma)=a_\gamma(c_\gamma\tau+d_\gamma)-1$, the exponential factors combine to $\e(a_\gamma vY)$. Hence
\[
(c_\gamma\tau+d_\gamma)^{-1}\,\cE^{\gamma\tau/a}_{v/(c_\gamma\tau+d_\gamma)}(Y)=\frac{\delta}{2\pi i}\,\e(a_\gamma vY)\,F_{\tau'}(a'Y\tau'+NY,\delta v).
\]
Here $\mathrm{Im}\,\tau'\to\infty$, and $\lambda=\e(\delta v)\ne1$, because $av\notin\Z$. If $a'Y\notin\Z$, then by quasi-periodicity and Kronecker's formula (proof of Lemma~\ref{lem:kronecker}), $F_{\tau'}(a'Y\tau'+NY,\delta v)\to2\pi i\,\lambda^{-\fl{a'Y}}/(\lambda-1)$, and $\e(a_\gamma vY)\,\lambda^{-\fl{a'Y}}/(\lambda-1)=P_{\delta v}(a'Y)$, because $a_\gamma v=a'\delta v$. If $a'Y\in\Z$, then $NY\notin\Z$, because $N$ is prime to $a'$ and $Y\notin\Z$. By quasi-periodicity and Lemma~\ref{lem:Fq}, $F_{\tau'}(a'Y\tau'+NY,\delta v)=\lambda^{-a'Y}F_{\tau'}(NY,\delta v)\to\lambda^{-a'Y}\pi(\cot\pi NY+\cot\pi\delta v)$, and $\e(a_\gamma vY)\,\lambda^{-a'Y}=1$.
\end{proof}

\begin{lemma}[reduction to trivial characters]\label{lem:twistcusps}
Let $\D$, $\tau$, $u_1,\dots,u_n$ and $\sigma$ be as in Proposition~\ref{prop:tel}, with generic shifts. For $j=(j_0,\dots,j_n)\in\Z^{n+1}$, let $\D_j$ be the datum with trivial characters, multipliers $a_i$ and $c$, shifts $(j_i+x_i)/m_i$ and $(j_0+z)/m_0$, and Apostol parameters $1$. Then every $\D_j$, with the parameters $m_iu_i$ in place of $u_i$, has generic shifts and satisfies the hypotheses of Proposition~\ref{prop:tel}. The left side of \eqref{eq:Achar} for $\D$ and each of the $n$ terms on its right side are the sums, over $j_0$ modulo $m_0$ and $j_i$ modulo $m_i$, of $\chi(j_0)\prod_i\psi_i(j_i)$ times the corresponding expressions for $\D_j$ with these parameters, and the summands depend only on the residues of $j_0,\dots,j_n$. For arbitrary complex shifts and $l\in\Z$, the function \eqref{eq:LambdaE} for $\D$ is the sum, over the same $j$, of $\chi(j_0)\prod_i\psi_i(j_i)$ times the functions \eqref{eq:LambdaE} for $\D_j$ with the parameters $m_iu_i$.
\end{lemma}

\begin{proof}
If $\psi$ is a character modulo $m$ and $A=am$, then by Lemma~\ref{lem:kronecker} at $\tau/A$, we have
\[
\cE^{\tau/A}_{u,\psi}(X)=\sum_{j \bmod m}\psi(j)\,\cE^{\tau/a}_{mu}\Bigl(\frac{j+X}{m}\Bigr).
\]
Expanding every factor of \eqref{eq:Achar} in this way, with $h=j_0+m_0t$ on the left and $f=j_k+m_ks$ on the right, gives the last assertion. For $i>k$, the substitution $j_i\mapsto-j_i$ accounts for the factor $\psi_i(-1)$ in $\ve_k$. Replacing $j_i$ by $j_i+m_i$, or $j_0$ by $j_0+m_0$, adds $1$ to a shift of $\D_j$. This changes the arguments in \eqref{eq:Achar} for $\D_j$ by integers or shifts a summation variable by $1$, and $\cE^{\tau}_{u}$ has period $1$ by Lemma~\ref{lem:kronecker}, so the summands depend only on the residues. With $m_iu_i$ in place of $u_i$, the number $\sigma$ of $\D_j$ is $c^{-1}\sum_ia_im_iu_i=m_0\sigma$, so the hypotheses on the $u_i$ and on $\sigma$ are unchanged. Generic shifts for $\D$ give generic shifts for every $\D_j$, since $j_i/A_i\in\frac1{A_i}\Z$, $j_0/C\in\frac1C\Z$, $\frac1{a_i}\Z\subseteq\frac1{A_i}\Z$ and $\frac1c\Z\subseteq\frac1C\Z$. The last statement follows in the same way, since \eqref{eq:Emero} gives the displayed identity for all $X\in\C$, and with $l$, the number $\sigma$ of $\D_j$ is $c^{-1}(\sum_ia_im_iu_i+l)=m_0\sigma$.
\end{proof}

\begin{proof}[Proof of Theorem~\ref{thmA}(iii)]
The first statement is Lemma~\ref{lem:factorcusp}. Let $\mathrm{Im}\,\tau$ be so large that the hypotheses of Proposition~\ref{prop:tel} hold at $\gamma\tau$ with $u_i/(c_\gamma\tau+d_\gamma)$ in place of $u_i$, which is possible because $A_iu_i$ and $C\sigma$ are not integers. With these parameters, $\sigma$ becomes $\sigma/(c_\gamma\tau+d_\gamma)$. At generic shifts, no argument of a factor of \eqref{eq:Achar} is an integer, and every term of \eqref{eq:Achar} is a product of $n$ factors. By Lemma~\ref{lem:factorcusp}, the term divided by $(c_\gamma\tau+d_\gamma)^n$ tends to the same product of the functions $Q$. So \eqref{eq:Achar} tends, term by term, to
\begin{multline}\label{eq:cusplaw}
\sum_{h \bmod C}\chi(h)\prod_{i=1}^{n}Q^{\gamma,A_i}_{u_i,\psi_i}\bigl(X_i(h)\bigr)
=\sum_{k=1}^{n}\ve_k\sum_{f \bmod
A_k}\psi_k(f)\prod_{i<k}Q^{\gamma,A_i}_{u_i,\psi_i}(x_i-A_i\theta_f)\\
\times\prod_{i>k}Q^{\gamma,A_i}_{-u_i,\psi_i}(A_i\theta_f-x_i)\;Q^{\gamma,C}_{\sigma,\chi}(z+C\theta_f).
\end{multline}

For the local terms, we return to the lattices of Proposition~\ref{prop:cusps}. Suppose first that all characters are trivial. By Proposition~\ref{prop:cusps} and the paragraph after its proof, the residue theorem
for the elliptic law at $\gamma\tau$, with $p/(c_\gamma\tau+d_\gamma)$ and $u/(c_\gamma\tau+d_\gamma)$ in place of $p$ and $u$, is of the form of Section~\ref{sec:families} for $p_i=\alpha_i\tau+\beta_i$, with
$w_i=d_iu_i$. The condition $\lambda_i\ne1$ of Theorem~\ref{thm:twofam} holds when $A_iu_i\notin\Z$ for all $i\in J$, since $d_i$ divides $A_i$. For \eqref{eq:Achar}, the points of Proposition~\ref{prop:residue}, which are real multiples of $\tau$, become real multiples of $a_\gamma\tau+b_\gamma$, namely $p_0=z(a_\gamma\tau+b_\gamma)/C$ and $p_i=-x_i(a_\gamma\tau+b_\gamma)/A_i$ for $i\ge1$, so that $B(p,u)=-(a_\gamma\tau+b_\gamma)\Lambda$ with $\Lambda=z\sigma+\sum_ix_iu_i$. Since $c_\gamma(a_\gamma\tau+b_\gamma)=a_\gamma(c_\gamma\tau+d_\gamma)-1$, the factors of Propositions~\ref{prop:residue} and~\ref{prop:cusps} combine, and \eqref{eq:Achar} at $\gamma\tau$ is $(2\pi i)^{-n}(c_\gamma\tau+d_\gamma)^{n}\,\e(a_\gamma\Lambda)$ times the residue theorem for the function $\prod_i\mathcal F_i(z-p_i)$. Hence, by Theorem~\ref{thm:twofam}, the identity \eqref{eq:cusplaw} is $(2i)^{-n}\,\e(a_\gamma\Lambda)\prod_id_i$ times the mixed law \eqref{eq:mixed}: its left side comes from the terms of \eqref{eq:mixed} with $j=0$, and its $k$-th term, with the opposite sign, from those with $j=k$. So by \eqref{eq:split}, the identity \eqref{eq:cusplaw} is a linear combination of the cotangent laws $C_\ell=\mathfrak h_\ell$ on the lines, whose moduli are among the numbers $d_i=\gcd(a_\gamma,A_i)$, where $A_0=C$, and of one generating-function law for the moduli $e_i=A_i/d_i$. This is the last statement of part (iii) for trivial characters. At non-generic shifts, \eqref{eq:mixed} holds with its local terms, as stated after it. The local terms of \eqref{eq:Achar} at $\gamma\tau$, divided by $(c_\gamma\tau+d_\gamma)^n$, tend to $-(2i)^{-n}\,\e(a_\gamma\Lambda)\prod_id_i$ times these, residue by residue, since Proposition~\ref{prop:cusps} and the paragraph after the proof of Theorem~\ref{thm:A} are identities of meromorphic functions. These limits are the local terms of \eqref{eq:cusplaw}: at arbitrary shifts, \eqref{eq:cusplaw} holds when the terms with a factor at a pole are left out on both sides and its local terms are added to its right side.

With characters, by Lemma~\ref{lem:twistcusps}, applied at $\gamma\tau$ with the parameters $u_i/(c_\gamma\tau+d_\gamma)$, the left side of \eqref{eq:Achar} for $\D$ and each term on its right side are the sums over $j$ of $\chi(j_0)\prod_i\psi_i(j_i)$ times the corresponding expressions for the data $\D_j$ with the parameters $m_iu_i/(c_\gamma\tau+d_\gamma)$, and by its last statement, so is every residue of the function \eqref{eq:LambdaE} for $\D$, at the same point. The data $\D_j$ have trivial characters, and with the parameters $m_iu_i$, their numbers $A_iu_i$ and $\sum_iA_iu_i$ are those of $\D$. So the local terms of \eqref{eq:Achar} for $\D$, divided by $(c_\gamma\tau+d_\gamma)^n$, converge as well, and \eqref{eq:cusplaw} for $\D$, with its local terms at non-generic shifts, is the sum over $j$ of $\chi(j_0)\prod_i\psi_i(j_i)$ times \eqref{eq:cusplaw} for $\D_j$ with the parameters $m_iu_i$. Each of these identities is a linear combination of laws of the two kinds, by the first part of the proof.
\end{proof}

\begin{remark}[the cusp dictionary]\label{rem:dictionary}
By \eqref{eq:Qtriv}, at the cusp $a_\gamma/c_\gamma$, a factor with trivial character and modulus $A$ tends to a function $P$ of \eqref{eq:Pu} at the arguments $X$ with $a'X\notin\Z$, and to a cotangent at those with $a'X\in\Z$, where $a'=a_\gamma/\gcd(a_\gamma,A)$. At the cusp $i\infty$, where $a'=\pm1$, every factor is of the first kind, and for $\gamma=1$, \eqref{eq:cusplaw} is Proposition~\ref{prop:periodized} with $l=0$. At the cusp $0$, where $a_\gamma=0$ and $a'=0$, every factor is of the second kind, and \eqref{eq:cusplaw} is a cotangent law with the constant twists $\cot\pi A_iu_i$ and $\cot\pi C\sigma$. At every other cusp, a factor is of the second kind only at the arguments in $\frac1{a'}\Z$. So for trivial characters and shifts in general position, every cotangent law in \eqref{eq:split} is the identity $1=1$, and \eqref{eq:cusplaw} is again a law of the first kind, the generating-function law for the moduli $A_i/\gcd(a_\gamma,A_i)$ and $C/\gcd(a_\gamma,C)$. The two kinds of factors occur together only at special shifts, for which poles of several factors of $\prod_i\mathcal F_i(z-p_i)$ lie on one line, and then the cotangent law on that line is not trivial.

The limits in Theorem~\ref{thmA}(iii) divide the parameters $u_i$ by $c_\gamma\tau+d_\gamma$. Corollary~\ref{cor:cusp0} keeps the $u_i$ of
\eqref{eq:Achar} fixed and real instead, and its limits are the functions $L$ of Theorem~\ref{thmC} in place of the cotangents with constant twists. So the two limits at the cusp $0$ are different laws of the second kind: the first is a cotangent law with the twists $\cot\pi A_iu_i$, and the second is Theorem~\ref{thmC}, in which $\pm i$ takes the place of the twists, since $\ka(Y)=(\cot\pi Y+i)/(2i)$. At zero shifts, the first of these limits is the one in Corollary~\ref{cor:Ecusp0}, with $w_i=A_iu_i$.
\end{remark}

In \eqref{eq:cusplaw}, the characters enter through the sums \eqref{eq:Qpsi}, and these sums can vanish identically. For example, let all multipliers be $1$, let $\psi_1,\dots,\psi_n$ be trivial, let $\chi$ be the odd character modulo $4$, and let $a_\gamma=2$, so that $a'=2$ for every factor. Then $Q^{\gamma,4}_{\sigma,\chi}(X)=\sum_{j \bmod 4}\chi(j)\,P_{4\sigma}((j+X)/2)=0$ for all $X\notin\Z$, because the summand has period $2$ in $j$ and $\chi(j+2)=-\chi(j)$. So at generic shifts, every term on the right of \eqref{eq:cusplaw} is $0$. On the left, $X_i(h+2)=X_i(h)+\frac12$, so at generic shifts, $2X_i(h)\notin\Z$ for all $h$, and $Q^{\gamma,1}_{u_i}(X_i(h))=P_{u_i}(2X_i(h))$ is the same for $h$ and $h+2$. So the terms with $h$ and $h+2$ cancel. For this datum and every $\gamma$ with $a_\gamma=2$, the limit identity at generic shifts is $0=0$, and Theorem~\ref{thmA}(iii) gives no law. We do not determine the leading terms of the two sides of \eqref{eq:Achar} there.

\appendix
\makeatletter
\renewcommand\@seccntformat[1]{\@ifundefined{#1@cntformat}{\csname the#1\endcsname\quad}{\csname #1@cntformat\endcsname}}
\newcommand\section@cntformat{\appendixname\ \thesection\quad}
\makeatother

\section{How the earlier laws follow}\label{app:earlier}

\subsection{From the sawtooth law}

\begin{remark}\label{rem:BC}
For $X\notin\Z$, from (P2), we have
\[
F_{\alpha^{-1},\psi}(-X;-w)=-\psi(-1)F_{\alpha,\psi}(X;w).
\]
Hence, if no argument of any factor in Theorem~\ref{thm:R} is an integer, the
theorem takes the sign-free form
\[
\cG_{\D}(w)=\sum_{k=1}^{n}\sum_{f \bmod
A_k}\psi_k(f)\,\alpha_k^{f}\,F_{\gamma,\chi}(z+C\theta_f;W)\prod_{i\ne
k}F_{\alpha_i,\psi_i}(x_i-A_i\theta_f;w_i).
\]
For trivial characters and $\alpha_i=\gamma=1$, this contains the reciprocity
theorem of Beck and Chavez \cite[Theorem 2]{BC11}. Indeed, in their notation, put
$a_0=c$, $x_0=z$, replace $x_i$ by $-x_i$ for $i\ge1$, and put $y_i=a_iw_i$ and
$y_0=-\sum_{i\ge1}y_i$. Their sum with index $0$ is $\cG_{\D}(w)$, and after the
substitution $f\mapsto-f$ and an application of the parity of $F$, their sum with
index $k\ge1$ becomes minus the $k$-th term above. Beck and Chavez work with the
functions $\Bbc_n$ and assume that the moduli are pairwise coprime and that the
shifts are generic.
\end{remark}

\subsection{From the two-factor law}

\begin{remark}\label{rem:newform}
Let $k\ge2$, let $\chi_1,\chi_2$ be nonprincipal characters modulo $q_1,q_2>1$,
and let $a\in\Z$ and $c\in\N$ with $q_2\mid c$. By \eqref{eq:twistdef},
\[
\sum_{j \bmod c}\;\sum_{l \bmod
q_1}\overline{\chi_2}(j)\,\overline{\chi_1}(l)\,\Bbc_1\Bigl(\frac{j}{c}\Bigr)\Bbc_{k-1}\Bigl(\frac{aj}{c}+\frac{l}{q_1}\Bigr)=q_1^{2-k}\,\Phi_{1,k-1}\left(\begin{array}{cc|c}1&a&c/q_2\\ 0&0&0\\ \one&\overline{\chi_1}&\overline{\chi_2}\\ 1&1&1\end{array}\right)\qquad(\bB=\Bb).
\]
\looseness=-1 When $\chi_1,\chi_2$ are primitive with $\chi_1\chi_2(-1)=(-1)^k$, $q_1q_2\mid
c$ and $\gcd(a,c)=1$, the left side is the newform Dedekind sum of weight $k$
\cite[Theorem 1.7]{Tr26}, which for $k=2$ is the sum in \cite[Theorem 1.2]{SVY20}. The newform Dedekind sums are
therefore three-character sums of the kind treated in \cite{IJNT}, and
\cite[Corollary 3(iii)]{IJNT} gives a reciprocity formula for them, as
Tranbarger notes \cite[\S1.1]{Tr26}. For $a\in\N$, Corollary~\ref{thm:U} with
$\alpha=\beta=\gamma=1$ gives such laws, which exchange the moduli $a$ and $c$
as \eqref{eq:dedrec} does. The Fricke reciprocity law \cite[Theorem 1.3]{SVY20}, which relates the sums of two matrices of
$\Gamma_0(q_1q_2)$, and the Fricke reciprocity formula \cite[Theorem 1.19]{Tr26} are not single cases of Corollary~\ref{thm:U}. The law of \cite{SVY20} follows from the two-factor law applied twice, and so does its analog in every weight $k$, a law for the $k-1$ sums $\Phi_{r,k-r}$ of the same datum. Since these sums are the coefficients of the period polynomials of \cite{Tr26}, the formula \cite[Theorem 1.19]{Tr26} follows as well. We omit the proofs.
\end{remark}

\begin{remark}\label{rem:snyder}
Let $\chi$ be a primitive character modulo $f>1$. In our notation for the Bernoulli functions, Snyder's twisted function \cite[p.~301]{Sn88} is $f^{m-1}\sum_{a=0}^{f-1}\chi(a+x)\,\Btc_m((a+x)/f)$ for rational $x$ with denominator prime to $f$, where $\chi(a+x)$ is taken at the integer congruent to $a+x$ modulo $f$. For $x=h\mu/k$ with $\gcd(k,f)=1$, it equals $\Btc_{m,\chi}(f\bar fh\mu/k)$ of \eqref{eq:twistdef}, where $f\bar f\equiv1\pmod k$. So his sum $s^{\chi}_{1,m}(h,k)$, the sum over $\mu$ modulo $k$ of $\Btc_1(\mu/k)$ times his function at $h\mu/k$, is $\Phi_{m,1}(h,f,k\mid\chi,\one,\one)$ with $\bB=\Bt$, after $\mu$ is replaced by $f\mu$. In Corollary~\ref{thm:U} for this datum and $(r,s)=(m,1)$, the rotation $\D_2$ gives his double sum over $i,j$ modulo $f$, the rotation $\D_1$ gives his sum $s^{\chi}_{1,m}(k,h)$ and the number $B_{m+1,\chi}$, by the Chinese remainder theorem modulo $hf$, and the boundary term vanishes, since $\sum_{g\bmod f}\chi(t+hg)=0$. Multiplied by $\chi(k)(hk)^mf^{m-1}$, the corollary is his law. Snyder states this law without proof, referring to \cite{Na84} for an equivalent form, and he proves its case $\chi=\omega^{-m-1}$, where $\omega$ is the Teichm\"uller character modulo an odd prime $p$ and $m+1\not\equiv0\pmod{p-1}$, by $p$-adic interpolation \cite[Corollary]{Sn88}. Kozuka proves the law as the case $n=2$ of \cite[Theorem 2]{Ko07}.
\end{remark}

\begin{remark}\label{rem:nagasaka}
Let $\chi$ be a nontrivial primitive character modulo $N$, with $\tau(\chi)$ as in \eqref{eq:tauB}. For $k\ge1$, $0\le m\le2k$ and $V=\bigl(\begin{smallmatrix}a&b\\ c&d\end{smallmatrix}\bigr)$ with $c\ne0$ in the group generated by $\Gamma^0_0(N)=\{V\in\mathrm{SL}_2(\Z):b\equiv c\equiv0\pmod N\}$ and $T=\bigl(\begin{smallmatrix}0&-1\\ 1&0\end{smallmatrix}\bigr)$, Nagasaka's sums \cite{Na84} are, in our notation for the Bernoulli functions,
\[
S^{(m)}_{2k,\chi}(V)=\frac{\operatorname{sgn}(c)}{\tau(\chi)}\sum_{\mu\bmod cN}\;\sum_{\nu\bmod N}\chi(\mu)\,\chi(\nu)\,\Bbc_m\Bigl(\frac{\mu}{cN}\Bigr)\Bbc_{2k-m}\Bigl(\frac{a\mu+c\nu}{cN}\Bigr).
\]
By \eqref{eq:twistdef}, the sum over $\nu$ is $N^{1-2k+m}\,\Bbc_{2k-m,\chi}(a\mu/c)$, so that, for $c\ge1$,
\[
S^{(m)}_{2k,\chi}(V)=N^{1-2k+m}\,\tau(\chi)^{-1}\,\Phi_{m,2k-m}(1,a,c\mid\one,\chi,\chi)\qquad(\bB=\Bb).
\]
For $m=1$ and $V\in\Gamma^0_0(N)$, the double sum is the left side of the display in Remark~\ref{rem:newform} with $q_1=q_2=N$, $\chi_1=\chi_2=\overline\chi$ and $cN$ in place of $c$, so his sums of order $(1,2k-1)$ are the newform Dedekind sums of weight $2k$ with equal characters, up to the factor $\operatorname{sgn}(c)/\tau(\chi)$. His reciprocity law is \cite[Theorem 2]{Na84} with $U=T$, which relates $S^{(m)}_{2k,\chi}(TV)$ to the sums $S^{(l)}_{2k,\chi}(V)$ with $l\le m$. For $a,c\ge1$, it is Corollary~\ref{thm:U} for $\D=(1,c,a\mid\one,\chi,\chi)$ and $(r,s)=(m,2k-m)$, with $\bB=\Bb$, multiplied by $(-1)^m\chi(-1)a^{m-1}c^{2k-1-m}/\tau(\chi)$. The rotation $\D_2$ gives his terms with the sums of $V$, and his coefficients $\alpha_{m,l}=(-1)^{m-l}\binom{2k-1-l}{m-l}$, the rotation $\D_1$ gives his terms with the sums of $T$, which are products of numbers $B_{l,\chi}$, and his coefficients $\beta_{m,l}=(-1)^{m-l}\binom{l-1}{m-1}$, and the other terms vanish, since $G(\chi,1)=0$ and $\chi(0)=0$. The other signs of $a$ and $c$ follow by the substitutions $\mu\mapsto-\mu$ and $\nu\mapsto-\nu$ in the definition, since $B_{l,\chi}=0$ unless $\chi(-1)=(-1)^l$. For trivial $\chi$, where he needs $k>1$, his sums are the sums $\phi_{2k-m,m}(a,c)$ of Carlitz in Table~\ref{tab:data}.
\end{remark}

\subsection{From the cotangent law}

\begin{remark}\label{rem:BS}
Let $J$ be a finite set, $A\in\N^J$, $y\in\R^J$ generic as in Corollary~\ref{cor:kappa}, and $c\in\C^J$. Expanding the products and applying Corollary~\ref{cor:beck} to every
nonempty $U\subseteq J$, for which $\mathcal C(U)=\mathrm{Im}\,(i^{|U|})$ with $\mathcal C$ as in \eqref{eq:CJ}, we get the cotangent law with twists
\begin{multline}\label{eq:twistcot}
\sum_{j\in J}\frac{1}{A_j}\sum_{f \bmod A_j}\;\prod_{i\in
J\setminus\{j\}}\Bigl(\cot\pi\Bigl(A_i\frac{f+y_j}{A_j}-y_i\Bigr)-c_i\Bigr)\\
=\sum_{\emptyset\ne U\subseteq J}\mathcal C(U)\prod_{i\in J\setminus U}(-c_i)
=\frac{1}{2i}\Bigl(\prod_{j\in J}(i-c_j)-\prod_{j\in J}(-i-c_j)\Bigr),
\end{multline}
whose right side is $\mathrm{Im}\prod_{j\in J}(i-c_j)$ for real $c$. For arbitrary real $y$, the expansion of the function $\prod_{j\in J}(\cot\pi(A_jw-y_j)-c_j)$ and the last statement of Corollary~\ref{cor:beck} give \eqref{eq:twistcot} with its local terms: the terms with a factor at a pole are left out, and $\pi$ times the sum of the residues of this function at the points of the strip $0\le\mathrm{Re}\,w<1$ at which at least two of its factors have a pole is added to the left side. Conversely, since the monomials in $c$ are linearly independent, this identity gives back
the values of $\mathcal C(U)$ for all $U$. For $c_j=\cot\pi\varphi_j$ and shifts with
$A_jy_i-A_iy_j\notin\Z$, it is the cotangent law of Bayad and Simsek
\cite[Corollary 1.3]{BS11}, who prove it by contour integration.
\end{remark}

For generic shifts and real twists, Bayad's law \cite[Theorem 4.4]{Bay19}, in his notation and with $m_j=0$, is the analog of Corollary~\ref{cor:Ezero} without residue term, and its constant is $\mathfrak h(c)$ for $c_j=-\cot(\pi\varphi_j/a_j)$. It is the identity of Remark~\ref{rem:BS} with moduli $a_j'$, shifts $x_j'$ and constants $\cot(\pi\varphi_j/a_j)$, and his law with derivatives follows from it by differentiating in the shifts.

\begin{remark}\label{rem:BDR}
Let the characters be trivial, let $a_1,\dots,a_n,c$ be pairwise coprime, and let all shifts be $0$. By Theorem~\ref{thmC}, the residues of $\Lambda_\D$ at the points of the strip $0\le\mathrm{Re}\,w<1$ add up to $0$. With $q=\e(w)$ and $(b_0,\dots,b_n)=(c,a_1,\dots,a_n)$,
\[
\Lambda_\D(w)\,dw=\frac{(-1)^n}{2\pi i}\cdot\frac{q^{t-1}\,dq}{(q^{b_0}-1)\cdots(q^{b_n}-1)},\qquad t=c\bigl(\fl{\sigma}+1\bigr)-\sum_{i=1}^{n}a_i\fl{s_i}.
\]
So the residues of this form at the roots of unity add up to $0$. Since the moduli are pairwise coprime, its poles other than $q=1$ are simple, and this is the reciprocity law of Beck, Diaz and Robins for Fourier-Dedekind sums \cite[Theorem 8]{BDR02},
\[
\sum_{j=0}^{n}\frac{1}{b_j}\sum_{\substack{\lambda^{b_j}=1\\ \lambda\ne1}}\lambda^t\prod_{i\ne j}\frac{1}{\lambda^{b_i}-1}=-\Res_{q=1}\frac{q^{t-1}}{(q^{b_0}-1)\cdots(q^{b_n}-1)}.
\]
Since $t=\sum_ia_i(s_i-\fl{s_i})+c(1-\sigma+\fl{\sigma})$, we have $0<t<b_0+\dots+b_n$, and every such integer $t$ occurs (take all $s_i-\fl{s_i}$ equal, and use $\gcd(a_1,c)=1$ to choose $\sum_ia_i\fl{s_i}$ modulo $c$). For $c=1$ and small $s_i>0$, we have $t=1$, and by \cite[(3.2)]{Ca54}, with $1/k$ in place of $1/k^n$ \cite[p.~105]{Ko07}, this is Carlitz's law \cite[Theorem 1]{Ca54} without the factor $k_n^{n-2}$.
\end{remark}

\begin{remark}\label{rem:kozuka}
Let $\chi$ be a nontrivial primitive character modulo $q$, let $n\ge2$, and let $a_1,\dots,a_n\in\N$ be pairwise coprime and prime to $q$. Put $\mathbf a=(a_1,\dots,a_n)$, and let $\mathbf a_k$ be $\mathbf a$ without $a_k$. In the notation of \cite{Ko07}, Kozuka's law for multiple Dedekind sums attached to $\chi$ \cite[Theorem 2]{Ko07} reads
\begin{multline*}
\sum_{k=1}^{n}\chi(a_k)\,a_k^{m-1}s^{(n-1)}_{m,\chi}(\mathbf a_k;a_k)=\Bigl(-\frac12\Bigr)^{n-1}B_{m,\chi}\sum_{k=1}^{n}\frac1{a_k}+\frac{m!\,\bigl(B^{(n)}_{m+n-1,\chi}(\mathbf a)-B^{(n)}_{m+n-1,\chi}\bigr)}{a_1\cdots a_n\,(m+n-1)!}\\
-\sum_{l=1}^{n-1}\frac{Z^{(n)}_l(\mathbf a)}{l!}\,\frac{m!\,B^{(n-l)}_{m+n-1-l,\chi}}{(m+n-1-l)!}\qquad(m\ge1),
\end{multline*}
with $B_{m,\chi}$ as in \eqref{eq:tauB}. It is a case of Theorem~\ref{thmC}. Let $\D$ be the $n$-datum with columns $(a_i,0,\one,1)$ and summation column $(1,z,\overline\chi,1)$, where $z\in\C$ and $|z|<1/\max_ia_i$, and take $-1<s_i<0$ with $\sum_ia_is_i>-1$, so that $-1<q\sigma<0$. With $X=\e(-w)$ and $d_j=\e((j+z)/q)$, we get from \eqref{eq:kappaL} and \eqref{eq:Lpsi}
\[
\Lambda_\D(w)\,dw=\frac{1}{2\pi iq}\,R(X)\sum_{j=1}^{q-1}\frac{\overline\chi(j)\,dX}{X-d_j},\qquad R(X)=\prod_{i=1}^{n}\frac{1}{X^{a_i}-1}.
\]
Since the $a_i$ are pairwise coprime and prime to $q$ and $|z|<1/\max_ia_i$, the terms left out on the right are those with $f=0$ in the rotations, $w=0$ is the only local point, and all terms are analytic in $z$. The left side of Theorem~\ref{thmC} for $\D$ is $\sum_j\overline\chi(j)R(d_j)$, and the local term is $\sum_j\overline\chi(j)P(d_j)$, where
\[
P(X)=\frac{(X-1)^{-n}}{a_1\cdots a_n}+\sum_{l=1}^{n-1}\frac{Z^{(n)}_l(\mathbf a)}{l!}\,(X-1)^{l-n}
\]
is the principal part of $R$ at $X=1$ \cite[(14)]{Ko07}. The rotations add up to $\sum_j\overline\chi(j)H(d_j)$, where $H=R-P$ is the sum of the principal parts of $R$ at its other poles, which is Kozuka's function $H(X;\mathbf a)$ \cite[(13)]{Ko07}. Multiply by $\chi(-1)\tau(\chi)/q$, with $\tau(\chi)$ as in \eqref{eq:tauB}, and put $z=qt/(2\pi i)$. Then the rotations give Kozuka's function $H_\chi(e^t;\mathbf a)=q^{-1}\tau(\chi)\sum_j\overline\chi(j)H(\e(-j/q)e^t)$, whose coefficient of $t^{m-1}/m!$ is, by \cite[(9) and (20)]{Ko07}, the left side of the law minus $(-\frac12)^{n-1}B_{m,\chi}\sum_k1/a_k$, which comes from the terms $f=0$ left out of the rotations. By \cite[(19)]{Ko07}, applied to $\mathbf a$ and to $(1,\dots,1)$, the left side gives the term with $B^{(n)}_{m+n-1,\chi}(\mathbf a)$, and the local term gives the terms with $B^{(n)}_{m+n-1,\chi}$ and $Z^{(n)}_l(\mathbf a)$. Comparing the coefficients of $t^{m-1}$ gives the law for every $m\ge1$.
\end{remark}

\subsection{From the elliptic law}

\begin{lemma}[distribution relations]\label{lem:FAz}
For $\tau\in\Hb$, $A\in\N$ and $u\in\C\setminus{(\Z+\Z\tau/A)}$, with $F_\tau$ as in \eqref{eq:Ftau},
\[
F_\tau(Az,u)=\frac1A\sum_{k\bmod A}F_{\tau/A}\Bigl(z+\frac kA,u\Bigr),
\]
which is \cite[Proposition 1.2.1]{Zh20}, and if moreover $Au\notin\Z+\Z\tau$, then
\begin{equation}\label{eq:FAz2}
F_{\tau/A}(z,u)=\sum_{f\bmod A}\e(fu)\,F_\tau\Bigl(z+\frac{f\tau}{A},Au\Bigr).
\end{equation}
\end{lemma}

\begin{proof}
In the first relation, both sides have simple poles at the points $(a+b\tau)/A$ with residues $A^{-1}\e(-bu)$, have period $1/A$, and are multiplied by $\e(-u)$ under $z\mapsto z+\tau/A$, and a nonzero entire function with the last two properties exists only for $u\in\Z+\Z\tau$. In \eqref{eq:FAz2}, both sides have period $1$, are multiplied by $\e(-u)$ under $z\mapsto z+\tau/A$, and have simple poles at the points of $\Z+\Z\tau/A$ with residue $1$ at $z=0$, and a nonzero entire function with the first two properties exists only for $u\in\Z+\Z\tau/A$.
\end{proof}

\begin{remark}\label{rem:charollois}
For $\sigma\in M_N(\Z)$ with $\det\sigma\ne0$, a row vector $x\in\C^N$ and a
column vector $x'\in\C^N$, the elliptic cocycle of Charollois, announced in \cite[\S3]{CS16} and defined in \cite[Definition 2.1.1]{Zh20}, where it is denoted $\mathscr E$, is
\[
\mathscr K(\tau,\sigma,x,x')=\frac{1}{\det\sigma}\sum_{y,y'\in\Z^N/\sigma\Z^N}
\e(x\cdot y)\prod_{i=1}^{N}F_\tau\bigl((x\sigma)_i,(\sigma^{-1}(x'+y\tau+y'))_i\bigr),
\]
and $\mathscr K=0$ when $\det\sigma=0$. For nonzero $v_0,\dots,v_N\in\Z^N$ and
$\sigma^{(j)}=(v_0,\dots,\widehat{v_j},\dots,v_N)$, it satisfies
$\sum_j(-1)^j\mathscr K(\tau,\sigma^{(j)},x,x')=0$, which Zhang proves for $N=2,3$ and primitive $v_j$ \cite[Theorems 2.2.3 and 2.2.6]{Zh20}, hence for nonzero $v_j$ by \cite[(2.6)]{Zh20}, and states for all $N$ \cite[Theorem 2.2.13]{Zh20}, attributing the general case to Charollois. Let $J=\{0,\dots,n\}$, $A\in\N^J$ with $\gcd(A_0,\dots,A_n)=1$, and $p,u\in\C^J$ with $\sum_iA_iu_i=0$, let $e_0,\dots,e_n$ be the standard basis of $\Z^{n+1}$, let $v_i$ be the image of $e_i$ in $\Z^{n+1}/\Z A\cong\Z^n$,
define $x$ by $x\cdot v_i=u_i$, and put $x'=-\sum_iA_ip_iv_i$. Then, with $T_j$ as in \eqref{eq:Tj} and a sign independent of $j$,
\begin{equation}\label{eq:charollois}
(-1)^j\mathscr K(\tau,\sigma^{(j)},x,x')=\frac{\pm1}{A_0\cdots A_n}\sum_{k}
T_j\Bigl(\tau;p-\frac kA,u\Bigr),
\end{equation}
where $k$ runs over $\prod_i\Z/A_i\Z$ and $(p-k/A)_i=p_i-k_i/A_i$. So the
cocycle relation on $(v_0,\dots,v_n)$ is the average of \eqref{eq:reslaw} over
these translates of $p$, and for $A=(1,\dots,1)$, it is \eqref{eq:reslaw} itself.
Conversely, \eqref{eq:reslaw} for any $A$ is a linear combination of its case $A=(1,\dots,1)$, as we show at the end of this remark.
To see \eqref{eq:charollois}, note that $\Z^{n+1}/(\Z A+\sum_{i\ne j}\Z
e_i)\cong\Z/A_j\Z$ is generated by the image of $e_j$, so
$|\det\sigma^{(j)}|=A_j$ and $y,y'$ run over $mv_j,m'v_j$ with $m,m'$ modulo
$A_j$. Since $\sum_iA_iv_i=0$, the coordinates of $x'+(m\tau+m')v_j$ in the
basis $(v_i)_{i\ne j}$ are $A_i(p_j-p_i-(m\tau+m')/A_j)$, and
$\e(x\cdot y)=\e(mu_j)$. Then \eqref{eq:charollois} follows, with $f=-m$ and
$k_j=m'$, from Lemma~\ref{lem:FAz}. The sign is that of $(-1)^j\det\sigma^{(j)}$,
which does not depend on $j$, since by Cramer's rule,
$\sum_j(-1)^j\det\sigma^{(j)}v_j=0$ and every relation among the $v_j$ is a
multiple of $\sum_jA_jv_j=0$.

The cocycle relation for all nonzero $v_0,\dots,v_N$ reduces to the configurations above. If the $v_j$ do not span $\Q^N$, every term is $0$. Otherwise, they satisfy one relation $\sum_jc_jv_j=0$ with $\gcd(c_0,\dots,c_N)=1$, unique up to sign. Since $F_\tau(-z,-u)=-F_\tau(z,u)$, replacing a column $v_j$ by $-v_j$ changes the sign of the product in $\mathscr K$ and of $\det\sigma$, so it does not change $\mathscr K$, and we may take every $c_j\ge0$. For $g\in GL_N(\Z)$, we have $\mathscr K(\tau,g\sigma,xg^{-1},gx')=\det g\cdot\mathscr K(\tau,\sigma,x,x')$ \cite[Proposition 2.1.3]{Zh20}, and if the columns of $\sigma$ lie in $M=B\Z^N$ with $\det B=d>0$, then
\[
\mathscr K(\tau,\sigma,x,x')=\frac1d\sum_{t,t'\in\Z^N/M}\e(x\cdot t)\,\mathscr K\bigl(\tau,B^{-1}\sigma,xB,B^{-1}(x'+t\tau+t')\bigr),
\]
by \cite[Proposition 2.1.7]{Zh20}, since $t+Bs$ runs over $\Z^N/\sigma\Z^N$ as $t$ runs over $\Z^N/M$ and $s$ over $\Z^N/B^{-1}\sigma\Z^N$. If all $c_j>0$, take for $M$ the lattice spanned by the $v_j$. Then the vectors $B^{-1}v_j$ are, up to $GL_N(\Z)$, the images of $e_j$ in $\Z^{N+1}/\Z c$, so the relation is a weighted sum of the case $A=c$ above, in which $x$ and $x'$ are arbitrary. If $c_j=0$ for $j$ in a nonempty set $S$, the terms with $j\in S$ are $0$. With $M$ again the lattice spanned by all the $v_j$, $\Z^N$ is the direct sum of the lattice spanned by the $B^{-1}v_i$ with $i\notin S$ and the lattice with basis $(B^{-1}v_j)_{j\in S}$. So in a suitable basis of $\Z^N$, the matrices $B^{-1}\sigma^{(i)}$ with $i\notin S$, with the columns $B^{-1}v_j$, $j\in S$, moved to the end, are block diagonal with the identity as lower block. Now $\mathscr K$ changes sign when two columns of $\sigma$ are exchanged, and for a block diagonal $\sigma$, it is the product of its values on the blocks. Hence the term $(-1)^i\mathscr K(\tau,B^{-1}\sigma^{(i)},\cdot,\cdot)$ is, up to a sign and a factor that do not depend on $i$, the term of the relation in dimension $N-|S|$ for the $B^{-1}v_i$ with $i\notin S$, which is the case $A=(c_i)_{i\notin S}$ above. So the cocycle relation, an identity of meromorphic functions of $x$ and $x'$, holds for all nonzero $v_0,\dots,v_N$, and it follows from \eqref{eq:reslaw}.

Neither condition restricts the law. The terms $T_j$ do not change when the $u_i$ are shifted by integers,
so for $\gcd(A_0,\dots,A_n)=1$, we may assume $\sum_iA_iu_i=0$. If
$g=\gcd(A_0,\dots,A_n)>1$ and $m=\sum_iA_iu_i$, write $f=f'+tA_j/g$ with
$f'$ modulo $A_j/g$ and $t$ modulo $g$. Since $\tau/g$ lies in every lattice
$\Z+\Z\tau/A_i$, the term $T_j$ of \eqref{eq:reslaw} at $\tau$ equals
$\sum_{t\bmod g}\e(-tm/g)$, which is $g$ or $0$, times the corresponding term
for $A/g$ at $\tau/g$.

Finally, \eqref{eq:reslaw} for any $A$ follows from its case $A=(1,\dots,1)$. If $A_iu_i\notin\Z+\Z\tau$ for all $i$, then by \eqref{eq:FAz2}, the function $H$ of \eqref{eq:H} is the sum, over $f\in\prod_i\Z/A_i\Z$, of $\prod_i\e(f_iu_i)$ times the products $\prod_iF_\tau(Z-p_i+f_i\tau/A_i,A_iu_i)$. Each of these is a function \eqref{eq:H} for the moduli $(1,\dots,1)$, the points $p_i-f_i\tau/A_i$ and the parameters $A_iu_i$, whose sum is an integer, and these points satisfy the hypothesis of Proposition~\ref{prop:residue} when $p$ does. So the residue theorem for $H$, which is \eqref{eq:reslaw}, is a linear combination of cases of \eqref{eq:reslaw} with $A=(1,\dots,1)$, and the remaining $u$ follow by continuity. With the first two paragraphs, this shows that \eqref{eq:reslaw}, for all $A$, is equivalent to the cocycle relation.
\end{remark}

\begin{remark}\label{rem:bayad41}
The elliptic law of Bayad \cite[Theorem 4.1]{Bay19}, which contains \eqref{eq:ellaw}, also follows from it. In his notation, let $L_j=\Z\frac{a_j'}{a_j}\tau+\Z$, $u_j=\varphi_j/a_j$ and $\sum_j\varphi_j=b\tau+b'$ with $b,b'\in\Z$, and take $x_j,x_j'\in\R$. His factor is $D_{L_j}(w;v)=\e(wv_1)F_{a_j'\tau/a_j}(w,v)$, where $v=v_1a_j'\tau/a_j+v_2$ with $v_1,v_2\in\R$, and for $m_1=\dots=m_n=0$, his law is the residue theorem for $G(Z)=\prod_jD_{L_j}(a_j'Z-z_j;u_j)$. By Lemma~\ref{lem:FAz}, applied at $a_j'\tau/a_j$ with $A=a_j'$, the function $G$ is a constant times $\e(bZ)$ times the average of the functions $H$ of \eqref{eq:H} for $A_j=a_j$ and the shifts $p_j=(z_j-\kappa_j)/a_j'$, with $\kappa_j$ modulo $a_j'$. Since $\e(b(Z-p_1))F_{\tau/a_1}(Z-p_1,u_1)=F_{\tau/a_1}(Z-p_1,u_1-b\tau/a_1)$, each term is a constant times the function $H$ for $u_1-b\tau/a_1$ in place of $u_1$, for which $\sum_jA_ju_j=b'$. His hypothesis says that the poles of $G$ are distinct, so every such $p$ is generic, and for $m_1=\dots=m_n=0$, his law is a weighted average of \eqref{eq:reslaw}. Where some $u_j$ lies in $\Z+\Z\tau/a_j$, the weighted average extends by continuity. For general $m_j$, his sums added over $R_k$, as in his theorem, are obtained from these by applying $(-\partial/\partial z_1)^{m_1}\cdots(-\partial/\partial z_n)^{m_n}$, so his law follows by differentiation.
\end{remark}

\subsection{From the law at zero shifts}\label{app:zero}

In \cite[Theorem 4.5]{Bay19}, the form to compare with Corollary~\ref{cor:Einfty} is the second display, whose left side is $(2i)^n$ times the left side of the corollary. In the reciprocity law of Bayad and Raouj \cite[Theorem 1.2]{BR10}, \cite[Theorem 1]{BR11}, whose correction term is a quotient of sines, the terms with $t=0$ on its left side cancel the cotangent terms on its right side, and by the expansion of $P_u$ after \eqref{eq:Pu}, the remaining terms are those of Corollary~\ref{cor:Einfty} for $\lambda_j=\e(\varphi_j/a_j)$.

\subsection{From the elliptic law as \texorpdfstring{$\mathrm{Im}\,\tau\to\infty$}{Im tau to infinity}}

\begin{remark}\label{rem:bayad49}
As functions of $z$, the factors $D_{L_j}(a_j'z-z_j;\varphi_j/a_j)$ of Bayad's elliptic law \cite[Theorem 4.1]{Bay19} (Remark~\ref{rem:bayad41}) live on the lattices $\frac{1}{a_j'}\Z+\Z\frac{\tau}{a_j}$. These are the
lattices of Theorem~\ref{thm:twofam} with $d_j=a_j'$, $e_j=a_j$ and $y_j=0$. His law for multiple Dedekind-Rademacher sums \cite[Theorem 4.9]{Bay19} is the limit of his elliptic law as $\mathrm{Im}\,\tau\to\infty$, so it also follows from \eqref{eq:ellaw}. On each line through a pole, the factors whose
argument along $\tau$ is not an integer become constant, and the others become
cotangents in the real variable. These cotangents appear in his correction terms as sums
over the real torsion points, in auxiliary parameters $a_j',x_j'$ on which the
left side of his law does not depend. He evaluates these sums in the case of
\cite[Corollary 4.10]{Bay19}, and in the case of Hall-Wilson-Zagier, he removes
the remaining ones by taking real parts \cite[Corollary 4.11]{Bay19}. In
general, they are left as sums. By the cotangent law of Theorem~\ref{thm:twofam}, which for simple poles and real twists is his law \cite[Theorem 4.4]{Bay19} with $m_j=0$, on each line through a
pole, they add up to a closed form that does not depend on $a_j',x_j'$, for all such lattices and any number of factors. By
Proposition~\ref{prop:cusps} and the paragraph after its proof, the configurations of the
elliptic law \eqref{eq:ellaw} at the cusps of $\Gamma^0(M)$ are of the kind
treated in Theorem~\ref{thm:twofam}. With characters, which do not occur
in \cite{Bay19}, the same holds by Lemma~\ref{lem:twistcusps}.
\end{remark}

\section*{Acknowledgments}
It is a pleasure to mention that this paper is an answer to a question of Robert
Sczech, who once asked me what connects the two families of generalized Dedekind
sums.

\section*{Funding}
This research received no specific grant from any funding agency.

\section*{Use of AI}
The author used Claude (Anthropic) as a research assistant in preparing this paper. The main idea that the two families are the two cusps of one law, the choice of results and the form of every theorem are the author's. Claude was used to search and compare the literature, to check statements and proofs, and to propose steps of proofs and wording. In particular, the comparison with earlier work in Section~\ref{sec:earlier} and Appendix~\ref{app:earlier}, the statement of the hypothesis in Theorem~\ref{thmA}(iii), and the remarks and several steps of proofs in Section~\ref{sec:cusps} were drafted with its help. The author directed the work throughout, decided what the paper states and whom it credits, verified every statement and proof, and takes full responsibility for the content.

\end{document}